\documentclass[11pt]{article}
\usepackage[T1]{fontenc}
\usepackage{amsmath,amssymb,amsthm}
\usepackage{mathrsfs}
\usepackage[letterpaper,margin=1in]{geometry}
\usepackage{microtype,xcolor}
\usepackage[colorlinks=true,linkcolor=blue!45!black,citecolor=blue!45!black,urlcolor=blue!45!black]{hyperref}
\usepackage{enumitem}
\usepackage[T1]{fontenc}
\usepackage{lmodern}

\definecolor{betarust}{HTML}{AA3E22}

\newcommand{\opnorm}[1]{\bigl\|#1\bigr\|_{{\mathcal L(L^q(\R))}}}
\DeclareMathOperator{\Arg}{Arg}
\newcommand{\Mnorm}[2][\eta]{\bigl\|#2\bigr\|_{\mathfrak M_{#1}}}
\setlist{nosep,leftmargin=*}
\newtheorem{theorem}{Theorem}[section]
\newtheorem{proposition}[theorem]{Proposition}
\newtheorem{lemma}[theorem]{Lemma}
\newtheorem{corollary}[theorem]{Corollary}
\theoremstyle{definition}
\newtheorem{definition}[theorem]{Definition}
\newtheorem{remark}[theorem]{Remark}
\newcommand{\R}{\mathbb R}
\newcommand{\T}{\mathbb T}
\newcommand{\Z}{\mathbb Z}
\newcommand{\C}{\mathbb C}
\newcommand{\dd}{\,d}
\newcommand{\Dom}{\mathcal D}
\DeclareMathOperator{\Rea}{Re}
\DeclareMathOperator{\Ima}{Im}
\DeclareMathOperator{\supp}{supp}
\title{The Stability and Uniqueness of the Power-Law Vortex}
\author{Tim Binz\thanks{Technical University of Darmstadt,
		Department of Mathematics, Schlossgartenstr. 7, 64289 Darmstadt, Germany. Email: \url{binz@mathematik.tu-darmstadt.de}} \ \& Matei P. Coiculescu\thanks{New York University,
		Department of Mathematics, Warren Weaver Hall, 10012 New York, NY, USA. Email: \url{m.coiculescu@nyu.edu}}}
\date{\today}
\hypersetup{pdftitle={Uniqueness of the Power-Law Vortex},
 pdfsubject={Symmetric and angular-cutoff weighted Lebesgue spaces}}
\begin{document}
\makeatletter
\begingroup
  \renewcommand{\@fnsymbol}[1]{\number#1}
  \maketitle
\endgroup
\makeatother
\begin{abstract}
We show stability of the linearization of the two-dimensional Euler equations in self-similar and physical coordinates around the power-law vortex $\bar\omega(x)=\beta(2-\alpha)|x|^{-\alpha}$, {$\beta\in\R\setminus\{0\}$} and $\alpha \in (0,2)$. 
To this end, we construct an explicit boundedly
invertible similarity transform that reduces the linearization of the self-similar
Euler equations around the power-law vortex to a surprisingly simple operator: a constant-coefficient derivative
plus a certain scalar shift. 
This method allows us to determine the exact spectra and growth bounds of the operator and yields
explicit semigroups. In particular, we completely answer a question from \cite{Vishik}.
Moreover, the methods used to construct the similarity transform have applications to problems ranging from probability to mathematical physics. 

\smallskip 

We also prove a uniqueness result for the power-law vortex. 
More precisely, for $0<\alpha<2$, a renormalized weak
solution of the Euler equations with initial vorticity
{$\bar\omega(x)=\beta(2-\alpha)|x|^{-\alpha}$}
must remain the stationary power-law vortex whenever it has a  perturbation belonging to
$L^\infty(0,T;L^1(\R^2)\cap L^p(\R^2))$, with $\max(2/(3-\alpha),1)< p<\infty$. Any solution that is a perturbation of the power-law vortex
is a renormalized weak solution when $\alpha<1$ and $p\ge2$.
The proof uses conservation of the vorticity distribution and imposes neither smallness nor symmetry on the perturbation.
The same uniqueness theorem applies to radial vortices with nonincreasing vorticity of a
single sign, including from unbounded and nonintegrable data, under the stated
integrability assumptions on the perturbation. 
\end{abstract}



\section{Introduction}

Consider the two-dimensional Euler equations in vorticity form,
\[
 \partial_t\omega+v\cdot\nabla\omega=0,
 \qquad v=\nabla^\perp f,\qquad \Delta f=\omega,
\]
where $\omega$ is the vorticity, $v$ is the velocity, $f$ is its stream function, and
$\nabla^\perp f=(-\partial_{x_2}f,\partial_{x_1}f)$. For $0<\alpha<2$, introduce self-similar coordinates by
\begin{equation}\label{eq:similarity-coordinates}
 \xi=t^{-1/\alpha}x,\qquad \tau=\log t,
 \qquad \omega(t,x)=t^{-1}\Omega(\tau,\xi),
 \qquad v(t,x)=t^{1/\alpha-1}V(\tau,\xi).
\end{equation}
Here $t>0$ is physical time and $\tau\in\R$ is self-similar time. Substitution yields
\[
 \partial_\tau\Omega-\Omega-\alpha^{-1}\xi\cdot\nabla_\xi\Omega
       +V\cdot\nabla_\xi\Omega=0.
\]
Vishik's nonuniqueness construction for the forced Euler equations
\cite{VishikI,VishikII}, see also~\cite{Vishik}, motivates the study of unstable
vortices in self-similar variables. In the unforced problem, backward-in-time convergence
in self-similar variables must be distinguished from equality of the physical
initial data. We return to this distinction below.

\smallskip

A stationary radial self-similar vorticity profile, with its associated tangential
velocity, satisfies
\[
 \bar\Omega(r)+\alpha^{-1}r\bar\Omega'(r)=0.
\]
Thus $\bar\Omega(r)=Cr^{-\alpha}$ for $r>0$, see \cite{BC}. In this sense the power-law profiles
are the only radial stationary profiles for the scaling
\eqref{eq:similarity-coordinates}. {Throughout the paper we fix $\beta\in\R\setminus\{0\}$.}
With no additional point circulation at the
origin, their velocities and vorticities are
\begin{equation}\label{eq:base}
 \bar v(x)=\beta r^{1-\alpha}e_\theta,
 \qquad \bar\omega(x)=\beta(2-\alpha)r^{-\alpha},
\end{equation}
where $x=(r\cos\theta,r\sin\theta)$ and
$e_\theta=(-\sin\theta,\cos\theta)$. These functions are stationary in both
physical and self-similar coordinates. We studied the linearization of the Euler equations around the power-law vortex in our previous work~\cite{BC};
related circular flows were considered by Coti Zelati and Zillinger~\cite{CZ}.

\smallskip 

Our main result constructs an explicit isomorphism
that reduces the nonlocal linearization of the self-similar Euler equations to a very simple local operator: a derivative plus
a constant. It consists of the coordinate change $s=\log r$, a Fourier
multiplier given by ratios of Gamma functions, and an angular shear.
Thus the linear evolution itself is explicit: in these variables it is
simply translation in $s$, multiplied by a scalar exponential. The
substantial point is that the transform and its inverse are bounded in all the
weighted Lebesgue spaces below and identify the maximal operator domains.
This implies isometry or similarity of the operators and hence precise relationships between their functional-analytic properties. 
The construction of this (nonlocal) isomorphism seems to be novel.

The Fourier multiplier approach developed in this paper also suggests
applications to conjectures arising in apparently unrelated settings.
Indeed, an analysis of the logarithmic Fourier symbol associated with
symmetric logarithmic spiral vortex sheets yields a strengthening of the
conjecture of Cie\'slak, Kokocki and O\.za\'nski \cite{CKO} following
Theorem~1.1 therein. More precisely, for every admissible pitch and every
number of branches $M\geq 3$, their geometric noncollinearity condition
holds for all but finitely many positive frequencies. Furthermore, the
analysis of multipliers associated with self-similar L\'evy generators
leads to a counterexample to the conjectural expectation expressed by
Patie and Sarkar in \cite[Remark~1.5]{PS}. In particular, one can construct
a L\'evy exponent whose associated Bernstein--gamma ratio is neither
bounded above nor bounded away from zero in modulus on the critical
line $\operatorname{Re}z=1/2$.

Perhaps more surprisingly, the analysis of Fourier multipliers on
complex frequency lines corresponding to different radial weights, together with the contour shifting arguments
developed herein, can be used to establish the main conjecture of
Michelangeli and Ottolini \cite{MO} concerning the multiplicity of
self-adjoint realizations of the $(2+1)$-fermionic model of
Ter-Martirosyan--Skornyakov type. A related argument yields an
affirmative answer, in dimensions $d\geq 3$ and $\alpha\in (1,2)$, to the open problem
posed by Bui, Duong and Merz in \cite[Remark~1.6]{BDM} concerning
the equivalence of Sobolev norms associated with fractional
Kolmogorov operators with scaling-critical drift. Finally, returning
to the setting of fluid mechanics, the Fourier multiplier approach
developed in this paper extends to the generalized surface
quasi-geostrophic equations. In particular, for the constitutive law
$u=-\nabla^\perp(-\Delta)^{-s}\omega$, $0<s<1$, the linearization
about a radial power-law vortex generates a strongly continuous group
on the power-weighted $L^p$ spaces considered herein, upon restriction
to sufficiently high angular frequencies, if and only if $s\geq 1/2$
or $p=2$.
These applications illustrate the scope of the ideas developed here, and show that the construction of those isomorphisms is of independent interest. Their detailed treatment lies beyond the scope of the present article, and we leave the details of these proofs to the interested reader.

\medskip

Fix $1<q<\infty$ and $\gamma\in\R$. Throughout the paper, $X$ denotes the
weighted Lebesgue space
\[
 X:=L_\gamma^q(\R^2)=L^q(\R^2,|x|^\gamma\dd x;\C)
   =\{h:\R^2\to\C\text{ measurable}:\|h\|_{q,\gamma}<\infty\},
\]
where functions are identified almost everywhere and
\begin{equation}\label{eq:weighted-norm}
 \|h\|_X^q=\|h\|_{q,\gamma}^q
 =\int_0^\infty\int_0^{2\pi}|h(r,\theta)|^q r^{\gamma+1}\dd\theta\dd r.
\end{equation}
In contrast to our previous work \cite{BC}, no restriction $\gamma>-2$ is imposed. For $\vartheta\in\R$, define the rotation
\[
 R_\vartheta:\R^2\to\R^2,\qquad
 R_\vartheta(x_1,x_2)
 =(x_1\cos\vartheta-x_2\sin\vartheta,
   x_1\sin\vartheta+x_2\cos\vartheta).
\]
For an integer $m\ge1$, the $m$-fold symmetric space is
\begin{equation}\label{eq:Xm}
 X_m:=\{h\in X:h\circ R_{2\pi/m}=h\text{ a.e.}\},
 \qquad \|h\|_{X_m}:=\|h\|_X.
\end{equation}
In particular, $X_1=X$. We distinguish this space from the angular cutoff space
\begin{equation}\label{eq:Xcut}
 X_m^{\mathrm{cut}}:=
 \left\{h\in X:
 \int_0^{2\pi}h(r,\theta)e^{-in\theta}\dd\theta=0
 \text{ for a.e. }r,\quad 0<|n|<m\right\},
 \quad \|h\|_{X_m^{\mathrm{cut}}}:=\|h\|_X.
\end{equation}
The space $X_m$ retains only frequencies in $m\Z$, whereas
$X_m^{\mathrm{cut}}$ retains $n=0$ and every $|n|\ge m$.
For $m>1$, $X_m\subsetneq X_m^{\mathrm{cut}}\subsetneq X$.
We denote the $n$th angular coefficient and the corresponding projected mode by
\begin{equation}\label{eq:angular-coefficients-intro}
 h_n(r)=\frac1{2\pi}\int_0^{2\pi}h(r,\theta)e^{-in\theta}\dd\theta,
 \qquad (\Pi_n^Xh)(r,\theta)=h_n(r)e^{in\theta}.
\end{equation}
Thus a subscript $n$ denotes the scalar coefficient; multiplying it by
$e^{in\theta}$ gives the projection onto that mode. We use the same convention
after changing the radial coordinate. The angular decompositions are developed
in Section~\ref{sec:angular}. All these spaces carry the inherited norm
\eqref{eq:weighted-norm}, not a norm of their Fourier coefficients.

For a vorticity perturbation $h$ and its selected stream function $f_h$, put
$v_h=\nabla^\perp f_h$. The physical and self-similar linearizations of the
two-dimensional Euler equations in vorticity form are
\begin{equation}\label{eq:formal}
 \mathscr L_\phi h=-\bar v\cdot\nabla h-v_h\cdot\nabla\bar\omega,
 \qquad
 \mathscr L_{ss}h=h+\alpha^{-1}x\cdot\nabla h+\mathscr L_\phi h.
\end{equation}
Their realizations on $X_m$ are denoted by $L_{\phi,m}$ and $L_{ss,m}$, and
have maximal domains
\begin{equation}\label{eq:intro-domains}
 \begin{aligned}
 \Dom(L_{\phi,m})&=\{h\in X_m:\mathscr L_\phi h\in X_m\},\qquad
 L_{\phi,m}h=\mathscr L_\phi h,\\
 \Dom(L_{ss,m})&=\{h\in X_m:\mathscr L_{ss}h\in X_m\},\qquad
 L_{ss,m}h=\mathscr L_{ss}h.
 \end{aligned}
\end{equation}
The expressions are first evaluated in distributions on
$\R^2\setminus\{0\}$. On every compact annulus the weight is bounded above
and below by positive constants, so elements of $X$ are locally integrable
there and the distributional formulas are unambiguous. This suffices to define
the weighted maximal operators and prove their identities: equality of their
$X$-valued outputs away from the origin is equality almost everywhere in $X$.
It does not by itself settle whether a point-supported distribution occurs
in a whole-plane formulation. We check that additional interpretation only
in the Hilbert setting of Section~\ref{sec:origin}.
The stream function prescription is made precise in Section~\ref{sec:well-defined}.
The cutoff realizations $L_{\phi,m}^{\mathrm{cut}}$ and
$L_{ss,m}^{\mathrm{cut}}$ use the same prescription on $X_m^{\mathrm{cut}}$,
with their own maximal domains in that space.
We recover the stream function coefficient $f_n$ on each
nonzero angular mode by solving $\Delta_n f_n=h_n$ subject to the weighted
integrability condition in~\eqref{eq:physical-stream-choice}. When it exists,
the map $h_n\mapsto f_n$ is the inverse of the Laplacian on that mode. 

\smallskip 

A $C_0$-semigroup {$(T(t))_{t\ge0}$} on a Banach space $Z$ is called \emph{quasi-contractive} if
$\|T(t)\|_{\mathcal L(Z)}\le e^{\omega t}$ for some $\omega\in\R$ and all
$t\ge0$. 

{For $q=2$ and $\gamma=2+\alpha$, assume that $m\ge2$ and $0<\alpha<2$, or that
$m=1$ and $0<\alpha<2-\sqrt2$. We proved in~\cite[Theorem~1.1]{BC} that the operator}
$L_{ss,m}$ generates a quasi-contractive semigroup on the $m$-fold
symmetric weighted $L^2$ space, with growth bound $1/2-2/\alpha$.
Our main theorem generalizes and improves \cite[Theorem 1.1]{BC}. 

\begin{theorem}\label{thm:main}
Fix $0<\alpha<2$, $1<q<\infty$, and $\gamma\in\R$. Define $a,b,c$ by
\begin{equation}\label{eq:parameters}
a=\alpha(2-\alpha), \qquad 
 b=2-\frac{\gamma+2}{q},\qquad
 c=1-\frac{\gamma+2}{\alpha q}, 
\end{equation}
and set
\begin{equation}\label{eq:order-parameters}
 K=\max\{1,\lceil \, |b| \, \rceil\},\qquad
 \mu_N=\sqrt{N^2-a}\quad(N\ge1).
\end{equation}
{For each integer $m\ge1$, the following alternatives hold.}
\begin{enumerate}[label=\textup{(\roman*)}]
\item The maximal realization of $L_{ss,m}$ on $X_m$ generates a strongly
continuous group precisely if
\begin{equation}\label{eq:orders-sym}
 {-\mu_K\le b<\mu_K \qquad\text{or}\qquad m\nmid K} .
\end{equation}
For each such $m$, there is an explicit bounded isomorphism
$\mathcal S_m 
:X_m\to Y_m$, where $Y_m$ is the
$m$-fold symmetric subspace of $L^q(\R\times\T)$, such that
\begin{equation}\label{eq:intro-explicit-similarity}
 \begin{aligned}
 \mathcal S_mL_{ss,m}\mathcal S_m^{-1}&=\alpha^{-1}\partial_s+c,\\
 \mathcal S_m\Dom(L_{ss,m})&=W^{1,q}(\R;L^q(\T))\cap Y_m.
 \end{aligned}
\end{equation}
Consequently, $L_{ss,m}:\Dom(L_{ss,m})\subset X_m\to X_m$ generates the
explicit strongly continuous group
\begin{equation}\label{eq:intro-explicit-group}
 e^{\tau L_{ss,m}}=e^{c\tau}\mathcal S_m^{-1}\mathcal R_\tau\mathcal S_m,
 \qquad
 (\mathcal R_\tau F)(s,\theta)=F(s+\tau/\alpha,\theta).
\end{equation}
Hence, there is a constant $M=M(\alpha,q,\gamma,m)\ge1$,
independent of $\beta$, such that
\begin{equation}\label{eq:main-group}
 \|e^{\tau L_{ss,m}}\|_{\mathcal L(X_m)}\le Me^{c\tau}
 \qquad\text{for }\tau\in\R.
\end{equation}
The spectrum and the point spectrum are
\begin{equation}\label{eq:main-spectrum}
 \sigma(L_{ss,m})=c+i\R,\qquad
 \sigma_p(L_{ss,m})=\varnothing.
\end{equation}
Moreover, the spectral bound and the growth bound satisfy
\[
 \omega_0(L_{ss,m})=s(L_{ss,m})=c.
\]
Finally, the semigroup generated by $L_{ss,m}$ is quasi-contractive if and only if $q = 2$ and $\gamma = 2+\alpha$.
\item If $m\mid K$ and either $-K<b<-\mu_K$ or $\mu_K\le b<K$,
then $\sigma(L_{ss,m})=\C$, so $L_{ss,m}$ does not generate
a strongly continuous semigroup on $X_m$.
\item If $m\mid K$ and $|b|=K$, there are data in $X_m$
with no stream function satisfying the integrability condition in~\eqref{eq:physical-stream-choice}.
\end{enumerate}
\end{theorem}


The space $X_m^{\mathrm{cut}}$ retains frequency $K$ exactly when
$m\le K$, which gives a different condition on the cutoff spaces.
\par\nopagebreak[4]
\begin{corollary}\label{cor:main-cut}
With the parameters of Theorem~\ref{thm:main}, {the following alternatives hold for each integer $m\ge1$.}
\begin{enumerate}[label=\textup{(\roman*)}]
\item The maximal realization of $L_{ss,m}^{\mathrm{cut}}$ on $X_m^{\mathrm{cut}}$ generates a strongly
continuous group precisely if
\begin{equation}\label{eq:orders-cut}
 {-\mu_K\le b<\mu_K \qquad\text{or}\qquad m>K} .
\end{equation}
For each such $m$, there is an explicit bounded isomorphism
$\mathcal S_m^{\mathrm{cut}}:X_m^{\mathrm{cut}}\to Y_m^{\mathrm{cut}}$,
where $Y_m^{\mathrm{cut}}$ retains the radial mode and the angular frequencies
$|n|\ge m$ in $L^q(\R\times\T)$, such that
\begin{equation}\label{eq:intro-explicit-similarity-cut}
 \begin{aligned}
 \mathcal S_m^{\mathrm{cut}}L_{ss,m}^{\mathrm{cut}}(\mathcal S_m^{\mathrm{cut}})^{-1}&=\alpha^{-1}\partial_s+c,\\
 \mathcal S_m^{\mathrm{cut}}\Dom(L_{ss,m}^{\mathrm{cut}})&=W^{1,q}(\R;L^q(\T))\cap Y_m^{\mathrm{cut}}.
 \end{aligned}
\end{equation}
There is a constant $M_{\mathrm{cut}}
=M_{\mathrm{cut}}(\alpha,q,\gamma,m)\ge1$, independent of $\beta$, such that
\[
 \|e^{\tau L_{ss,m}^{\mathrm{cut}}}\|_{\mathcal L(X_m^{\mathrm{cut}})}
 \le M_{\mathrm{cut}}e^{c\tau}\qquad\text{for }\tau\in\R.
\]
The spectrum and the point spectrum are
\[
 \sigma(L_{ss,m}^{\mathrm{cut}})=c+i\R,\qquad
 \sigma_p(L_{ss,m}^{\mathrm{cut}})=\varnothing.
\]
Moreover,
\[
 \omega_0(L_{ss,m}^{\mathrm{cut}})=s(L_{ss,m}^{\mathrm{cut}})=c.
\]
Finally, the semigroup generated by $L_{ss,m}^{\mathrm{cut}}$ is quasi-contractive if and only if $q = 2$ and $\gamma = 2+\alpha$.
\item If $m\le K$ and either $-K<b<-\mu_K$ or $\mu_K\le b<K$,
then $\sigma(L_{ss,m}^{\mathrm{cut}})=\C$, so $L_{ss,m}^{\mathrm{cut}}$ does not generate
a strongly continuous semigroup on $X_m^{\mathrm{cut}}$.
\item If $m\le K$ and $|b|=K$, there are data in $X_m^{\mathrm{cut}}$
with no stream function satisfying the integrability condition in~\eqref{eq:physical-stream-choice}.
\end{enumerate}
\end{corollary}


We now discuss the special case of unweighted space, i.e. $\gamma =0$. 
For the {unweighted symmetric $L^2$ space}, it was conjectured in~\cite{BC} that $L_{ss,m}$ also
generates a quasi-contractive semigroup there, with
$\omega_0=s=1-1/\alpha$ for $0<\alpha<1$ and $m\ge3$.
{The following corollary gives the conjectured growth bound for $q=2$ and shows that quasi-contractivity fails in the unweighted norm for every admissible order.}

\par\nopagebreak[4]
\begin{corollary}\label{cor:unweighted}
Fix $0<\alpha<2$ and $1<q<\infty$. Let $\gamma=0$
and put $b=2-2/q$. Suppose that
\begin{equation}\label{eq:unweighted-orders}
 \begin{gathered}
 m\ge3,\qquad\text{or}\qquad m=2\ \text{ and }\ b<\mu_2,\\
 \text{or}\qquad m=1\ \text{ and }\ b\in(0,\mu_1)\cup(1,\mu_2).
 \end{gathered}
\end{equation}
Then $L_{ss,m}$ generates a strongly continuous
group on the $m$-fold symmetric subspace $X_m$ of $L^q(\R^2)$. There is a
constant $M=M(\alpha,q,m)\ge1$, independent of $\beta$, such that
\[
 \|e^{\tau L_{ss,m}}\|_{\mathcal L(X_m)}
 \le M e^{(1-2/(\alpha q))\tau}\qquad\text{for }\tau\in\R.
\]
The spectrum and the point spectrum are
\[
 \sigma(L_{ss,m})=1-\frac2{\alpha q}+i\R,
 \qquad \sigma_p(L_{ss,m})=\varnothing.
\]
Moreover,
\[
 \omega_0(L_{ss,m})=s(L_{ss,m})=1-\frac2{\alpha q}.
\]
In particular, for $q=2$ the exact range is $m\ge2$.

Finally, the semigroup generated by $L_{ss,m}$ is not quasi-contractive.
\end{corollary}
\begin{proof}
Here $0<b<2$. Thus $K=1$ for $b\le1$ and $K=2$ for $b>1$.
Inserting these two values in~\eqref{eq:orders-sym} gives
\eqref{eq:unweighted-orders}. The bounds follow from Theorem~\ref{thm:main}. {Its quasi-contractivity criterion fails since $\gamma=0$ and $2+\alpha>0$.}
\end{proof}

The same unweighted bounds hold when only the finitely many low angular frequencies are removed.
\par\nopagebreak[4]
\begin{corollary}\label{cor:unweighted-cut}
Fix $0<\alpha<2$ and $1<q<\infty$. Let $\gamma=0$ and let $m$ satisfy~\eqref{eq:unweighted-orders}.
Then, $L_{ss,m}^{\mathrm{cut}}$ generates a strongly
continuous group on $X_m^{\mathrm{cut}}\subset L^q(\R^2)$, with
\[
 \|e^{\tau L_{ss,m}^{\mathrm{cut}}}\|_{\mathcal L(X_m^{\mathrm{cut}})}
 \le M_{\mathrm{cut}}e^{(1-2/(\alpha q))\tau}\qquad(\tau\in\R),
\]
where $M_{\mathrm{cut}}=M_{\mathrm{cut}}(\alpha,q,m)\ge1$ is independent of
$\beta$. Its spectra and bounds are
\[
 \begin{gathered}
 \sigma(L_{ss,m}^{\mathrm{cut}})=1-\frac2{\alpha q}+i\R,
 \qquad \sigma_p(L_{ss,m}^{\mathrm{cut}})=\varnothing,\\
 \omega_0(L_{ss,m}^{\mathrm{cut}})=s(L_{ss,m}^{\mathrm{cut}})
 =1-\frac2{\alpha q}.
 \end{gathered}
\]
In particular, for $q=2$ the exact range is $m\ge2$.
\end{corollary}
\begin{proof}
For $K=1,2$ and $m\ge1$, $m\nmid K$ is equivalent to $m>K$.
The preceding calculation therefore applies to~\eqref{eq:orders-cut}.
\end{proof}

For $m = 1$, we obtain $X = X_1$. The following result is the special case of our main result without imposing angular symmetry. 
\par\nopagebreak[4]
\begin{corollary}\label{cor:m-one}
Fix $0<\alpha<2$, $1<q<\infty$, and $\gamma\in\R$. On the full space $X_1=X_1^{\mathrm{cut}}=X$ the maximal
operator $L_{ss,1}$ generates a strongly continuous group precisely when
\begin{equation}\label{eq:m-one} 
-\mu_K\le b<\mu_K ,
\end{equation}
with $ K=\max\{1,\lceil \, |b| \, \rceil\}$. 
With $c=1-(\gamma+2)/(\alpha q)$, there is a constant
$M=M(\alpha,q,\gamma)\ge1$, independent of $\beta$, such that
\[
 \|e^{\tau L_{ss,1}}\|_{\mathcal L(X)}\le Me^{c\tau}
 \qquad\text{for }\tau\in\R.
\]
The spectrum and the point spectrum are
\[
 \sigma(L_{ss,1})=c+i\R,\qquad \sigma_p(L_{ss,1})=\varnothing,
\]
and $\omega_0(L_{ss,1})=s(L_{ss,1})=c$. 
\end{corollary}
\begin{proof}
Every positive frequency is retained, so $m=1$ divides $K$.
Theorem~\ref{thm:main} gives~\eqref{eq:m-one}. For $K=1$ this condition reads
$q(2-|1-\alpha|)-2<\gamma\le q(2+|1-\alpha|)-2$, since
$\mu_1=|1-\alpha|$.
\end{proof}

Next, we study the linearization around the power-law vortex in physical coordinates. Our main result for it reads as follows. 
{For $q=2$ and $\gamma=2+\alpha$, we proved in~\cite[Theorem~1.2]{BC} that
$L_{\phi,m}$ generates an isometric $C_0$-group on $X_m$ when $m\ge2$ and
$0<\alpha<2$, or when $m=1$ and $0<\alpha<2-\sqrt2$.
The following theorem extends and improves this result.}

\begin{theorem}\label{thm:Lphi}
Fix $0<\alpha<2$, $1<q<\infty$ and $\gamma\in\R$,
and define $b,K,\mu_K$ by~\eqref{eq:parameters} and~\eqref{eq:order-parameters}.
For each integer $m\ge1$, the following alternatives hold.
\begin{enumerate}[label=\textup{(\roman*)}]
\item The physical maximal realization $L_{\phi,m}$ on $X_m$ generates a
strongly continuous group precisely if $-\mu_K\le b<\mu_K$ or $m\nmid K$. For every such $m$ the following estimates
and spectral identities hold. 
There is a constant
$M=M(\alpha,q,\gamma,m)\ge1$, independent of $\beta$, such that
\[
 \|e^{tL_{\phi,m}}\|_{\mathcal L(X_m)}\le M
 \qquad\text{for }t\in\R.
\]
The spectrum and the point spectrum are
\[
 \sigma(L_{\phi,m})=i\R,\qquad
 \sigma_p(L_{\phi,m})=\{0\},
\]
and
\[
 \ker L_{\phi,m}=X_{\mathrm{rad}}
 :=\{h\in X:h(r,\theta)=u(r)\text{ a.e. for some measurable }u\}.
\]
Moreover,
\[
 \omega_0(L_{\phi,m})=s(L_{\phi,m})=0.
\]
Finally, the semigroup generated by $L_{\phi,m}$ is quasi-contractive if and only if $q = 2$ and $\gamma = 2+\alpha$.
\item If $m\mid K$ and either $-K<b<-\mu_K$ or $\mu_K\le b<K$,
then $\sigma(L_{\phi,m})=\C$, so $L_{\phi,m}$ does not generate
a strongly continuous semigroup on $X_m$.
\item If $m\mid K$ and $|b|=K$, there are data in $X_m$
with no stream function satisfying the integrability condition in~\eqref{eq:physical-stream-choice}.
\end{enumerate}
\end{theorem}

The linearization in physical coordinates also admits a bounded group on the larger cutoff space, without rotational symmetry.
\par\nopagebreak[4]
\begin{corollary}\label{cor:Lphi-cut}
Under the parameter definitions of Theorem~\ref{thm:main},
the following alternatives hold for each integer $m\ge1$.
\begin{enumerate}[label=\textup{(\roman*)}]
\item $L_{\phi,m}^{\mathrm{cut}}$ generates a strongly continuous group on
$X_m^{\mathrm{cut}}$ precisely if $-\mu_K\le b<\mu_K$ or $m>K$.
For each such $m$,
\[
 \|e^{tL_{\phi,m}^{\mathrm{cut}}}\|_{\mathcal L(X_m^{\mathrm{cut}})}
 \le M_{\mathrm{cut}}\qquad\text{for }t\in\R,
\]
where $M_{\mathrm{cut}}=M_{\mathrm{cut}}(\alpha,q,\gamma,m)\ge1$ is independent
of $\beta$. Moreover,
\[
 \sigma(L_{\phi,m}^{\mathrm{cut}})=i\R,\qquad
 \sigma_p(L_{\phi,m}^{\mathrm{cut}})=\{0\},\qquad
 \ker L_{\phi,m}^{\mathrm{cut}}=X_{\mathrm{rad}}.
\]
Hence,
\[
 \omega_0(L_{\phi,m}^{\mathrm{cut}})=s(L_{\phi,m}^{\mathrm{cut}})=0.
\]
Finally, the semigroup generated by $L_{\phi,m}^{\mathrm{cut}}$ is quasi-contractive if and only if $q = 2$ and $\gamma = 2+\alpha$.
\item If $m\le K$ and either $-K<b<-\mu_K$ or $\mu_K\le b<K$,
then $\sigma(L_{\phi,m}^{\mathrm{cut}})=\C$, so $L_{\phi,m}^{\mathrm{cut}}$ does not generate
a strongly continuous semigroup on $X_m^{\mathrm{cut}}$.
\item If $m\le K$ and $|b|=K$, there are data in $X_m^{\mathrm{cut}}$
with no stream function satisfying the integrability condition in~\eqref{eq:physical-stream-choice}.
\end{enumerate}
\end{corollary}

%
%

\medskip 

In order to investigate the relationship between $L_{ss}$ and $L_{\phi}$ we define for $\tau\in\R$ the dilation
\begin{equation}\label{eq:dilation}
 \mathcal D_\tau:X\to X,\qquad
 (\mathcal D_\tau h)(x)=e^\tau h(e^{\tau/\alpha}x).
\end{equation}
On both $X_m$ and $X_m^{\mathrm{cut}}$ it satisfies
$\|\mathcal D_\tau h\|_X=e^{c\tau}\|h\|_X$.
The next identity identifies the physical initial data of every self-similar linear orbit and prevents backward self-similar decay from being mistaken for zero initial data.
\par\nopagebreak[4]
\begin{corollary}\label{cor:physical-trace}
Fix the parameters as in Theorem~\ref{thm:main} and let $m$ satisfy~\eqref{eq:orders-sym}.
Then, on $X_m$,
\begin{equation}\label{eq:group-factorization}
 e^{\tau L_{ss,m}}=\mathcal D_\tau e^{(e^\tau-1)L_{\phi,m}}
 \qquad\text{for }\tau\in\R.
\end{equation}
For $h\in X_m$, define
\begin{equation}\label{eq:perturbation-rescaling}
 \Omega_{\mathrm{lin}}(\tau)=e^{\tau L_{ss,m}}h,\qquad
 \omega_{\mathrm{lin}}(t,x)
 =t^{-1}\Omega_{\mathrm{lin}}(\log t,t^{-1/\alpha}x).
\end{equation}
Then
\begin{equation}\label{eq:physical-linear-trace}
 \omega_{\mathrm{lin}}(t)=e^{(t-1)L_{\phi,m}}h
 \longrightarrow e^{-L_{\phi,m}}h
 \quad\text{strongly in }X_m\quad(t\downarrow0).
\end{equation}
The limit is zero if and only if $h=0$. 
\end{corollary}

The same identification of physical initial data remains valid for perturbations with an angular cutoff and no symmetry assumption.
\par\nopagebreak[4]
\begin{corollary}\label{cor:physical-trace-cut}
Fix the parameters as in Corollary~\ref{cor:main-cut} and let $m$ satisfy~\eqref{eq:orders-cut}. Then, on
$X_m^{\mathrm{cut}}$,
\[
 e^{\tau L_{ss,m}^{\mathrm{cut}}}
 =\mathcal D_\tau e^{(e^\tau-1)L_{\phi,m}^{\mathrm{cut}}}
 \qquad\text{for }\tau\in\R.
\]
For $h\in X_m^{\mathrm{cut}}$, let
\[
 \omega_{\mathrm{lin}}^{\mathrm{cut}}(t,x)
 =t^{-1}(e^{(\log t)L_{ss,m}^{\mathrm{cut}}}h)(t^{-1/\alpha}x).
\]
Then
\[
 \omega_{\mathrm{lin}}^{\mathrm{cut}}(t)
 =e^{(t-1)L_{\phi,m}^{\mathrm{cut}}}h
 \longrightarrow e^{-L_{\phi,m}^{\mathrm{cut}}}h
 \quad\text{strongly in }X_m^{\mathrm{cut}}\quad(t\downarrow0).
\]
The limit vanishes exactly when $h=0$; otherwise it is a nonzero distribution
on the punctured plane.
\end{corollary}

Corollary~\ref{cor:physical-trace} excludes a nonzero linear perturbation
with zero physical initial data in the symmetric realization; its cutoff
counterpart gives the separate conclusion on $X_m^{\mathrm{cut}}$.
Corollaries~\ref{cor:trace-remainder} and \ref{cor:trace-remainder-cut}
show that a remainder of size $o(e^{c\tau})$ cannot change this conclusion.
These results give a definite negative answer to the power-law-vortex strategy
suggested in \cite[\S1.1]{Vishik} using weighted Lebesgue spaces.

\medskip
\paragraph[Nonlinear uniqueness and explicit linear dynamics]{Nonlinear uniqueness and explicit linear dynamics.}

While in general a failure of Vishik's non-uniqueness strategy as shown above does not imply uniqueness, we prove that the power-law vortex {\textit{is}} the unique renormalized weak solution
of the unforced Euler equations with its initial vorticity, in the following
class. If
\[
 \omega=\bar\omega+h,\qquad
 h\in L^\infty(0,T;L^1(\R^2)\cap L^p(\R^2)),\qquad
 1\le p<\infty,\quad p>\frac{2}{3-\alpha},
\]
and $\omega$ is a renormalized weak solution with datum $\bar\omega$ in the
sense of Definition~\ref{def:rad-weak}, then $h=0$.
Any solution that is a perturbation of the power-law vortex in this class
is a renormalized weak solution when $\alpha<1$ and $p\ge2$.
No smallness or angular symmetry is imposed on the evolving perturbation.
More generally, Theorem~\ref{thm:rad-uniqueness} treats radial vortices whose
vorticity has a single sign and radially nonincreasing modulus, including
unbounded and non-integrable backgrounds, under the local integrability
condition~\eqref{eq:rad-H}. Corollary~\ref{cor:rad-integrable} treats integrable
profiles in $L^1\cap L^p$ for every $1\le p<\infty$.
The proof technique combines preservation of the vorticity distribution function with testing the equations against
truncated moments of inertia. We present this nonlinear argument in Section~\ref{sec:radial-uniqueness}.

\subsection{Main ideas and structure of the proofs}
\label{ssec:ideas}

We explain the main ideas of the proof of Theorem~\ref{thm:main}{\textup{(i)}}.
For most of the other theorems above, either the same strategy applies
or the statements follow as corollaries of the main results.
Once an isomorphism $\mathcal S_m\colon X_m\to Y_m$ satisfying
\eqref{eq:intro-explicit-similarity} has been established, the asserted
{group and spectral properties} follow by standard semigroup techniques: rescaling,
similarity, restriction to invariant subspaces, and tensor-product semigroups.
The isomorphism $\mathcal S_m\colon X_m\to Y_m$ is the composition of
three isomorphisms, $\mathcal S_m=E_m\mathcal T_m\mathcal U_m$.
To be more precise
\begin{equation*}
 (\mathcal U_mh)(s,\theta)=e^{(\gamma+2)s/q}h(e^s,\theta),
 \qquad
 (E_mF)(s,\theta)=F(s,\theta+\beta e^{-\alpha s}).
\end{equation*}
The map $\mathcal U_m$ removes the weight by combining logarithmic radial
coordinates with multiplication by $e^{(\gamma+2)s/q}$, so that the weighted
norm on $X_m$ becomes the usual $\mathrm{L}^q$-norm on $Y_m$.
After $\mathcal T_m$ has removed the nonlocal correction, the angular shift
$E_m$ removes the remaining local angular transport term
$-\beta e^{-\alpha s}\partial_\theta$, leaving $\alpha^{-1}\partial_s+c$.
This follows the approach of our previous work. Indeed, the logarithmic
change of variables underlying $\mathcal U_m$ already appeared there
explicitly, while the modewise action of $E_m$ is implicit
in~\cite[Lemmas~4.2--4.3]{BC}. To clarify the argument and express it as
a single similarity transform, we use $E_m$ explicitly here.
Both $\mathcal U_m$ and $E_m$ are isometries for every $q$ under
consideration.

\smallskip

The middle factor $\mathcal T_m$ is our main new contribution.
It is a Fourier multiplier in the logarithmic radial variable, defined
separately on each angular mode. It removes the entire nonlocal
stream-function contribution.
After applying $\mathcal U_m$, the operator $L_{ss,m}$ is represented on
each nonzero angular mode $n\in m\mathbb Z\setminus\{0\}$, with $N=|n|$,
by
\begin{equation*}
 C_n=\alpha^{-1}\partial_s +c-in\beta wH_N(D),
 \qquad D=-i\partial_s,\qquad w(s)=e^{-\alpha s},
\end{equation*}
where $b,c$ are as in~\eqref{eq:parameters}, and $H_N(D)$ captures the
nonlocality and is given by
\begin{equation*}
 \begin{gathered}
 H_N(D)=I+aP_N(D)^{-1},\qquad P_N(D)=(iD+b)^2-N^2,\\
 H_N(z)=\frac{(iz+b)^2-\mu_N^2}{(iz+b)^2-N^2},
 \qquad a=\alpha(2-\alpha),\qquad \mu_N=\sqrt{N^2-a}.
 \end{gathered}
\end{equation*}
To cancel the nonlocal correction, we seek an invertible operator $T$
such that
\begin{equation*}
 TC_n=G_nT,\qquad \text{ with } \qquad G_n=\alpha^{-1}iD+c-in\beta w.
\end{equation*}
Denoting the commutator by $[T,A]=TA-AT$, expanding the difference yields
\begin{equation*}
 TC_n-G_nT
 =i\alpha^{-1}[T,D]-in\beta[T,w]
  -in\beta\,Tw\bigl(H_N(D)-I\bigr).
\end{equation*}
We now make the ansatz $T=T_N(D)$. Since Fourier multipliers commute
with $D$, the first commutator vanishes
\begin{equation}
    [T_N(D),D] = 0 \label{eq:commutator_vanishes}
\end{equation}
We can therefore cancel the
remaining terms by requiring
\begin{equation*}
 [T,w]+Tw\bigl(H_N(D)-I\bigr)=0,
\end{equation*}
or, equivalently,
\begin{equation*}
 T_N(D)wH_N(D)=wT_N(D) .
\end{equation*}
Thus the commutator with the local transport coefficient cancels the
transformed nonlocal correction. Since the product rule gives
$D(wf)=w(D+i\alpha)f$, we formally have
\begin{equation*}
 T_N(D)w=wT_N(D+i\alpha),
\end{equation*}
or, equivalently,
\begin{equation}
 T_N(D)=wT_N(D+i\alpha)w^{-1} . \label{eq:product_rule}
\end{equation}
Hence the required scalar relation is
\begin{equation}
 T_N(z+i\alpha)H_N(z)=T_N(z). \label{eq:1}
\end{equation}
Using the Gamma-function recurrence
$\Gamma(\zeta+1)=\zeta\Gamma(\zeta)$, this difference equation is solved for $-\mu_N\le b<\mu_N$ by the symbol
\begin{equation*}
 T_N(z)=
 \frac{
 \Gamma\!\left(1+\frac{iz+b+\mu_N}{\alpha}\right)
 \Gamma\!\left(\frac{N-b-iz}{\alpha}\right)}
 {\Gamma\!\left(1+\frac{iz+b+N}{\alpha}\right)
 \Gamma\!\left(\frac{\mu_N-b-iz}{\alpha}\right)},
 \qquad S_N(z)=T_N(z)^{-1}.
\end{equation*}
For $N<|b|$ one uses the modified symbol $\widetilde T_N$ in
\eqref{eq:outerS}. Writing $F_n$ for the $n$th angular Fourier coefficient,
its action on the radial mode and on retained frequencies $N>|b|$ is
\begin{equation*}
 (\mathcal T_mF)_0=F_0,\qquad
 (\mathcal T_mF)_n=T_{|n|}(D)F_n
 \quad \bigl(n\in m\mathbb Z,\ |n|>|b|\bigr).
\end{equation*}

In order to make our formal derivation from above rigorous, we first 
verify that the symbols $T_N(\xi)$ and $S_N(\xi)$ satisfy
the hypotheses of the (one-dimensional) H\"ormander-Mikhlin multiplier theorem
\cite[Theorem~2.5]{Hormander}, uniformly in $N$. This gives bounded
inverse multipliers on $L^q(\R)$. To assemble them over
the angular modes, we also prove, for either sequence $R_N=T_N(D)$ or
$R_N=S_N(D)$, the estimates
\begin{equation*}
 \|R_N-I\|_{\mathcal L(L^q(\R))}\le\frac{C}{N},
 \qquad
 \|R_{N+1}-R_N\|_{\mathcal L(L^q(\R))}
 \le\frac{C}{N^2}.
\end{equation*}
Together with bounds for the angular partial-sum projections and Abel
summation, Lemma~\ref{lem:assembly-generic} then yields boundedness and bounded invertibility of
$\mathcal T_m$ on $Y_m\subset\mathrm{L}^q(\mathbb R\times\mathbb T)$.
These estimates apply to all sufficiently large $N$. Each 
frequency $N<|b|$ contributes one bounded multiplier and its inverse, and
there are only finitely many such frequencies. 
At the admissible endpoint
$b=-\mu_N$ it is more convenient to work with $S_N$, since $T_N$ has a pole at $z=i\alpha$,
see Lemma~\ref{lem:end-Tplus}.
On $L^q(\R)$ the multiplier theorem uses only the real-line symbols, so $T_N(D)$ and $S_N(D)$ remain bounded inverses.

Next, we have to address a few  technical points to make the above derivation rigorous: The equalities in \eqref{eq:commutator_vanishes} and \eqref{eq:product_rule} have to hold for functions in $L^q(\R)$. Therefore, we need to extend the involved operators $T_N(D)$ and $T_w := wT_N(D+i\alpha)w^{-1}$ to the larger space $\mathrm{W}^{-1,q}(\R)+L_w^q(\R)$, where $L_w^q(\R)=wL^q(\R)$. Lemma~\ref{lem:compatibility} gives this extension in the
strict and outer regimes of $b$. At the negative endpoint $b=-\mu_N$, Lemma~\ref{lem:endpoint}
instead extends $S_N(D)$ injectively.

\smallskip 

The final factor $E_m$ acts on the $n$th coefficient as
$E_nv=e^{in\beta w}v$. Another application of the product rule gives
\begin{equation*}
 E_nG_n=(\alpha^{-1}iD+c)E_n,
\end{equation*}
which completes the formal similarity transform.
Fej\'er approximation then combines the mode-by-mode identities on $Y_m$,
establishing~\eqref{eq:intro-explicit-similarity}, including its domain
identity, for $\mathcal S_m=E_m\mathcal T_m\mathcal U_m$.

\medskip 

\subsection{Related literature}
The question addressed here lies at the intersection of vortex stability,
self-similar dynamics, and uniqueness for weak Euler flows. In~\cite{Yudovich} 
Yudovich proved uniqueness for solutions to the 2D Euler equation in vorticity form in $\mathrm{L}^1(\R^2) \cap \mathrm{L}^\infty(\R^2)$. Vishik~\cite{VishikI,VishikII} showed that, for the forced
equation, uniqueness can fail with vorticity in $L^1\cap L^p$ for every
prescribed $2<p<\infty$. A central ingredient in his proof is a smooth radial vortex with an unstable
linearized mode. The monograph~\cite{Vishik} develops this mechanism from
a dynamical-systems viewpoint and explains how a trajectory approaching a
self-similar profile backward in time can produce distinct physical
solutions with the same initial data. The distinction between backward
self-similar convergence and the physical initial data is essential for
the homogeneous profile considered here.

The use of self-similar spectral instability as a route to nonuniqueness
also appears in Jia and \v Sver\'ak~\cite{JiaSverak}, who give sufficient
spectral conditions for nonuniqueness in the Navier--Stokes energy class.
Albritton, Bru\'e and Colombo~\cite{ABC} subsequently construct nonunique
Leray solutions for a forced three-dimensional Navier--Stokes equation by
an unstable profile. These works concern different equations or
background profiles; however, they maintain their relevance here in the methodological sense. In the Euler
setting, the exact power law is a natural candidate because it is stationary
both before and after the self-similar change of variables and requires no
force to sustain the background. Section~1.1 of~\cite{Vishik} explicitly
raises this possibility, before turning to a smooth profile with power-law
decay and an appropriate forcing.

There are now several complementary constructions of the unstable vortex
used in the forced problem. Castro, Faraco, Mengual and
Solera~\cite{CFMS} begin with a piecewise constant unstable vortex,
regularize it to a smooth compactly supported profile, and obtain a
simplified proof of Vishik's theorem. Dolce and Mescolini~\cite{DM}
construct an unstable eigenpair directly in self-similar variables and use
a force adapted to that eigenpair to cancel the nonlinear interaction.
This yields two solutions without constructing an entire unstable
manifold. Such smooth, suitably forced profiles must be distinguished
from the exactly homogeneous, unforced vortex \eqref{eq:base}; instability
of the former does not imply instability of the latter in a prescribed
operator domain.

The direct predecessor of the present analysis is our previous
work~\cite{BC}. Its Theorems~1.1--1.2 treat the Hilbert space $q = 2$ with weight $\gamma=2+\alpha$, with $m\ge2$
for $0<\alpha<2$, and $m=1$ for $0<\alpha<2-\sqrt2$. We obtained a
quasi-contractive self-similar semigroup and a physical isometric group,
as well as unweighted spectral bounds and single-mode $L^q$ estimates. Here the bounded similarities are assembled
in the actual product $L^q$ norm, and both maximal domains and the exact
spectra are identified. For the stream function used here, the
full-space Hilbert range extends to $0<\alpha\le2/3$.
The unweighted conjecture in~\cite[Section~1.4]{BC}
is addressed by {Corollary~\ref{cor:unweighted}}.

A particularly relevant caution is \cite[Remark~1.4]{DM}, which exhibits
first-angular-mode solutions of the formal power-law linearization with
arbitrary positive time powers and discusses their failure to yield the
desired forced nonuniqueness theorem. The construction uses a harmonic
term in the stream function. It is not a counterexample to the group
uniqueness proved here: its nonzero homogeneous vorticity perturbation,
proportional to $r^{-1-\alpha}\cos\theta$, belongs to none of the global
single-power-weighted spaces $X$ with $1<q<\infty$. Indeed, its radial
norm would require the same power of $r$ to be integrable at both zero and
infinity. Moreover, harmonic additions are not free parameters in
\eqref{eq:physical-stream-choice}. This comparison illustrates why a
formal differential expression, a choice of stream function, and a maximal
operator domain cannot be interchanged in a spectral assertion.

Another line of work studies mixing and inviscid damping around circular
flows. Coti Zelati and Zillinger~\cite{CZ} treat degenerate circular and
shear flows, including the point vortex and classes of power-law circular
flows, through weighted Sobolev estimates adapted to their degeneracies.
Bedrossian, Coti Zelati and Vicol~\cite{BCV} establish linear vortex
axisymmetrization, velocity decay, and vorticity depletion for a class of
smooth radially decreasing vortices. Ionescu and Jia~\cite{IJlinear}
develop the spectral-density analysis of linear vortex symmetrization;
their work near point vortices~\cite{IJpoint} also gives nonlinear
axisymmetrization for small, suitably regular perturbations. These results
address spatial regularity, velocity decay, or weak asymptotics rather
than the exact weighted-$L^q$ spectra of the singular homogeneous profile
and its self-similar generator. They are complementary to the present
group bounds: phase mixing may cause velocity decay while vorticity
remains bounded in its underlying Lebesgue norm. The explicit conjugacy
constructed here suggests a route to linear inviscid damping for the
power-law vortex: one could combine its oscillatory physical evolution
with suitable regularity estimates and the Biot--Savart law. Obtaining
velocity decay would require additional assumptions and estimates; it is
not asserted by the present $L^q$ group bounds.

Nonradial self-similar Euler profiles provide further alternatives to a
radial power-law background. Elling~\cite{Elling} constructs self-similar
flows with mixed-sign vorticity arranged in algebraic spirals. Shao, Wei
and Zhang~\cite{SWZ} obtain spiral solutions for homogeneous initial
vorticity with $m$-fold symmetry, $m\ge2$, under an angular dominance
condition. Choi~\cite{ChoiSpiral} removes the rotational-symmetry
assumption in a perturbative spiral construction. These existence results
concern genuinely nonradial profiles; they do not follow from an unstable
eigenmode of the radial operator studied here. They also show why a
conclusion about one homogeneous radial linearization cannot be read as
an exclusion of self-similar Euler dynamics in general.

More recent constructions further separate the relevant settings.
Choi~\cite{ChoiLarge} constructs forward self-similar solutions for
arbitrary $C^1$, divergence-free, $(-\delta)$-homogeneous velocity data on
the punctured plane, $0<\delta<1$, without a smallness or sign condition;
the critical vorticity control is in a Lorentz space, not a global
strong Lebesgue space. Choi and the second author~\cite{ChoiCoiculescu} study
homogeneous self-similar solutions with several stagnation points of the
pseudo-velocity, allowing velocity cusps along rays. In a different
direction, the second author~\cite{CoiculescuIllposed} proves linear ill-posedness
around a class of nonradial homogeneous steady states in symmetric
unweighted $L^2$ spaces. The background profile and the realization must
therefore be specified before transferring a stability or ill-posedness
conclusion between these problems.

Galeati~\cite{Galeati} proves uniqueness for Baire-generic finite-energy
initial velocities among admissible measure-valued solutions. Our result
instead identifies explicit singular radial initial vorticities for which
uniqueness holds among renormalized weak solutions, without assuming finite
total kinetic energy.

Finally, failure of the radial unstable-mode strategy is not a general
uniqueness principle. Bru\'e, Colombo and Kumar~\cite{BCK} obtain
nonuniqueness for the unforced two-dimensional Euler equation, with
finite-energy velocities and vorticity in $L^\infty_tL^p_x$ for some
$p>1$, by a convex-integration construction. This is a different
mechanism than perturbing the power-law vortex through its linearized
group. Our nonlinear uniqueness theorem applies to the specified renormalized
class around radial vortices whose vorticity has a single sign and
radially nonincreasing modulus, and does not cover every weak solution
admitted by other constructions.
Alongside it, the explicit similarities identify the symmetric and cutoff
linearizations, their maximal domains, exact groups and spectra, and the
obstruction to zero physical initial data for nonzero linear orbits.

\smallskip 

Renormalization is not automatic in general. 
On $\T^2$, Bru\'e, Colombo and Kumar~\cite{BCK} construct nonunique weak solutions with vorticity in $C_tL^p$, for
  some $p>1$, including weak solutions that are not renormalized; the threshold
  exponent above which every weak solution is renormalized is open \cite{BCK}. For
  $2<p<\infty$, Mengual~\cite{Mengual} constructs infinitely many admissible weak
  solutions with bounded velocity from $L^1\cap L^p$ data, obtained by truncating
  the velocity of a power-law vortex; that vorticity changes sign, and the
  solutions are not shown to have vorticity in $L^p$ for $t>0$. With a force,
  nonuniqueness is known for $2<p<\infty$ \cite{VishikI,VishikII,Vishik}, even for
  zero initial vorticity \cite{Vishik}, and for every finite $p\ge1$, with
  vorticity in $L^\infty_t(L^p\cap\dot H^{-1})$, by Castro, Faraco, Mengual and
  Solera~\cite{CFMS-SQG}.

  In a recent two-part work, the second author~\cite{CoiculescuEulerI,CoiculescuEulerII}
constructs two renormalized weak solutions of the unforced Euler equations
on $\mathbb{R}^2$ from the same radial, nonnegative vorticity in
$L^1\cap L^p$ for every $1\le p<\infty$. The proof combines vortex-ring
instability with a compactness argument to produce a nonstationary solution
alongside the stationary one. The initial vorticity is supported on
separated annuli and fails the radial monotonicity assumption of our
uniqueness theorem. See also~\cite{ChoiEuler,HouEtAlEuler,PappaletteraSorella} for similar recent results.
For the unforced three-dimensional Navier--Stokes equations, Buckmaster,
Coiculescu and Li~\cite{BuckmasterCoiculescuLi} use a growing Floquet mode
of an exact discretely self-similar flow to construct a continuum of
suitable Leray--Hopf solutions from a common compactly supported initial
velocity that is axisymmetric without swirl. See also~\cite{IonescuJiaPalasekI, CadiotIonescuJiaPalasekII} for similar recent results. In forthcoming work \cite{BC2}, we offer a short proof of the non-uniqueness of solutions of the Euler equations from integrable vorticity following the approach of Vishik applied to a discretely self-similar background solution.

\subsection[Structure of the article]{Structure of the Article}
Section~\ref{sec:well-defined} specifies the stream functions and maximal
operators and treats the interpretation at the origin.
Section~\ref{sec:angular} defines the angular spaces and projections and
proves the abstract technical assembly lemmas. Section~\ref{sec:normalization}
constructs the isomorphisms $\mathcal U_m,\mathcal T_m$ and $E_m$.
Section~\ref{sec:selfsimilar} identifies the operator similar to $L_{ss,m}$ and establishes its spectral and generation properties. Section~\ref{sec:physical}
proves the corresponding results for $L_\phi$ and the rescaling identity
relating the two evolutions.
Section~\ref{sec:radial-uniqueness} proves nonlinear uniqueness for radial
monotone vortices and its power-law and integrable-data consequences.

\subsection*{AI use disclosure statement}
During the development of this article, the authors used OpenAI Codex (GPT-6 Astra) and Anthropic Claude Opus 5.5 for mathematical exploration,
development of candidate proofs, computational checks,
manuscript drafting and revision, and critical review of arguments.

\noindent
While the overall strategy and main ideas are due to the authors, LLMs assisted us with two crucial technical steps: (i) they obtained an explicit solution to the identity for the symbol of the multiplier \eqref{eq:1}; and (ii) they proposed the idea behind Lemma~\ref{lem:assembly-generic}, which enabled us to extend our earlier result for weighted $L^2$ spaces to the full weighted $L^q$ scale. 

\smallskip 

\noindent
The authors checked all mathematical arguments
retained in the final work and take full responsibility for its contents.

\subsection*{Acknowledgments}
This work started when both authors were at Princeton University. 
We thank Princeton University for its warm hospitality and support. 
TB acknowledges the support of the DFG Walter-Benjamin Fellowship no. 
538212014.
MPC acknowledges the support of the National Science Foundation in the form of an NSF Graduate Research Fellowship. MPC also acknowledges support at New York University through a generous
Simons Society of Fellows Junior Fellowship. Simons Foundation International funds the fellowship,
and the Simons Foundation administers it.

\section{The operators are well-defined}

\label{sec:well-defined}

We use the fixed spaces $X$, $X_m$ and $X_m^{\mathrm{cut}}$ from
\eqref{eq:weighted-norm}--\eqref{eq:Xcut}. Set
\begin{equation}\label{eq:aux-parameters}
 a=\alpha(2-\alpha),\qquad \kappa=\frac{\gamma+2}{q},\qquad
 \mu_N=\sqrt{N^2-a}\quad(N\ge1).
\end{equation}
The parameters $b,c$ remain those of \eqref{eq:parameters}; in particular,
$b=2-\kappa$ and $c=1-\kappa/\alpha$.

\subsection{The stream function on a single angular mode}\label{sec:stream-modes}

Set $s=\log r$ and write $v(s)=u(e^s)$ for a radial function
$u$. We identify $u$ with this logarithmic representative when specifying
its space. On the $s$-line we use $L^q(\R)$ with measure $\dd s$ and set
\[
 L_\gamma^q(\R):=L^q(\R,e^{(\gamma+2)s}\dd s),\qquad
 \|v\|_{L_\gamma^q(\R)}^q
 =\int_\R |v(s)|^q e^{(\gamma+2)s}\dd s
 =\int_0^\infty |u(r)|^q r^\gamma\,r\dd r .
\]
Thus $L_\gamma^q(\R)$ is the radial coefficient space in logarithmic
coordinates, with $r^\gamma$ weighting the polar measure $r\dd r$.
The origin corresponds to $s\to-\infty$. Write $D=-i\partial_s$.
In terms of the radial representative, the isometry and its inverse are
\begin{equation}\label{eq:scalar-log}
 \mathcal U:L_\gamma^q(\R)\to L^q(\R),\qquad
 (\mathcal Uu)(s)=e^{\kappa s}u(e^s),\qquad
 (\mathcal U^{-1}g)(r)=r^{-\kappa}g(\log r).
\end{equation}
We use $\mathcal U$ also for this change of variables on functions
$h(r,\theta)$, with $\theta$ fixed. Thus $(\mathcal Uh)_n=\mathcal U(h_n)$
for every angular Fourier coefficient $h_n$.
The change of variables $r=e^s$ proves
$\|{\mathcal U}u\|_{{L^q(\R)}}=\|u(e^\cdot)\|_{L_\gamma^q(\R)}$.
For an integer $n\ne0$, let $N=|n|$ and define
\[
 \Delta_nf=f''+r^{-1}f'-n^2r^{-2}f,\qquad
 P_N(z)=(iz+b)^2-N^2.
\]
The stream function coefficient $f_n$ is determined by the Poisson equation and the natural weighted integrability condition
\begin{equation}\label{eq:physical-stream-choice}
 \Delta_nf_n=h_n,\qquad \bigl[s\mapsto e^{-2s}f_n(e^s)\bigr]\in L_\gamma^q(\R).
\end{equation}
Here $h_n$ is given by
\eqref{eq:angular-coefficients-intro}. The prescription can first be read for a
single input $h(r,\theta)=u(r)e^{in\theta}$, with $h_n=u$.

\begin{lemma}\label{lem:stream-scalar}
Fix $1<q<\infty$, $b\in\R$ and $N\ge1$. If $b\ne\pm N$, then
\[
 P_N(D):W^{2,q}(\R)\to L^q(\R)
\]
is bijective with bounded inverse. In particular, there exists a unique solution to
\eqref{eq:physical-stream-choice}. It is given by
\begin{equation}\label{eq:stream}
 \psi_n=P_N(D)^{-1}{\mathcal U}h_n,\qquad
 f_n(e^s)=e^{bs}\psi_n(s).
\end{equation}
If $|b|<N$, then
\begin{equation}\label{eq:P}
 (P_N(D)^{-1}g)(s)
 =-\frac1{2N}\int_\R e^{-b(s-t)-N|s-t|}g(t)\dd t .
\end{equation}
For every $b\ne\pm N$, the inverse satisfies
\begin{equation}\label{eq:Pinversebound}
 \|P_N(D)^{-1}\|_{\mathcal L(L^q(\R))}\le\frac1{|N^2-b^2|}.
\end{equation}
\end{lemma}
\begin{proof}
For a real number $d\ne0$, the inverse of $iD+d$ is convolution with
\[
 k_d(s)=
 \begin{cases}
 e^{-ds}\mathbf1_{(0,\infty)}(s),&d>0,\\
 -e^{-ds}\mathbf1_{(-\infty,0)}(s),&d<0.
 \end{cases}
\]
It maps $L^q(\R)$ into $W^{1,q}(\R)$. Composing the inverses for $d=b-N$ and
$d=b+N$ gives a bounded inverse of $P_N(D)$ into $W^{2,q}(\R)$.
No nonzero solution of the homogeneous equation belongs to $L^q(\R)$.
Writing $f_n(e^s)=e^{bs}\psi_n(s)$ gives
\[
 (\Delta_nf_n)(e^s)=e^{(b-2)s}P_N(D)\psi_n(s).
\]
Since $b-2=-\kappa$, this proves \eqref{eq:stream}, including the integrability
condition and uniqueness. Convolution of the first-order kernels gives
\eqref{eq:P} when $|b|<N$. For $b\ne\pm N$, Young's inequality gives
\eqref{eq:Pinversebound} from $\|k_{b-N}\|_1\cdot\|k_{b+N}\|_1
=|b-N|^{-1} \cdot |b+N|^{-1} =|b^2-N^2|^{-1}$.
\end{proof}

For $b\ne\pm N$, define the bounded radial operator
\begin{equation}\label{eq:radial-K}
 K_N:L_\gamma^q(\R)\to L_\gamma^q(\R),\qquad
 K_N={\mathcal U}^{-1}P_N(D)^{-1}{\mathcal U}.
\end{equation}
Thus $K_Nh_n=r^{-2}f_n$. For $|b|<N$, its formula in polar coordinates is
\[
 (K_Nu)(r)=-\frac1{2N}
 \left(r^{-N-2}\int_0^r\rho^{N+1}u(\rho)\dd\rho
       +r^{N-2}\int_r^\infty\rho^{1-N}u(\rho)\dd\rho\right).
\]
For annular data the formula gives the usual inverse Laplacian on
the $n$th angular mode, multiplied by $r^{-2}$. Applying $\nabla^\perp$
to $f_n(r)e^{in\theta}$ recovers the Biot--Savart velocity on that mode.
The stream function at radius $r$ receives contributions from both $0<\rho<r$
and $r<\rho<\infty$. 
For $|b|>N$, both first-order
kernels in the proof of Lemma~\ref{lem:stream-scalar} are supported on the
same half-line. Their convolution is the one-sided Green's function of $P_N(D)$.
Thus the stream function at $r$ depends only on smaller radii when $b>N$
and only on larger radii when $b<-N$. The requirement $r^{-2}f_n\in L_\gamma^q(\R)$ selects the solution of $\Delta_n f_n=h_n$.

For $b>N$, the Green's function of $P_N(D)$ is
\[
 \frac1{2N}\bigl(e^{-(b-N)s}-e^{-(b+N)s}\bigr)\mathbf1_{s>0},
\]
whereas for $b<-N$ it is
\[
 \frac1{2N}\bigl(e^{-(b+N)s}-e^{-(b-N)s}\bigr)\mathbf1_{s<0}.
\]

For $b\ne\pm N$, the inverse $P_N(D)^{-1}$ maps $L^q(\R)$ boundedly
into $W^{2,q}(\R)$ and satisfies~\eqref{eq:Pinversebound}. Otherwise this fails as the following result shows. 

\begin{lemma}[The resonances $b=N$ and $b=-N$]\label{lem:res}
For $b=\pm N$, $g\in L^q(\R)$ admits a solution
$\psi\in W^{2,q}(\R)$ of $P_N(D)\psi=g$ if and only if $g$ has a
primitive in ${L^q(\R)}$. In particular, no $g\in C_c^\infty(\R)$ of
nonzero integral admits such a solution.
\end{lemma}
\begin{proof}
At $b=\pm N$ the factorization {used} in the proof of Lemma~\ref{lem:stream-scalar} becomes
$P_N(D)=iD(iD+2b)$. From a solution $\psi\in W^{2,q}(\R)$ one obtains
a primitive $F=(iD+2b)\psi\in L^q(\R)$. Conversely, $G \in L^q(\R)$  with $G ' = g \in L^q(\R)$ belongs to $W^{1,q}(\R)$, and $(iD+2b)^{-1}G$ belongs to
$W^{2,q}(\R)$ and solves the equation. 

For $g\in C_c^\infty(\R)$ we have $\supp(g) \subset [-R,R]$. We define $c_{\pm} = G(x_{\pm})$ with $x_- < -R < R < x_+$ for $G' = g$. Assume $G \in L^q(\R)$, then $c_{\pm} = 0$ and hence
\begin{equation*}
	0 = c_+ - c_- = G(x_+) - G(x_-) = \int_{-R}^R g(s) \, ds 
	= \int_{\R} g(s) \, ds 
\end{equation*}
and the claim follows.
\end{proof}

At $b=\pm N$, it is bounded invertibility on the full prescribed radial
space that fails; this does not mean that the differential equation cannot
be solved for any datum. Indeed, $P_N(D)=iD(iD\pm2N)$ then has a zero-frequency
factor. For a nonzero $\chi\in C_c^\infty(\R)$, the functions
$\psi_L(s)=L^{-1/q}\chi(s/L)$ have constant $L^q(\R)$ norm, whereas
$\|P_N(D)\psi_L\|_{L^q(\R)}=O(L^{-1})$ as $L\to\infty$. Hence an estimate
$\|\psi\|_{L^q(\R)}\le C\|P_N(D)\psi\|_{L^q(\R)}$, and therefore a bounded inverse
on all of $L^q(\R)$, is impossible. Particular data may still admit solutions,
but the notation $\Delta^{-1}$ alone no longer specifies a bounded
solution operator in these weighted spaces.

For a fixed pair $(q,\gamma)$, an exceptional nonzero mode $b=\pm N$ exists exactly when
\begin{equation}\label{eq:exceptional-pairs}
 \gamma=qk-2\quad\text{for some }k\in\Z\setminus\{2\},
 \qquad N=|2-k|.
\end{equation}
For a fixed $\gamma$, some $q>1$ permits such a mode if and only if
$\gamma\in(-\infty,-3)\cup\{-2\}\cup(-1,\infty)$: these ranges correspond to $k\le-1$, $k=0$, and $k\ge1$. At $\gamma=-2$ every $q>1$ is exceptional at $N=2$. Otherwise the possible exponents are $q=(\gamma+2)/k>1$ with $k\in\Z\setminus\{0,2\}$.

\smallskip 

Lemma~\ref{lem:res} characterizes the compatible data at these
weights by their unique primitive $G\in L^q(\R)$. One can therefore strengthen the source norm to
$\|g\|_q+\|G\|_q$ on this proper compatibility class. Alternatively,
one might control derivatives of the transformed stream function and
fix its remaining homogeneous part by a boundary condition. These are
possible formulations, not generation or Euler uniqueness assertions
proved here. In particular, adding a constant to $\psi$ adds the
harmonic mode $r^b e^{in\theta}$ to the original stream function, so it
can change the velocity. 
A different choice of stream function is acceptable
as the definition of a different closed operator, but its identification
with the usual Biot--Savart velocity requires checking the boundary and
integrability conditions separately. The inverse rule of this paper
does not assign an operator at these resonant weights. 

\subsection{The symmetric realization}

Assume $|b|\notin\{jm:j=1,2,\ldots\}$, so the Laplacian has an inverse on every nonzero symmetric mode under condition~\eqref{eq:physical-stream-choice}. Using the angular coefficients defined in
\eqref{eq:angular-coefficients-intro}, we define on finite angular sums in $X_m$
\begin{equation}\label{eq:Ksym}
 \mathcal K_mh
 :=\sum_{n\in m\Z\setminus\{0\}}(K_{|n|}h_n)(r)e^{in\theta},
 \qquad (\mathcal K_mh)_0=0.
\end{equation}
The next lemma supplies the continuous extension used in this formula for
general data. With this stream function prescription, the linearizations
\eqref{eq:formal} become, for $h\in X_m$,
\begin{equation}\label{eq:physical-maximal-definitions}
 \begin{aligned}
 \mathscr L_\phi h&=-\beta r^{-\alpha}\partial_\theta(h+a\mathcal K_mh),\\
 \mathscr L_{ss}h&=h+\alpha^{-1}r\partial_rh+\mathscr L_\phi h.
 \end{aligned}
\end{equation}
Their maximal realizations are the operators defined in
\eqref{eq:intro-domains}. The right-hand sides are distributions on
$\R^2\setminus\{0\}$; neither summand of $\mathscr L_{ss}h$ is required
to belong to $X_m$ separately. The additional whole-plane distributional
interpretation is established under the sufficient Hilbert-space
hypotheses in Proposition~\ref{prop:origin}.

\begin{lemma}\label{lem:well-defined-sym}
Fix $0<\alpha<2$, $1<q<\infty$, {$\gamma\in\R$}, and $m\ge1$ with
$|b|\notin\{jm:j=1,2,\ldots\}$. The formula \eqref{eq:Ksym} defines a bounded map
$\mathcal K_m:X_m\to X_m$, with
\[
 \|\mathcal K_m\|_{\mathcal L(X_m)}
 \le\sum_{n\in m\Z\setminus\{0\}}\frac1{|n^2-b^2|}<\infty.
\]
The expressions \eqref{eq:physical-maximal-definitions}, with the maximal
domains \eqref{eq:intro-domains}, are closed densely defined operators on $X_m$. They agree with \eqref{eq:formal}, with the stream function specified by \eqref{eq:physical-stream-choice} on each nonzero mode. On the radial
subspace, $L_{\phi,m}=0$ and $L_{ss,m}=1+\alpha^{-1}r\partial_r$.
\end{lemma}
\begin{proof}
The angular projections are contractions by Jensen's inequality in
$\theta$. The angular Fej\'er means
\[
 \sum_{|n|\le j}\left(1-\frac{|n|}{j+1}\right)\Pi_n^Xh
\]
converge to $h$ in $X$: for almost every $r$, this is the usual
$L^q(\T)$ convergence, and their contraction bound allow dominated
convergence in the radial measure $r^{\gamma+1}\dd r$.
They preserve the admissible frequencies in both $X_m$ and
$X_m^{\mathrm{cut}}$. Thus finite angular sums are dense in these spaces.
Together with
\eqref{eq:Pinversebound}, this proves operator-norm convergence of
\eqref{eq:Ksym} and the asserted bound. The advection calculation on a mode is
\[
 -\bar v\cdot\nabla(h_ne^{in\theta})
 -v_h\cdot\nabla\bar\omega
 =-in\beta r^{-\alpha}(h_n+ar^{-2}f_n)e^{in\theta}.
\]
On the radial mode both terms vanish. This proves the agreement of the
expressions, first on finite angular sums and then distributionally.

Convergence in $X_m$ implies convergence in distributions on every compact
annulus. The boundedness of $\mathcal K_m$ therefore makes each expression
continuous from $X_m$ to these distributions. If $h_j\to h$ and
$Lh_j\to g$ in $X_m$, then $Lh=g$ in distributions. Hence $h\in\Dom(L)$ and
$Lh=g$.

For density, on a nonzero mode take vorticity coefficients
$h_n={\mathcal U}^{-1}P_N(D)\varphi$, where
$\varphi\in C_c^\infty(\R)$. After the weighted change of variables,
${\mathcal U}h_n=P_N(D)\varphi$ and the selected stream function coefficient
$e^{-bs}f_n(e^s)$ is $\varphi$. The transformed operator expressions are
then smooth and compactly supported, so $h_ne^{in\theta}$ belongs to both
maximal domains. Since $C_c^\infty$ is dense in $W^{2,q}$ and $P_N(D)$ is an
isomorphism onto $L^q(\R)$, these vorticity coefficients are dense on each mode. On the radial
mode use ${\mathcal U}^{-1}C_c^\infty(\R)$. Finite angular approximation then
proves density in $X_m$.
\end{proof}

\subsection{The cutoff realization}

Assume $|b|\notin\{m,m+1,\ldots\}$. On finite angular sums in $X_m^{\mathrm{cut}}$, define
\begin{equation}\label{eq:Kcut}
 \mathcal K_m^{\mathrm{cut}}h
 :=\sum_{|n|\ge m}(K_{|n|}h_n)(r)e^{in\theta},
 \qquad (\mathcal K_m^{\mathrm{cut}}h)_0=0.
\end{equation}
For $h\in X_m^{\mathrm{cut}}$, the stream function selected by
$\mathcal K_m^{\mathrm{cut}}$ gives
\[
 \mathscr L_\phi h
 =-\beta r^{-\alpha}\partial_\theta(h+a\mathcal K_m^{\mathrm{cut}}h),
 \qquad
 \mathscr L_{ss}h=h+\alpha^{-1}r\partial_rh+\mathscr L_\phi h.
\]
The cutoff operators have their own maximal domains:
\begin{equation}\label{eq:physical-maximal-cut}
 \begin{aligned}
 \Dom(L_{\phi,m}^{\mathrm{cut}})
 &=\{h\in X_m^{\mathrm{cut}}:\mathscr L_\phi h\in X_m^{\mathrm{cut}}\},
 &L_{\phi,m}^{\mathrm{cut}}h&=\mathscr L_\phi h,\\
 \Dom(L_{ss,m}^{\mathrm{cut}})
 &=\{h\in X_m^{\mathrm{cut}}:\mathscr L_{ss}h\in X_m^{\mathrm{cut}}\},
 &L_{ss,m}^{\mathrm{cut}}h&=\mathscr L_{ss}h.
 \end{aligned}
\end{equation}

The same construction on all retained frequencies is needed to treat data
with low angular modes removed without requiring rotational symmetry.
\par\nopagebreak[4]
\begin{corollary}\label{cor:well-defined-cut}
Fix $0<\alpha<2$, $1<q<\infty$,  {$\gamma\in\R$}, and $m\ge1$ with
$|b|\notin\{m,m+1,\ldots\}$. Then $\mathcal K_m^{\mathrm{cut}}$ extends to a bounded map on
$X_m^{\mathrm{cut}}$, with
\[
 \|\mathcal K_m^{\mathrm{cut}}\|_{\mathcal L(X_m^{\mathrm{cut}})}
 \le\sum_{|n|\ge m}\frac1{|n^2-b^2|}<\infty.
\]
The formulas \eqref{eq:physical-maximal-cut} define closed densely defined
operators on $X_m^{\mathrm{cut}}$. Their restrictions to $X_m$ are exactly the
symmetric realizations, including their domains:
\[
 \begin{aligned}
 \Dom(L_{\phi,m})&=\Dom(L_{\phi,m}^{\mathrm{cut}})\cap X_m,
 &L_{\phi,m}&=L_{\phi,m}^{\mathrm{cut}}|_{X_m},\\
 \Dom(L_{ss,m})&=\Dom(L_{ss,m}^{\mathrm{cut}})\cap X_m,
 &L_{ss,m}&=L_{ss,m}^{\mathrm{cut}}|_{X_m}.
 \end{aligned}
\]
\end{corollary}
\begin{proof}
Use the sum over all $|n|\ge m$ in the proof of
Lemma~\ref{lem:well-defined-sym}, using the angular Fej\'er approximation established there, which also preserves the cutoff condition. The resulting expressions preserve symmetry
and agree with the symmetric expressions on $X_m$. This also proves both
stated domain identities. 
\end{proof}

\subsection{Scalar operators and analytic conventions}

On a single nonzero mode, the same stream function prescription is available whenever
$b\ne\pm N$. Define the bounded multiplier
{\begin{equation}\label{eq:H}
 H_N(D)=I+aP_N(D)^{-1},\qquad
 H_N(z)=\frac{(iz+b)^2-\mu_N^2}{(iz+b)^2-N^2},
 \qquad w(s)=e^{-\alpha s}.
\end{equation}}
On the $n$th angular mode, ${\mathcal U}$ turns the two original linearized
operators into scalar operators on ${L^q(\R)}$: $B_n$ is the transform of
$L_\phi$, while $C_n$ is the transform of $L_{ss}$. The factor $H_N(D)$
contains precisely the nonlocal contribution from the velocity induced by
the perturbation. Their expressions and maximal domains after this weighted
change of variables are
{\begin{equation}\label{eq:modal-definitions}
 \begin{aligned}
 B_ng&=-in\beta wH_N(D)g,
 &\Dom(B_n)&=\{g\in {L^q(\R)}:B_ng\in {L^q(\R)}\},\\
 C_ng&=\alpha^{-1}\partial_sg+cg-in\beta wH_N(D)g,
 &\Dom(C_n)&=\{g\in {L^q(\R)}:C_ng\in {L^q(\R)}\}.
 \end{aligned}
\end{equation}}
Removing the nonlocal factor $H_N(D)$ gives simpler comparison operators:
$M_n$ retains only multiplication by the angular transport coefficient,
and $G_n$ additionally retains the self-similar radial transport. The
similarity transform constructed below will turn $B_n,C_n$ into these
models, whose explicit dynamics can then be read off directly. Define
\begin{equation}\label{eq:scalar-models}
 \begin{aligned}
 M_ng&=-in\beta wg,
 &\Dom(M_n)&=\{g\in {L^q(\R)}:-in\beta wg\in {L^q(\R)}\},\\
 G_ng&=\alpha^{-1}iDg+cg-in\beta wg,
 &\Dom(G_n)&=\{g\in {L^q(\R)}:G_ng\in {L^q(\R)}\}.
 \end{aligned}
\end{equation}
Their formulas do not require the admissibility condition on $b$.
The corresponding isometric multiplication map and its inverse are
\[
 E_n:{L^q(\R)}\to {L^q(\R)},\qquad
 (E_ng)(s)=e^{in\beta w(s)}g(s),\qquad
 (E_n^{-1}g)(s)=e^{-in\beta w(s)}g(s).
\]

Our Fourier transform convention is
{\[
 \widehat g(\xi)=\int_\R e^{-i\xi s}g(s)\dd s,
 \qquad \widehat{M(D)g}(\xi)=M(\xi)\widehat g(\xi).
\]}
A multiplier is defined first on the Schwartz space $\mathcal S(\R)$ and then
extended continuously when it is bounded on ${L^q(\R)}$. This construction does
not replace the norm of the function by a norm of its Fourier transform.
For $k=1,2$, $W^{k,q}(\R)$ consists of the ${L^q(\R)}$ functions with their first
$k$ distributional derivatives in ${L^q(\R)}$.

For a Banach space $\mathscr V$, write $\mathcal L(\mathscr V)$ for its bounded
linear operators. If $A:\Dom(A)\subset\mathscr V\to\mathscr V$ is closed,
its resolvent set consists of those $\lambda\in\C$ for which
$\lambda-A$ is bijective with bounded inverse on $\mathscr V$; its spectrum
$\sigma(A)$ is the complement, and its point spectrum $\sigma_p(A)$ is the
set of eigenvalues. We use
\[
 s(A)=\sup\{\Rea\lambda:\lambda\in\sigma(A)\},\qquad
 \omega_0(A)=\inf\{\omega\in\R:\exists M\ge1\ 
 \forall t\ge0,\ \|e^{tA}\|\le Me^{\omega t}\}.
\]

A strongly continuous semi-group on a Banach space $X$ is a family $(T(t))_{t \geq 0}$ of bounded operators $\mathcal{L}(X)$ with $T(0)=I$ and $T(t+s) = T(t) T(s)$, and
$T(t)f\to f$ as $t\to0$ for all $f \in X$. 
Its generator is defined as $A f = \lim_{t \downarrow 0} \frac{T(t)f - f}{t}$ with domain $\Dom(A) := \{ f \in X \colon  \lim_{t \downarrow 0} \frac{T(t)f - f}{t} \in X \text{ exists} \}$. 
Since, the semigroup is uniquely determined by its generator we sometimes write $e^{tA}$ for the semigroup generated by $A$.

\smallskip 

A similarity
$Q:\mathscr V\to\mathscr W$ between two closed operators includes the domain
identity:
\[
 Q\Dom(A)=\Dom(\widetilde A),\qquad QAQ^{-1}=\widetilde A
\]

\subsection{Interpretation at the origin}\label{sec:origin}
The preceding realizations on the punctured plane exist under the respective nonresonance conditions. 
To interpret them in the sense of distributions on the whole plane, we need to check integrability at the origin. For example, H\"older's inequality shows that every function in $L_\gamma^q(\R^2)$ is locally integrable near the origin when $\gamma<2(q-1)$. If this inequality fails, weighted data need not be locally integrable. The following proposition proves this additional interpretation only in the Hilbert case $q=2$, under sufficient conditions that include the original unweighted Hilbert case; no whole-plane identification is asserted here for general $q$.

\begin{proposition}\label{prop:origin}
Fix $0<\alpha<2$,  {$q=2$}, $\gamma\in\R$ and an integer
$m\ge1$ such that
\[
 \alpha<b=1-\gamma/2<\sqrt{m^2-\alpha(2-\alpha)}.
\]
On every nonzero symmetric mode choose the stream function by
\eqref{eq:stream}. For the radial coefficient choose the angular velocity
\[
 v_{\theta,0}(r)=\frac1r\int_0^r\rho h_0(\rho)\dd\rho.
\]
Then $L_{\phi,m}$ and $L_{ss,m}$, with their maximal domains in $X_m$,
agree with the respective realizations of \eqref{eq:formal} in
$\mathcal D'(\R^2)$. In particular, the whole-plane and punctured-plane
maximal domains in $X_m$ coincide.
\end{proposition}
\begin{proof}
Let $\Omega\in X_m$, and let $v$ be its velocity with the choices in the statement. We first show that $v/r$ belongs to the same weighted Hilbert space as $\Omega$. Every nonzero symmetric mode satisfies
$|n|\ge m>\sqrt{m^2-\alpha(2-\alpha)}>b>\alpha$.
Write $\psi_n(s)=e^{-bs}f_n(e^s)$ for the stream function coefficient after
the weighted change of radial variables in \eqref{eq:stream}.
Applying $\mathcal U$ to the radial coefficients of the two components of
$v/r$ gives $in\psi_n$ and $(iD+b)\psi_n$, up to the signs determined by the
convention for $\nabla^\perp$. Since
\[
 |(i\xi+b)^2-n^2|\ge\xi^2+n^2-b^2,
\]
these are bounded multipliers on each mode, with bounds uniform in $n$. Plancherel's theorem allows us to sum the bounds over the angular modes. On the radial mode, write $U_0=\mathcal U\Omega_0$ for the vorticity coefficient after the same weighted change of variables. The transformed angular component $\mathcal U(v_{\theta,0}/r)$ is
\[
 \int_{-\infty}^s e^{-b(s-t)}U_0(t)\dd t.
\]
Its kernel has $L^1$ norm $1/b$, since $b>0$. This proves the claimed bound for $v/r$.

We can also check the divergence and curl across the origin by inserting radial cutoffs. The errors tend to zero with a factor $\varepsilon^b$, so $\operatorname{div}v=0$ and $\operatorname{curl}v=\Omega$ on the whole plane. The stronger inequality $b>\alpha$ is equivalent to $\gamma<2-2\alpha$. By weighted Cauchy--Schwarz, both $r^{-\alpha}\Omega$ and $r^{-\alpha}(v/r)$ are then locally integrable. Thus the terms involving the background velocity and the perturbed velocity in \eqref{eq:formal} define distributions on the whole plane.

For a measurable set $A$, let $\mathbf1_A$ be its indicator function. To compare the two operator domains, insert a radial cutoff which vanishes for $r<\varepsilon$ and equals one for $r>2\varepsilon$. The background velocity is tangential, so it contributes no derivative of this cutoff. The error from the drift is at most
\[
 C\varepsilon^b\|\mathbf1_{\{\varepsilon<r<2\varepsilon\}}\Omega\|_{2,\gamma},
\]
and the error in writing $v\cdot\nabla\bar\omega$ in divergence form is at most
\[
 C\varepsilon^{b-\alpha}
 \|\mathbf1_{\{\varepsilon<r<2\varepsilon\}}(v/r)\|_{2,\gamma}.
\]
Both tend to zero. It follows that the two expressions agree as whole-plane distributions, with no additional term supported at the origin. Their common expression belongs to the weighted $L^2$ space under exactly the same condition, which proves equality of the maximal domains.
\end{proof}

Uniformity in every frequency $|n|\ge m$ also gives a whole-plane
interpretation for the larger cutoff space under the same Hilbert-space
hypotheses.
\par\nopagebreak[4]
\begin{corollary}\label{cor:origin-cut}
Under the parameter assumptions of Proposition~\ref{prop:origin}, choose
the stream function by \eqref{eq:stream} on every $|n|\ge m$, and choose
the same radial velocity as in that proposition. Then
$L_{\phi,m}^{\mathrm{cut}}$ and $L_{ss,m}^{\mathrm{cut}}$ agree with their
whole-plane distributional realizations, including equality of their
maximal domains in $X_m^{\mathrm{cut}}$.
\end{corollary}
\begin{proof}
The multiplier estimates in the preceding proof are uniform for all
$|n|\ge m$. Plancherel's theorem therefore sums them on the cutoff space,
not just over $m\Z$. The radial estimate and the two cutoff-error bounds
are unchanged. This proves the assertion separately for the cutoff
realizations.
\end{proof}

\begin{remark}[The base vortex as a weak velocity solution]
For a velocity $\bar v$ and pressure $p$, the stationary Euler equations are
\[
 \operatorname{div}(\bar v\otimes\bar v)+\nabla p=0,
 \qquad \operatorname{div}\bar v=0,
\]
where $(\bar v\otimes\bar v)_{ij}=\bar v_i\bar v_j$ for $i,j=1,2$. For every $0<\alpha<2$, the velocity in \eqref{eq:base} satisfies these equations in the sense of distributions on $\R^2$. Indeed, $\bar v\in L^2_{\mathrm{loc}}$, and we can choose the pressure to be
\[
 p(r)=\frac{\beta^2}{2-2\alpha}r^{2-2\alpha}\quad(\alpha\ne1),
 \qquad p(r)=\beta^2\log r\quad(\alpha=1).
\]

This pressure is locally integrable on $\mathbb{R}^2$ and makes the pair $(\overline{v},p)$ satisfy the stationary equations away from the origin. To check the equations at the origin, integrate against a smooth test vector: first outside a circle of radius $\varepsilon$. The boundary term from $\bar v\otimes\bar v$ is zero because $\bar v$ is tangential. In the pressure term, the constant value of the test vector at the origin integrates to zero around the circle. The remaining contribution is $O(\varepsilon^2|p(\varepsilon)|)$, which tends to zero. Inside the circle, the integral vanishes because $p$ is locally integrable. Finally, the circulation $2\pi\beta\varepsilon^{2-\alpha}$ tends to zero, so the curl has no atom at the origin. The correction in self-similar coordinates vanishes by homogeneity. This velocity formulation does not require every vorticity-transport product to be absolutely integrable for every $\alpha<2$.

\end{remark}


\section{The space \texorpdfstring{$L^q(\R\times\T)$}{Lq(R x T)} and its angular subspaces}\label{sec:angular}

Let $\T=\R/(2\pi\Z)$ and define
\begin{equation}\label{eq:Y}
 Y:=L^q(\R\times\T,\dd s\dd\theta;\C),\qquad
 \|F\|_Y^q=\int_\R\int_0^{2\pi}|F(s,\theta)|^q\dd\theta\dd s.
\end{equation}
For $\vartheta\in\R$, angular translation is the isometry
\[
 \mathcal R_\vartheta:Y\to Y,\qquad
 (\mathcal R_\vartheta F)(s,\theta)=F(s,\theta+\vartheta).
\]
Its $m$-fold symmetric subspace is
\begin{equation}\label{eq:Ym}
 Y_m:=\{F\in Y:\mathcal R_{2\pi/m}F=F\},\qquad
 \|F\|_{Y_m}:=\|F\|_Y.
\end{equation}
This definition uses translation of the angular coordinate, not a planar
rotation acting on $(s,\theta)$. In particular, it is not the intersection of
$Y$ with the planar space $X_m$.

\subsection[Coefficients, projections and decompositions]{Coefficients, projections and decompositions}

For every $n\in\Z$, define
\begin{equation}\label{eq:angular-cylinder}
 F_n(s)=\frac1{2\pi}\int_0^{2\pi}F(s,\theta)e^{-in\theta}\dd\theta,
 \qquad (\Pi_n^YF)(s,\theta)=F_n(s)e^{in\theta}.
\end{equation}
In the original weighted space, the corresponding definitions, recalling
\eqref{eq:angular-coefficients-intro}, are
\begin{equation}\label{eq:angular-physical}
 h_n(r)=\frac1{2\pi}\int_0^{2\pi}h(r,\theta)e^{-in\theta}\dd\theta,
 \qquad (\Pi_n^Xh)(r,\theta)=h_n(r)e^{in\theta}.
\end{equation}
Thus a subscript $n$ always extracts the scalar coefficient of the $n$th
angular mode: $F_n$ and $h_n$ are functions of $s$ and $r$, respectively.
The corresponding projections onto functions of both variables are
$\Pi_n^YF=F_ne^{in\theta}$ and $\Pi_n^Xh=h_ne^{in\theta}$. When we specify
an operator through $(\mathscr RF)_n$, we are specifying the coefficient of
its $n$th mode projection in this sense.
The single-mode spaces and their norms are
\begin{equation}\label{eq:single-mode-spaces}
 \begin{aligned}
 Y^{(n)}&:=\{g(s)e^{in\theta}:g\in {L^q(\R)}\},
 &\|g(s)e^{in\theta}\|_Y&=(2\pi)^{1/q}\|g\|_{{L^q(\R)}},\\
 X^{(n)}&:=\{u(r)e^{in\theta}:u(e^\cdot)\in L_\gamma^q(\R)\},
 &\|u(r)e^{in\theta}\|_X&=(2\pi)^{1/q}\|u(e^\cdot)\|_{L_\gamma^q(\R)}.
 \end{aligned}
\end{equation}
The cutoff cylinder space is
\begin{equation}\label{eq:Ycut}
 Y_m^{\mathrm{cut}}:=\{F\in Y:F_n=0\text{ for }0<|n|<m\},
 \qquad\|F\|_{Y_m^{\mathrm{cut}}}:=\|F\|_Y.
\end{equation}
Thus
\[
 Y_m=\{F\in Y:F_n=0\text{ for }n\notin m\Z\},\qquad
 Y_m\subsetneq Y_m^{\mathrm{cut}}\subsetneq Y\quad(m>1).
\]
For $m=1$, both spaces equal $Y$. The radial cylinder space is
$Y_{\mathrm{rad}}:=Y^{(0)}$.

Define the bounded angular projections on $Y$ by
\begin{equation}\label{eq:angular-space-projections}
 P_m^{\mathrm{sym}}:=\frac1m\sum_{j=0}^{m-1}\mathcal R_{2\pi j/m},
 \qquad
 P_m^{\mathrm{cut}}:=I_Y-\sum_{0<|n|<m}\Pi_n^Y.
\end{equation}
Their ranges are $Y_m$ and $Y_m^{\mathrm{cut}}$, respectively. In particular,
\[
 Y=Y_m\oplus\ker P_m^{\mathrm{sym}},\qquad
 Y=Y_m^{\mathrm{cut}}\oplus
       \bigoplus_{0<|n|<m}Y^{(n)}.
\]
These are topological direct sums with bounded projections. Equivalently,
\begin{equation}\label{eq:angular-decomposition}
 \begin{aligned}
 Y_m&=Y^{(0)}\oplus
 \overline{\operatorname{span}\{Y^{(n)}:n\in m\Z\setminus\{0\}\}}^{\,Y},\\
 Y_m^{\mathrm{cut}}&=Y^{(0)}\oplus
 \overline{\operatorname{span}\{Y^{(n)}:|n|\ge m\}}^{\,Y}.
 \end{aligned}
\end{equation}
The physical projections are
\begin{equation}\label{eq:physical-space-projections}
 \begin{aligned}
 (P_{m,X}^{\mathrm{sym}}h)(x)
 &:=\frac1m\sum_{j=0}^{m-1}h(R_{2\pi j/m}x),\\
 P_{m,X}^{\mathrm{cut}}&:=I_X-\sum_{0<|n|<m}\Pi_n^X.
 \end{aligned}
\end{equation}
They map $X$ boundedly onto $X_m$ and $X_m^{\mathrm{cut}}$, respectively.
The same direct-sum formulas therefore hold in $X$, using $\Pi_n^X$ and
these projections; also $X_{\mathrm{rad}}=X^{(0)}$.
No orthogonal or $\ell^q$ sum formula for the norm is needed when $q\ne2$.

The Fej\'er operators are the Ces\`aro means of the angular Fourier partial
sums: averaging the projections onto $|n|\le\ell$ for $\ell=0,\ldots,j$
assigns to mode $n$ the weight $1-|n|/(j+1)$. These averages are contractions and converge strongly throughout the
spaces used here. For $j\ge0$, define
\begin{equation}\label{eq:Fejer}
 F_j^Y:=\sum_{|n|\le j}\left(1-\frac{|n|}{j+1}\right)\Pi_n^Y,
 \qquad
 F_j^X:=\sum_{|n|\le j}\left(1-\frac{|n|}{j+1}\right)\Pi_n^X.
\end{equation}

\begin{lemma}\label{lem:angular}
Fix $1<q<\infty$, $\gamma\in\R$ and $m\ge1$. The spaces $Y_m$ and $X_m$
are closed. For every $n\in\Z$, the restrictions of $\Pi_n^Y$ to $Y_m$ and
of $\Pi_n^X$ to $X_m$ are contractions and preserve the respective spaces.
The restrictions
$F_j^Y|_{Y_m}:Y_m\to Y_m$ and $F_j^X|_{X_m}:X_m\to X_m$ are contractions,
and as $j\to\infty$ they converge strongly to the identities on their
respective spaces: for every $F\in Y_m$ and $h\in X_m$,
\[
 \|F_j^YF-F\|_Y\longrightarrow0,\qquad
 \|F_j^Xh-h\|_X\longrightarrow0.
\]
Consequently finite angular sums, with frequencies
in $m\Z$, are dense in the symmetric spaces. The first decomposition in
\eqref{eq:angular-decomposition} holds, and so does its physical counterpart.
\end{lemma}
\begin{proof}
For almost every $s$, apply Jensen's inequality to the convex function
$z\mapsto|z|^q$ and the probability measure $\dd\theta/(2\pi)$:
\[
 |F_n(s)|^q
 \le\frac1{2\pi}\int_0^{2\pi}|F(s,\theta)e^{-in\theta}|^q\dd\theta
 =\frac1{2\pi}\int_0^{2\pi}|F(s,\theta)|^q\dd\theta.
\]
Since $|e^{in\theta}|=1$, integration in $s$ gives
$\|\Pi_n^YF\|_Y^q=2\pi\int_\R|F_n(s)|^q\dd s\le\|F\|_Y^q$.
The proof in $X$ is identical with radial measure $r^{\gamma+1}\dd r$.

To treat the averages, use the Fej\'er kernel
\[
 K_j(\varphi)=\frac1{j+1}
 \left(\frac{\sin((j+1)\varphi/2)}{\sin(\varphi/2)}\right)^2,
 \qquad K_j\ge0,\qquad
 \frac1{2\pi}\int_{-\pi}^{\pi}K_j(\varphi)\dd\varphi=1.
\]
The formula \eqref{eq:Fejer} is convolution by $K_j$ in the angular
variable. Jensen's inequality for the probability measure
$K_j(\varphi)\dd\varphi/(2\pi)$ gives
\[
 |(F_j^YF)(s,\theta)|^q
 \le\frac1{2\pi}\int_{-\pi}^{\pi}
 K_j(\varphi)|F(s,\theta-\varphi)|^q\dd\varphi.
\]
Integrating in $(s,\theta)$, using Fubini's theorem and invariance of angular
measure under translation, proves $\|F_j^YF\|_Y\le\|F\|_Y$; the same
argument proves the contraction in $X$.

For each fixed $0<\delta<\pi$, the displayed kernel satisfies
\[
 \frac1{2\pi}\int_{\delta\le|\varphi|\le\pi}K_j(\varphi)\dd\varphi
 \le\frac1{(j+1)\sin^2(\delta/2)}\longrightarrow0.
\]
Together with nonnegativity and unit mass, this is the approximate-identity
property: the mass concentrates in every neighborhood of $0$.
Angular translations are strongly continuous on $Y$ and $X$, as follows
first for continuous functions with compact radial support away from the origin and then by
density. Minkowski's inequality therefore yields
\[
 \|F_j^YF-F\|_Y
 \le\frac1{2\pi}\int_{-\pi}^{\pi}
 K_j(\varphi)\|\mathcal R_{-\varphi}F-F\|_Y\dd\varphi
 \longrightarrow0.
\]
Indeed, choose $\delta$ so the translation difference is small for
$|\varphi|<\delta$, and use its bound $2\|F\|_Y$ and the vanishing kernel
mass on the complement. The identical argument applies in $X$.

Finally, $P_m^{\mathrm{sym}}$ and its counterpart on $X$ are bounded
idempotents, so their ranges are closed. Angular projections and Fej\'er
operators commute with these symmetry projections and thus preserve their
ranges. On a symmetric function, coefficients outside $m\Z$ vanish, so
its Fej\'er approximants are finite sums with exactly the permitted
frequencies. This proves density and the stated decomposition.
\end{proof}

The same approximation is available after removing low modes, which lets
us transfer modal constructions to the cutoff spaces as well.
\par\nopagebreak[4]
\begin{corollary}\label{cor:angular-cut}
Fix $1<q<\infty$, $\gamma\in\R$ and $m\ge1$. The spaces
$Y_m^{\mathrm{cut}}$ and $X_m^{\mathrm{cut}}$ are closed. The angular
projections and Fej\'er operators restrict to contractions on each cutoff
space, and the Fej\'er operators converge strongly to the identity there as $j\to\infty$.
Finite angular sums with frequencies $n=0$ or $|n|\ge m$ are dense. The
second decomposition in \eqref{eq:angular-decomposition} holds, together
with its physical counterpart.
\end{corollary}
\begin{proof}
The ambient projection and Fej\'er bounds follow from
Lemma~\ref{lem:angular} with $m=1$. The cutoff space is the range of the
bounded projection $P_m^{\mathrm{cut}}$. This projection commutes with each
$\Pi_n^Y$ and $F_j^Y$, so the bounds and convergence restrict to its range.
The proof in $X$ is identical. Separating the radial coefficient gives the
decomposition.
\end{proof}

\subsection[Partial angular projections]{Partial angular projections}

For integers $k\ge m$, first define on $Y$
\begin{equation}\label{eq:Qk-definition}
 Q_{m,k}:=\sum_{m\le|n|\le k}\Pi_n^Y
 =\sum_{|n|\le k}\Pi_n^Y-\sum_{|n|<m}\Pi_n^Y.
\end{equation}
Its symmetric restriction is
\[
 Q_{m,k}^{\mathrm{sym}}:=Q_{m,k}|_{Y_m}:Y_m\to Y_m,
 \qquad
 Q_{m,k}^{\mathrm{sym}}F
 =\sum_{\substack{n\in m\Z\\0<|n|\le k}}F_n(s)e^{in\theta}.
\]

\begin{lemma}\label{lem:Qk}
Fix $1<q<\infty$ and an integer $m\ge1$. For every integer $k\ge m$,
$Q_{m,k}^{\mathrm{sym}}$ is a bounded projection on $Y_m$. There is a constant
$C_m$ independent of $k$ such that
\begin{equation}\label{eq:Dirichlet}
 \|Q_{m,k}^{\mathrm{sym}}\|_{\mathcal L(Y_m)}\le C_m\log(k+2).
\end{equation}
\end{lemma}
\begin{proof}
On the full cylinder, $\sum_{|n|\le k}\Pi_n^Y$ is convolution in $\theta$
with the Dirichlet kernel
$D_k(\theta)=\sin((k+1/2)\theta)/\sin(\theta/2)$, using normalized measure
$\dd\theta/(2\pi)$. For $0<|\theta|\le\pi$,
$|D_k(\theta)|\le\min(2k+1,C/|\theta|)$: the first bound follows by
summing its $2k+1$ Fourier modes, and the second from
$|\sin(\theta/2)|\ge|\theta|/\pi$. Splitting the integral at
$|\theta|=(k+1)^{-1}$ gives
\[
 \frac1{2\pi}\int_{-\pi}^{\pi}|D_k(\theta)|\dd\theta
 \le C\left(\int_0^{1/(k+1)}(k+1)\dd\theta
       +\int_{1/(k+1)}^\pi\frac{\dd\theta}{\theta}\right)
 \le C\log(k+2).
\]
Only this logarithmic upper bound on the normalized $L^1$ norm is needed. Subtracting the fixed projection onto $|n|<m$ and
applying Young's inequality gives the same estimate for $Q_{m,k}$ on $Y$.
Its restriction to $Y_m$ proves the bound. Idempotence follows from
$\Pi_n^Y\Pi_\ell^Y=\delta_{n\ell}\Pi_n^Y$.
\end{proof}

A bound for partial sums on the cutoff space is needed for the same
operator-assembly argument without rotational symmetry.
\par\nopagebreak[4]
\begin{corollary}\label{cor:Qk-cut}
With the same parameters, define
\[
 Q_{m,k}^{\mathrm{cut}}:=Q_{m,k}|_{Y_m^{\mathrm{cut}}}:
 Y_m^{\mathrm{cut}}\to Y_m^{\mathrm{cut}},\qquad
 Q_{m,k}^{\mathrm{cut}}F=\sum_{m\le|n|\le k}F_n(s)e^{in\theta}.
\]
These are bounded projections and
\[
 \|Q_{m,k}^{\mathrm{cut}}\|_{\mathcal L(Y_m^{\mathrm{cut}})}
 \le C_m\log(k+2)\qquad(k\ge m).
\]
\end{corollary}
\begin{proof}
Restrict the ambient Dirichlet-kernel estimate just proved to
$Y_m^{\mathrm{cut}}$.
\end{proof}

\subsection[Assembling scalar operators]{Assembling scalar operators}

In this subsection $F$ denotes an arbitrary function in the relevant
cylinder space, not a Fej\'er kernel or a Fej\'er averaging operator.
The following construction is stated with generic operators $R_N$ so that it
can be applied separately to $T_N(D)$ and $S_N(D)$ later. If
$R\in\mathcal L(L^q(\R))$, its lift to $Y$ is
\[
 (\widetilde RF)(\,\cdot\,,\theta):=R(F(\,\cdot\,,\theta))
 \quad\text{for a.e. }\theta.
\]
Fubini's theorem gives $\|\widetilde R\|_{\mathcal L(Y)}
=\|R\|_{\mathcal L(L^q(\R))}$. These lifts commute with angular projections.

\begin{lemma}\label{lem:assembly-generic}
Fix $1<q<\infty$ and an integer $m\ge1$. Suppose that
$R_N\in\mathcal L(L^q(\R))$, for integers $N\ge m$, satisfy
\[
 \|R_N-I\|_{\mathcal L(L^q(\R))}\le C/N,\qquad
 \|R_{N+1}-R_N\|_{\mathcal L(L^q(\R))}\le C/N^2.
\]
There is a unique bounded map $\mathscr R_m:Y_m\to Y_m$ such that
\[
 (\mathscr R_mF)_0=F_0,\qquad
 (\mathscr R_mF)_n=R_{|n|}F_n
 \quad(n\in m\Z\setminus\{0\}).
\]
Writing $A_N=R_N-I$, it is given by the operator-norm convergent series
\begin{equation}\label{eq:Abel}
 \mathscr R_m=I_{Y_m}
 +\sum_{k=m}^\infty(\widetilde A_k-\widetilde A_{k+1})
                         Q_{m,k}^{\mathrm{sym}}.
\end{equation}
If each $R_N$ is invertible and the sequence $R_N^{-1}$ satisfies the same
two types of estimates, then $\mathscr R_m$ is boundedly invertible; its
inverse has coefficients $R_{|n|}^{-1}F_n$ and is the identity on the radial mode.
\end{lemma}
\begin{proof}
The series converges in operator norm by Lemma~\ref{lem:Qk}, since
$\sum_{k=m}^\infty\log(k+2)/k^2<\infty$. On a nonzero allowed mode of
absolute frequency $N$, its sum is
\[
 I+\sum_{k=N}^\infty(A_k-A_{k+1})=I+A_N=R_N.
\]
The telescoping step is justified in operator norm: the finite sum from
$k=N$ to $k=K$ equals $A_N-A_{K+1}$, and the hypothesis
$\|A_{K+1}\|_{\mathcal L(L^q(\R))}\le C/(K+1)\to0$ removes the terminal term.
Continuity of the angular coefficient projection justifies taking this
coefficient in the operator-norm convergent series. On the radial mode
every $Q_{m,k}^{\mathrm{sym}}$ vanishes, so the sum is the identity. Since finite angular sums are dense, the operator can be extended uniquely. 
Apply the same construction to the
inverse sequence and compose on finite angular sums. Density then proves
that the two bounded extensions are inverse operators.
\end{proof}

Assembling all retained modes, rather than only multiples of $m$, gives
the bounded transforms required for the cutoff realization.
\par\nopagebreak[4]
\begin{corollary}\label{cor:assembly-generic-cut}
Under the hypotheses of Lemma~\ref{lem:assembly-generic}, there is a unique
bounded map $\mathscr R_m^{\mathrm{cut}}:Y_m^{\mathrm{cut}}\to
Y_m^{\mathrm{cut}}$ with
\[
 (\mathscr R_m^{\mathrm{cut}}F)_0=F_0,\qquad
 (\mathscr R_m^{\mathrm{cut}}F)_n=R_{|n|}F_n\quad(|n|\ge m).
\]
Its defining series is
\[
 \mathscr R_m^{\mathrm{cut}}=I_{Y_m^{\mathrm{cut}}}
 +\sum_{k=m}^\infty(\widetilde A_k-\widetilde A_{k+1})Q_{m,k}^{\mathrm{cut}}.
\]
Under the inverse-sequence hypothesis it is boundedly invertible, with the
corresponding inverse coefficients. Its restriction to $Y_m$ is
$\mathscr R_m$, but its domain and range are the larger cutoff space.
\end{corollary}
\begin{proof}
Use Corollary~\ref{cor:Qk-cut} in the same convergent-series argument and
Corollary~\ref{cor:angular-cut} for density. This is a separate extension to
all retained cutoff modes, not an inference of boundedness on the larger
space from boundedness on $Y_m$.
\end{proof}


\section[The similarity transform]{The similarity transform}\label{sec:normalization}

The purpose of this section is to construct the explicit change of variables
that removes the weight of the space and the nonlocal part of the linearization: a change of radial
coordinate, an explicit Fourier multiplier, and an angular translation.
The first proposition assembles these three maps into a bounded
isomorphism. Section~\ref{sec:selfsimilar} will then {show that} a similarity transform of $L_{ss,m}$ with this isomorphism yields
$\alpha^{-1}\partial_s+c$. 

We use the weight condition in \eqref{eq:orders-sym} on $X_m$ and that in
\eqref{eq:orders-cut} on  {$X_m^{\mathrm{cut}}$. These conditions allow} finitely many modes on which the Green's function of $P_N(D)$
is supported on a half-line. The inequality $m^2\ge a+b^2$, taken
strictly when $b\ge0$, is equivalent to
\begin{equation}\label{eq:admissible}
 \mu_m>0,\qquad -\mu_m\le b<\mu_m.
\end{equation}
The coordinate changes below act on the ambient Lebesgue spaces. The main results of this section are the following.

\begin{proposition}\label{prop:similarity-transform}
Fix $0<\alpha<2$, $1<q<\infty$,  {$\gamma\in\R$}, and $m\ge1$
satisfying the condition in \eqref{eq:orders-sym}. Let $\mathcal U_m$, $\mathcal T_m$ and $E_m$
be given by \eqref{eq:Um-definition}, \eqref{eq:calT} and
\eqref{eq:Em-definition} below. Then
\begin{equation}\label{eq:Ssym-total}
 \mathcal S_m:=E_m\mathcal T_m\mathcal U_m:X_m\to Y_m
\end{equation}
is a bounded isomorphism, with inverse
\[
 \mathcal S_m^{-1}=\mathcal U_m^{-1}\mathcal T_m^{-1}E_m^{-1}:Y_m\to X_m.
\]
Its norm and the norm of its inverse are bounded by constants depending only
on $\alpha,q,\gamma,m$, independently of $\beta$.
\end{proposition}

The same construction applies when admissible frequencies are selected by
removing low modes, without imposing rotational symmetry.
\par\nopagebreak[4]
\begin{corollary}\label{cor:similarity-transform-cut}
Assume that $m$ satisfies the condition in \eqref{eq:orders-cut}. The maps defined in
\eqref{eq:Ucut-definition}, \eqref{eq:Tcut-definition} and
\eqref{eq:Ecut-definition} give a bounded isomorphism
\begin{equation}\label{eq:Scut-total}
 \mathcal S_m^{\mathrm{cut}}
 :=E_m^{\mathrm{cut}}\mathcal T_m^{\mathrm{cut}}\mathcal U_m^{\mathrm{cut}}
 :X_m^{\mathrm{cut}}\to Y_m^{\mathrm{cut}}.
\end{equation}
Its inverse is
\[
 (\mathcal S_m^{\mathrm{cut}})^{-1}
 =(\mathcal U_m^{\mathrm{cut}})^{-1}
  (\mathcal T_m^{\mathrm{cut}})^{-1}(E_m^{\mathrm{cut}})^{-1},
\]
and both norms are bounded independently of $\beta$. The restriction of
$\mathcal S_m^{\mathrm{cut}}$ to $X_m$ is $\mathcal S_m$, with range $Y_m$.
\end{corollary}

\subsection{The logarithmic change of variables}

On the full spaces the change of variables~\eqref{eq:scalar-log} takes the form
\begin{equation}\label{eq:logmap}
 \mathcal U:X\to Y,\qquad
 (\mathcal Uh)(s,\theta)=e^{\kappa s}h(e^s,\theta).
\end{equation}
Its inverse is
\begin{equation}\label{eq:logmap-inverse}
 \mathcal U^{-1}:Y\to X,\qquad
 (\mathcal U^{-1}F)(r,\theta)=r^{-\kappa}F(\log r,\theta).
\end{equation}
The symmetric restriction is
\begin{equation}\label{eq:Um-definition}
 \mathcal U_m:=\mathcal U|_{X_m}:X_m\to Y_m.
\end{equation}

\begin{lemma}\label{lem:U}
Fix $1<q<\infty$, $\gamma\in\R$ and $m\ge1$. The map
$\mathcal U_m:X_m\to Y_m$ is an isometric isomorphism. Its inverse is
\[
 \mathcal U_m^{-1}=\mathcal U^{-1}|_{Y_m}:Y_m\to X_m.
\]
The change of variables acts on each angular coefficient by
\begin{equation}\label{eq:U-angular}
 (\mathcal Uh)_n(s)=(\mathcal U h_n)(s)=e^{\kappa s}h_n(e^s),\qquad
 \Pi_n^Y\mathcal U=\mathcal U\Pi_n^X\quad(n\in\Z).
\end{equation}
\end{lemma}
\begin{proof}
The substitution $r=e^s$ gives
\[
 \begin{aligned}
 \|\mathcal Uh\|_Y^q
 &=\int_\R\int_0^{2\pi}e^{(\gamma+2)s}|h(e^s,\theta)|^q\dd\theta\dd s\\
 &=\int_0^\infty\int_0^{2\pi}|h(r,\theta)|^q r^{\gamma+1}\dd\theta\dd r
 =\|h\|_X^q.
 \end{aligned}
\]
The inverse formula has the same norm identity and both compositions are the
identity. Also,
\[
 (\mathcal Uh)(s,\theta+2\pi/m)
 =e^{\kappa s}h(e^s,\theta+2\pi/m)
 =(\mathcal Uh)(s,\theta)
\]
for $h\in X_m$, and the inverse preserves symmetry in the same way.
Taking the angular integral in \eqref{eq:angular-cylinder} proves
\eqref{eq:U-angular}.
\end{proof}

Because the radial change of coordinate leaves angular frequencies unchanged,
it also identifies the cutoff spaces isometrically.
\par\nopagebreak[4]
\begin{corollary}\label{cor:Ucut}
Fix $1<q<\infty$, $\gamma\in\R$ and $m\ge1$. The restriction
\begin{equation}\label{eq:Ucut-definition}
 \mathcal U_m^{\mathrm{cut}}:=\mathcal U|_{X_m^{\mathrm{cut}}}:
 X_m^{\mathrm{cut}}\to Y_m^{\mathrm{cut}}
\end{equation}
is an isometric isomorphism, with
\[
 (\mathcal U_m^{\mathrm{cut}})^{-1}
 =\mathcal U^{-1}|_{Y_m^{\mathrm{cut}}}:Y_m^{\mathrm{cut}}\to X_m^{\mathrm{cut}}.
\]
\end{corollary}
\begin{proof}
The coefficient identity \eqref{eq:U-angular} shows that the vanishing of the
coefficients $0<|n|<m$ is preserved in both directions. The full norm identity
from Lemma~\ref{lem:U} then restricts to the cutoff spaces.
\end{proof}

In the Hilbert case this isometry is unitary for every weight; the special
weight $\gamma=2+\alpha$ will enter only through the Fourier multiplier.
\par\nopagebreak[4]
\begin{corollary}\label{cor:U-hilbert}
Let $q=2$, $\gamma\in\R$, and $m\ge1$. Then the map $\mathcal U_m:X_m\to Y_m$ is unitary. 
\end{corollary}
\begin{proof}
For $q=2$, $X_m$ and $Y_m$ are Hilbert spaces with their inherited
inner products. Lemma~\ref{lem:U} gives a surjective linear isometry;
polarization therefore proves unitarity.
\end{proof}

Restricting the angular frequencies preserves this Hilbert-space identification.
\par\nopagebreak[4]
\begin{corollary}\label{cor:Ucut-hilbert}
Let $q=2$, $\gamma\in\R$, and $m\ge1$. Then the map
$\mathcal U_m^{\mathrm{cut}}:X_m^{\mathrm{cut}}\to Y_m^{\mathrm{cut}}$
is unitary. 
\end{corollary}
\begin{proof}
Corollary~\ref{cor:Ucut} gives a surjective linear isometry between the
cutoff Hilbert spaces. Polarization proves that it is unitary.
\end{proof}

\subsection{The Fourier multiplier}\label{sec:fourier-multiplier}

On an angular mode, all of the nonlocality is contained in the
rational multiplier $H_N(D)$ in \eqref{eq:H}; the remaining coefficient
$w(s)=e^{-\alpha s}$ is multiplication by a function. We therefore seek
an explicit multiplier $T_N$ for which
$$T_N(D)wH_N(D)=wT_N(D).$$ 
As explained in Subsection~\ref{ssec:ideas} formally, moving $w$ past a multiplier shifts its
argument by $i\alpha$, so the required scalar relation is
$$T_N(z+i\alpha)H_N(z)=T_N(z).$$
The Gamma-function recurrence solves this
difference equation explicitly and produces the following symbols.
Let $\Gamma$ be the Gamma function. For a mode with
$N=|n|$ and $|b|<N$, define the symbols
\begin{equation}\label{eq:S}
\begin{aligned}
 T_N(z)&=
 \frac{\Gamma(1+(iz+b+\mu_N)/\alpha)\Gamma((N-b-iz)/\alpha)}{\Gamma(1+(iz+b+N)/\alpha)\Gamma((\mu_N-b-iz)/\alpha)},
 \\
 S_N(z)&=
 \frac{\Gamma(1+(iz+b+N)/\alpha)\Gamma((\mu_N-b-iz)/\alpha)}
 {\Gamma(1+(iz+b+\mu_N)/\alpha)\Gamma((N-b-iz)/\alpha)}.
\end{aligned}
\end{equation}
Note that $S_N(z)= T_N(z)^{-1}$.
This pair gives the similarity on the central regime of modes
with $-\mu_N\le b<\mu_N$. Its zeros and poles at the other central weights
enter the domain arguments in Subsection~\ref{sec:other-weights}.

For $|b|>N$, put instead $S_N=\widetilde S_N$ and $T_N=\widetilde T_N=\widetilde S_N^{-1}$, where
\begin{equation}\label{eq:outerS}
\begin{aligned}
 \widetilde S_N(z)&=\frac{\Gamma(1+(iz+b+N)/\alpha)\Gamma(1+(iz+b-N)/\alpha)}
 {\Gamma(1+(iz+b+\mu_N)/\alpha)\Gamma(1+(iz+b-\mu_N)/\alpha)}
 &&(b>N),\\[3pt]
 \widetilde S_N(z)&=\frac{\Gamma((\mu_N-b-iz)/\alpha)\Gamma((-\mu_N-b-iz)/\alpha)}
 {\Gamma((N-b-iz)/\alpha)\Gamma((-N-b-iz)/\alpha)}
 &&(b<-N).
\end{aligned}
\end{equation}
Here $\mu_N$ may be zero. We use $S_N,T_N$ for the pair selected on each retained mode.

The functions $S_N,T_N$ are scalar Fourier symbols: with $D=-i\partial_s$,
$\widehat{T_N(D)f}(\xi)=T_N(\xi)\widehat f(\xi)$, and likewise for $S_N$.
They are distinct from the
full change of variables $\mathcal S_m$. On finite angular sums in $Y_m$
with Schwartz coefficients, define
\begin{equation}\label{eq:calT}
 (\mathcal T_mF)_0=F_0,\qquad
 (\mathcal T_mF)_n=T_{|n|}(D)F_n\quad(n\in m\Z\setminus\{0\}).
\end{equation}

The next proposition ensures that these modewise formulas assemble into a
single bounded, invertible transformation on the ambient cylinder space.
\begin{proposition}\label{prop:assembled-multiplier}
Fix $0<\alpha<2$, $1<q<\infty$ and $\gamma\in\R$, and let $m\ge1$
satisfy the weight condition in \eqref{eq:orders-sym}.
	Equivalently, every nonzero multiple of $m$ has absolute frequency
$N$ satisfying $-\mu_N\le b<\mu_N$ or $N<|b|$. The map in \eqref{eq:calT} extends uniquely
to a bounded isomorphism $\mathcal T_m:Y_m\to Y_m$. Its inverse is
specified by
\[
 (\mathcal T_m^{-1}F)_0=F_0,\qquad
 (\mathcal T_m^{-1}F)_n=S_{|n|}(D)F_n
 \quad(n\in m\Z\setminus\{0\}).
\]
The norms of both $\mathcal{T}_m$ and $\mathcal{T}_m^{-1}$ depend only on $\alpha,q,\gamma,m$ and are independent of $\beta$.
\end{proposition}

We prove Proposition~\ref{prop:assembled-multiplier} by combining uniform
estimates at large frequencies with fixed-mode bounds in the strict central
regime, the outer regime, and at the negative endpoint.

\subsubsection[Multiplier criteria and exponential weights]{Multiplier criteria and exponential weights}

Fix $1<q<\infty$ and let $I$ denote the identity on $L^q(\R)$.
With $D=-i\partial_s$, our Fourier convention gives, for arbitrary multiplier $M_N$,
\[
 \widehat f(\xi)=\int_{\R}e^{-i\xi s}f(s)\,ds,\qquad
 \widehat{M_N(D+i\eta)f}(\xi)=M_N(\xi+i\eta)\widehat f(\xi).
\]

Write $z=\xi+i\eta$, where $\xi\in\R$ is the Fourier frequency and $\eta$
is the height of a horizontal line. The Mikhlin norm of the symbol $F$ on the line $\textrm{Im}(z)=\eta$ is
\begin{align*}
	\Mnorm{F}
	&=\sup_{\xi\in\R}\bigl(|F(\xi+i\eta)|
	       +|\xi\,\partial_\xi F(\xi+i\eta)|\bigr).
\end{align*}
Note that the product rule gives $\Mnorm{FG}\le\Mnorm{F}\Mnorm{G}$, so $\mathfrak{M}_\eta$ is an algebra. 
For $\eta = 0$ and $\eta=-\alpha$ we obtain the norms $\Mnorm[0]{F}$ for $D$ and $\Mnorm[-\alpha]{F}$ for
$D-i\alpha$, respectively.
%

We use the following one-dimensional multiplier estimate
\cite[Theorem~2.5 and (2.2.16)]{Hormander}.

\begin{theorem}[One-dimensional H\"ormander--Mikhlin theorem]\label{thm:hm}
Let $1<q<\infty$ and let $\sigma\in C^1(\R\setminus\{0\})$.
If both $\sigma(\xi)$ and $\xi\sigma'(\xi)$ are bounded on
$\R\setminus\{0\}$, then the Fourier multiplier
$T_\sigma=\mathcal F^{-1}\sigma\mathcal F$ extends to a bounded operator
on $L^q(\R)$, with
\begin{equation}\label{eq:hm}
 \opnorm{T_\sigma}
 \le c_q\sup_{\xi\ne0}\bigl(|\sigma(\xi)|+|\xi\sigma'(\xi)|\bigr).
\end{equation}
\end{theorem}

We point out that the Hörmander-Mikhlin multiplier theorem is only a sufficient condition. On the other hand, we have at least
that every bounded Fourier multiplier satisfies
$\|\sigma\|_{L^\infty(\R)}\le\opnorm{T_\sigma}$, see
\cite[\S2.5.5, (2.5.13)]{Gra:14}.

The Gamma-function recurrence \cite[\S5.5(i)]{DLMF} gives the identities
\begin{equation}\label{eq:recurrence}
 S_N(z+i\alpha)=H_N(z)S_N(z),\qquad
 T_N(z+i\alpha)H_N(z)=T_N(z).
\end{equation}
We will use these identities to compare the Fourier multiplier on $L^q(\R)$ with the same operator on a weighted space. For this purpose, we need estimates for $S_N$ and $T_N$ in the strip $0\le\Ima z\le\alpha$.

For the estimates at a fixed nonzero angular mode $n$, write
$N=|n|$, $\mu=\mu_N$ and $u=b+iz$.
For $|b|<N$ we also use the meromorphic continuation of~\eqref{eq:S}
to describe the excluded weights. For $|b|>N$ we use~\eqref{eq:outerS}.
In~\eqref{eq:H}, $H_N(z)=(u^2-\mu^2)/(u^2-N^2)$.
The order of a meromorphic symbol at a point is taken after cancellation,
positive for a zero and negative for a pole. Fixed-mode bounds may depend
on $\alpha,b,N$ and, for operator norms, on $q$.

\begin{lemma}[Gamma recurrence and estimates on a fixed line]\label{lem:fixed-line}
For {each} choice of symbols, \eqref{eq:recurrence}
holds as an identity of meromorphic functions.
All possible poles and zeros lie on the imaginary axis. On a fixed
horizontal line $\textrm{Im}(z)=\eta$ a symbol is an ${L^q(\R)}$ multiplier precisely when it has
no pole on that line (hence when it has no pole at $i\eta$). If its reciprocal also has no pole there, their
operators are bounded inverses. On any closed horizontal strip on
which a symbol has no poles it is bounded, uniformly in $z$ for this particular $N,b$.
\end{lemma}
\begin{proof}
When we perform the shift $z\to z+i\alpha$, we replace $u$ by $u-\alpha$. Use of the recurrence relation
$\Gamma(v+1)=v\Gamma(v)$ in the Gamma ratios of~\eqref{eq:S}
and~\eqref{eq:outerS} gives the factor
$\frac{(u+\mu)(u-\mu)}{(u+N)(u-N)}$ for $S_N$ and $\frac{(u+N)(u-N)}{(u+\mu)(u-\mu)}$ for $T_N$.
Gamma has simple poles at the nonpositive integers and no zeros
\cite[\S\S5.2, 5.5]{DLMF}. Its arguments here have nonzero imaginary
part when $\Rea z\ne0$.

Now we consider the symbol on a horizontal strip. In particular, for $z=\xi+i\eta$ with $\eta$ in a compact interval, the sectorial
Gamma-ratio expansion $\Gamma(v+c)/\Gamma(v+d)
=v^{c-d}(1+O(|v|^{-1}))$ can be differentiated, by the digamma
expansion or Cauchy's formula \cite[\S5.11]{DLMF}. For $S_N$ in
\eqref{eq:S} the leading factor for $\xi$ sufficiently large is
$(i\xi/\alpha)^{(N-\mu)/\alpha}(-i\xi/\alpha)^{-(N-\mu)/\alpha}$,
constant on each real half-axis. In~\eqref{eq:outerS} the powers cancel
with leading factor one. Thus each symbol and its reciprocal has a
nonzero finite limit at each end, an $O(|\xi|^{-1})$ remainder and
derivative with respect to $\xi$ decaying like $O(|\xi|^{-2})$. These estimates hold uniformly at infinity for $\eta$ in the given interval. On compact sets free of
poles, continuity supplies the remaining bounds. Applying~Theorem~\ref{thm:hm}, we get an $L^q(\mathbb{R})$ multiplier.
Conversely a real-frequency pole makes the multiplier unbounded.
The inverse identities follow on $L^2(\R)\cap {L^q(\R)}$ by multiplication of
the symbols and then on ${L^q(\R)}$ by density, since the operators are bounded.
\end{proof}

\begin{corollary}\label{cor:orders}
Put $j_\lambda(t)=\mathbf1_{\{t=\lambda\}}+
\mathbf1_{\{t=-\lambda\}}$, counting a double root when $\lambda=0$.
Let $k_0$ be the order of $S_N$ at $0$. Its order at $-i\alpha$ is
\begin{equation}\label{eq:lower-order}
 k_-=k_0-j_\mu(b+\alpha)+j_N(b+\alpha).
\end{equation}
The Fourier multiplier $S_N(D-i\alpha)$ is bounded on $L^p(\R)$ exactly when $k_-\ge0$, and $T_N(D-i\alpha)$ is bounded on $L^p(\R)$
exactly when $k_-\le0$. Both inverse identities hold exactly when $k_-=0$.
\end{corollary}
\begin{proof}
Setting $z=\xi-i\alpha$ in~\eqref{eq:recurrence} yields
\begin{equation*}
	S_N(\xi) = H_N(\xi-i\alpha) S_N(\xi-i\alpha) .
\end{equation*}
For $\xi = 0$ this implies 
\begin{equation*}
	k_0 = \mathrm{ord} (H_N(\xi-i\alpha))|_{\xi =0} + k_- .
\end{equation*}
The order of $H_N( \xi -i\alpha)$ for $\xi=0$ is $j_\mu(b+\alpha)-j_N(b+\alpha)$, and \eqref{eq:lower-order} follows.  
Now, the $L^p(\R)$-boundedness and the inverse identities follow from Lemma~\ref{lem:fixed-line} immediately.
\end{proof}

Recall that $w(s)=e^{-\alpha s}$. {On the logarithmic line set
\[
 L_w^q(\R):=\{F:w^{-1}F\in L^q(\R)\}
            =L^q(\R,w(s)^{-q}\dd s),\qquad
 \|F\|_{L_w^q(\R)}:=\|w^{-1}F\|_{L^q(\R)} .
\]
Multiplication by $w$ is an isometric isomorphism from $L^q(\R)$
onto $L_w^q(\R)$, with inverse $F\mapsto w^{-1}F$.}
We define
{\[
 T_0=T_N(D),\qquad T_{{+}}=T_N(D+i\alpha),\qquad
 T_w(U):=wT_{{+}}(w^{-1}U)\quad(U\in{L_w^q(\R)}).
\]}
We regard both ${L^q(\R)}$ and ${{L_w^q(\R)}}$ as spaces of distributions on
$\R$. Although an element of ${{L_w^q(\R)}}$ may grow at $-\infty$, it is
in $L^q$ on every compact interval. The following compatibility statement
is the analytic justification for moving the exponential weight through
the multiplier.

\begin{lemma}[Compatibility with the exponential weight]\label{lem:weighted-compatibility}
Let $F$ be analytic on a neighborhood of $0\le\Ima z\le\alpha$ and
polynomially bounded there. Suppose that $F_0=F(D)$ and
$F_+=F(D+i\alpha)$ are bounded on ${L^q(\R)}$. Then
\begin{equation}\label{eq:weightedidentity}
 F_0(wf)=wF_+f\qquad(f\in C_c^\infty(\R)).
\end{equation}
The operators $F_0$ and $F_w=wF_+w^{-1}$ agree on ${L^q(\R)}\cap{L_w^q(\R)}$
and define a bounded operator on ${L^q(\R)}+{L_w^q(\R)}$. If $1/F$
satisfies the same hypotheses, its extension is the inverse.
\end{lemma}
\begin{proof}
For $f\in C_c^\infty(\R)$, Fourier inversion gives
\[
 F_0(wf)(s)=\frac1{2\pi}\int_{\R}e^{izs}F(z)
                          \widehat f(z-i\alpha)\dd z .
\]
For fixed $s$, apply Cauchy's theorem to
$G(z)=e^{izs}F(z)\widehat f(z-i\alpha)$ on the rectangle with
vertices $-R$, $R$, $R+i\alpha$, and $-R+i\alpha$.
Repeated integration by parts in the integral expression for the Fourier transform $\widehat f(z-i\alpha)$ gives rapid decay of
$\widehat f(z-i\alpha)$ in $|\operatorname{Re}z|$, uniformly for
$0\le\operatorname{Im}z\le\alpha$. Since $F$ is polynomially bounded, the integrals of $G$ along the vertical sides tend to
zero as $R\to\infty$. The integrals along the two horizontal
lines, both taken from left to right, are therefore equal.
On the upper line $z=\xi+i\alpha$, we have
$e^{izs}=w(s)e^{i\xi s}$ and
$\widehat f(z-i\alpha)=\widehat f(\xi)$, which gives
$F_0(wf)=wF_+f$.
Smooth cutoffs followed by mollification approximate every function in
${L^q(\R)}\cap{L_w^q(\R)}$ in both norms by compactly supported smooth functions.
Thus $F_0$ and $F_w$ agree on the intersection and induce a bounded
operator on the sum with its infimum norm. Composing with the extension
of $1/F$, when available, gives the identity on each summand in both orders.
\end{proof}

The expression for $C_n$ also contains a derivative, which need not belong to ${L^q(\R)}+{{L_w^q(\R)}}$ when $U \in {L^q(\R)}$. For the derivative terms, define the auxiliary sum space and its norm by
\begin{equation}\label{eq:sum-space}
 \mathcal E_q:=W^{-1,q}(\R)+{L_w^q(\R)},\qquad
 \|F\|_{\mathcal E_q}
 :=\inf_{F=F_0+wg}\bigl(\|F_0\|_{W^{-1,q}}+\|g\|_{{L^q(\R)}}\bigr),
\end{equation}
where $F_0\in W^{-1,q}(\R)$ and $g\in {L^q(\R)}$.
\begin{lemma}[Extension to derivatives of $L^q$ functions]\label{lem:compatibility}\label{lem:glue}
Under the hypotheses of Lemma~\ref{lem:weighted-compatibility}, $F_0$ and
$F_w$ extend to a bounded operator $\mathcal F_E$ on $\mathcal E_q$.
For every $v\in {L^q(\R)}$,
\[
 \mathcal F_E(Dv)=D(F_0v),\qquad \mathcal F_E(wv)=wF_+v.
\]
If $1/F$ satisfies the same hypotheses, the two extensions on $\mathcal E_q$
are inverses.
\end{lemma}
\begin{proof}
Write $A=\partial_s$ on $L^q(\R)$ and $J_r=(r-A)^{-1}$, $r>0$.
The translation resolvent maps $L^q$ onto $W^{1,q}$, and the extrapolation
norm is $\|J_r h\|_q$ \cite[II.2.10 and II.5.4--5.5]{EN:00}.
Indeed $r+\partial_s:W^{1,q'}\to L^{q'}$, $q'=q/(q-1)$, is an isomorphism
by the opposite translation resolvent. Its transpose is the distributional
isomorphism $r-\partial_s:L^q\to W^{-1,q}$. Thus the extrapolation space is
$W^{-1,q}$ and $J_r:W^{-1,q}\to L^q$ is its inverse
\cite[Exercise~II.5.9(4)]{EN:00}. Since $J_rF_0=F_0J_r$ on $L^q$,
$\|J_r F_0h\|_q\le\|F_0\|\,\|J_rh\|_q$, so $F_0$ extends boundedly
to $W^{-1,q}$.

On ${L^q(\R)}$ the resolvent acts by
$J_rv(s)=\int_0^\infty e^{-rt}v(s+t)\dd t$.
On ${L_w^q(\R)}$ the corresponding resolvent of $(r-\partial_s)$ is $wJ_{r+\alpha}w^{-1}$.
The two definitions of $J_r$ (on $W^{-1,q}$ and on $L^q_w$) agree on $W^{-1,q}\cap{L_w^q(\R)}$ because both
solutions belong to $L^q(0,\infty)$, which excludes a nonzero
multiple of $e^{rs}$. Thus $J_r:\mathcal E_q\to {L^q(\R)}+{L_w^q(\R)}$ is
bounded and injective, with $(r-\partial_s)J_rh=h$ in distributions.

On $W^{-1,q}$ the extension is $\mathcal F_E=(r-\partial_s)F_0J_r$ and on
${L_w^q(\R)}$ set $\mathcal F_E=F_w$. For $h\in W^{-1,q}\cap{L_w^q(\R)}$
we have $J_rh\in {L^q(\R)}\cap{L_w^q(\R)}$. Hence
$F_0J_rh=F_wJ_rh=J_rF_wh$, using Lemma~\ref{lem:weighted-compatibility}, commutation of $F_+$ with $J_{r+\alpha}$ on ${L^q(\R)}$, and the fact that $wJ_{r+\alpha}(\cdot)= J_r(w\cdot)$. Applying
$r-\partial_s$ proves agreement on the intersection. The resulting map
is bounded on the sum and has the asserted identities by commutation on
the first summand and by definition on the second. The reciprocal gives
the inverse on each summand when it satisfies the same hypotheses.
\end{proof}

\subsubsection{The strict central regime}

For the uniform estimates, fix an integer $m\ge1$ with $|b|<\mu_m$.
In~\eqref{eq:S}, we may extend the frequency parameter to all real $N\ge m$ (rather than only integer $N$).

\begin{lemma}\label{lem:uniform-symbols}
Fix a height $\eta$ such that
\begin{equation}\label{eq:height}
 b-\mu_m<\eta<b+\alpha+\mu_m .
\end{equation}
Both symbols are analytic and nonzero on a neighborhood of the line $\{z\in\mathbb{C}:\textrm{Im}(z)=\eta\}$. For $M_N=T_N$ or $M_N=S_N$ and all real $N\ge m$,
\begin{subequations}\label{eq:symbol-bounds}
\begin{align}
 \Mnorm{M_N}&\le K_\eta,\label{eq:mikhlin}\\
 \Mnorm{M_N-1}&\le\frac{K_\eta}{N},\label{eq:variation}\\
 \Mnorm{\partial_N M_N}&\le\frac{K_\eta}{N^2}.\label{eq:Nderivative}
\end{align}
\end{subequations}
Here $K_\eta$ may depend on $\alpha,b,m,\eta$. The heights $0$ and
$+\alpha$ satisfy~\eqref{eq:height} under $|b|<\mu_m$.
For $\eta=-\alpha$, the necessary condition becomes $b+\alpha<\mu_m$.
\end{lemma}

\begin{proof}
Set $h_\eta=\min\{\mu_m+b+\alpha-\eta,\,\mu_m-b+\eta\}>0$.
For $|\Ima z-\eta|<h_\eta/2$ all four Gamma function arguments
in~\eqref{eq:S} have real part at least $h_\eta/(2\alpha)$.
The Gamma function is analytic and nonvanishing on the right half-plane.
Choose an analytic branch of the logarithm of $\Gamma$ there and write $\Psi=\Gamma'/\Gamma$.
Integrating the logarithmic derivatives in the parameter gives
\begin{equation}\label{eq:logS}
 \ell_N(z)=\frac1\alpha\int_{\mu_N}^{N}g(v,z)\,dv,\qquad
 g(v,z)=\Psi\!\left(\frac{v+b+\alpha+iz}{\alpha}\right)
        -\Psi\!\left(\frac{v-b-iz}{\alpha}\right),
\end{equation}
where $S_N=e^{\ell_N}$ and $T_N=e^{-\ell_N}$.

For $v\ge\mu_m$ and $z=\xi+i\eta$ the two arguments in $g$ are
\[
 A=\frac{v+b+\alpha-\eta+i\xi}{\alpha},\qquad
 B=\frac{v-b+\eta-i\xi}{\alpha}.
\]
Their real parts are bounded below by $(v-\mu_m+h_\eta)/\alpha$,
which is at least $c_\eta v$ for some $c_\eta>0$. The triangle inequality and the fact that $v\geq \mu_m$ also gets us $|A|\leq C_\eta v +\frac{|\xi|}{\alpha}$ for some constant $C_\eta$. Thus
$|A|\asymp v+|\xi|$ and $|B|\asymp v+|\xi|$ on this line, where the implicit constant may depend on $\eta$. 
For $\Rea\zeta\ge h_\eta/\alpha$, the digamma and polygamma asymptotics give
\[
 |\Psi(\zeta)-\log\zeta|\le\frac C{|\zeta|},\qquad
 |\Psi'(\zeta)|\le\frac C{|\zeta|},\qquad
 |\Psi''(\zeta)|\le\frac C{|\zeta|^2}.
\]
Indeed, the sectorial estimates in
\cite[(5.11.2), (5.15.8), (5.15.9)]{DLMF} apply for large $|\zeta|$,
and continuity covers the remaining compact set. Here and below $C$
depends only on $\alpha,b,m,\eta$.

The principal logarithms of $A$ and $B$ differ by a bounded amount since
$|A|/|B|$ is bounded above and below, and
$\Arg A,\Arg B\in(-\pi/2,\pi/2)$. Thus $|g(v,z)|\le C$.
Differentiation gives
\begin{align*}
 \partial_\xi g&=\tfrac{i}{\alpha}(\Psi'(A)+\Psi'(B)),&
 \partial_v g&=\tfrac1\alpha(\Psi'(A)-\Psi'(B)),\\
 \partial_\xi\partial_v g&=\tfrac{i}{\alpha^2}
                  (\Psi''(A)+\Psi''(B)).
\end{align*}
It follows that from the asymptotics that $|\partial_\xi g|+|\partial_v g|\le C/(v+|\xi|)$ and
$|\partial_\xi\partial_v g|\le C/(v+|\xi|)^2$. Hence
\begin{equation}\label{eq:g-bounds}
 \Mnorm{g(v,\cdot)}\le C,\qquad
 \Mnorm{\partial_vg(v,\cdot)}\le C/v.
\end{equation}

To control the dependence on the frequency parameter, use the identities $N-\mu_N=a/(N+\mu_N)$ and
$\mu_N/N\ge\mu_m/m>0$. They give $N-\mu_N\le C/N$ and
$|1-N/\mu_N|\le C/N^2$. By~\eqref{eq:logS} and~\eqref{eq:g-bounds},
$\Mnorm{\ell_N}\le C/N$. Since $\mu_N'=N/\mu_N$,
\[
 \alpha\partial_N\ell_N
 =g(N,\cdot)-g(\mu_N,\cdot)
     +(1-N/\mu_N)g(\mu_N,\cdot).
\]
The difference has $\mathfrak M_\eta$-norm at most
$C\int_{\mu_N}^N dv/v\le C(N-\mu_N)/\mu_N\le C/N^2$.
The last term has the same bound, so $\Mnorm{\partial_N\ell_N}\le C/N^2$.

Finally, since $\mathfrak{M}_\mu$ is an algebra,
the exponential series gives $\Mnorm{e^F}\le e^{\Mnorm{F}}$
and $\Mnorm{e^F-1}\le e^{\Mnorm{F}}-1$. Apply these inequalities (and the elementary inequality $e^x-1\leq x e^x$ for $x\geq 0$)
to $F=\pm\ell_N$ and use $\partial_NM_N=\pm M_N\partial_N\ell_N$.
This proves~\eqref{eq:symbol-bounds}.
\end{proof}

\begin{corollary}\label{cor:uniform-contour}
With the assumption $|b|<\mu_m$, there is a constant $C=C(\alpha,b,m)$ such that,
for every real $N\ge m$,
\[
 \sup_{\substack{\xi\in\R\\0\le\eta\le\alpha}}
 \max\bigl\{|T_N(\xi+i\eta)|,\,|S_N(\xi+i\eta)|\bigr\}
 \le e^{C/N}\le e^{C/m}.
\]
Both symbols are analytic and nonzero on a common neighborhood of
the closed strip. The constants $K_\eta$ in~\eqref{eq:symbol-bounds}
can also be chosen uniformly for $0\le\eta\le\alpha$.
\end{corollary}
\begin{proof}
Throughout this strip $h_\eta\ge h:=\mu_m-|b|>0$.
In particular, all four Gamma arguments have real part at least
$h/(2\alpha)$ when $-h/2<\Ima z<\alpha+h/2$. The digamma
estimate in Lemma~\ref{lem:uniform-symbols} thus bounds $|g|$ by a
constant independent of $\eta$. Since $N-\mu_N=a/(N+\mu_N)\le a/N$,
\eqref{eq:logS} gives $|\ell_N|\le C/N$, and the claim follows from
$T_N=e^{-\ell_N}$ and $S_N=e^{\ell_N}$. The derivative estimates in the
same proof are uniform as well, since $h_\eta\ge h$ and
$0\le\eta\le\alpha$ throughout.

For the contour shift at a fixed $N$, even a polynomial growth bound
in $|\xi|$, uniform for $0\le\eta\le\alpha$, suffices. For
$f\in C_c^\infty(\R)$, $\widehat f(\xi+i\eta-i\alpha)$ decays faster
than every inverse power of $|\xi|$ uniformly in $\eta$, so the two
vertical integrals tend to zero.
\end{proof}

\begin{lemma}[The multiplier $T_N(D)$]\label{lem:T-real}
For $N \geq m$, the operators $T_N(D)$ satisfy
\begin{equation*}
	\opnorm{T_N(D)}\le C_q,\qquad
	\opnorm{T_N(D)-I}\le \frac{C_q}{N},\qquad
	\opnorm{T_{N+1}(D)-T_N(D)}\le \frac{C_q}{N^2} .
\end{equation*}
Here $C_q$ depends only on $\alpha,b,m,q$.
\end{lemma}
\begin{proof}
On the real line, the supremum in~Theorem~\ref{thm:hm} for $\sigma=F|_{\R}$ equals $\Mnorm[0]{F}$. Apply~Theorem~\ref{thm:hm}
first to $T_N$ and $T_N-1$, using Lemma~\ref{lem:uniform-symbols}.
For the third bound, integrate the parameter derivative in~\eqref{eq:symbol-bounds}
on a fixed line satisfying~\eqref{eq:height}.
\begin{equation}\label{eq:delta-symbol}
 \Mnorm{T_{N+1}(D)-T_N(D)}
 \le\int_N^{N+1}\Mnorm{\partial_t T_t(D)}\,dt
 \le \frac{K_\eta}{N(N+1)} .
\end{equation}
Applying~Theorem~\ref{thm:hm} to $T_{N+1}-T_N$ finishes the proof.
\end{proof}

\begin{lemma}[The multiplier $S_N(D)$]\label{lem:S-real}
For $N \geq m$, the operators $S_N(D)$ satisfy
\begin{equation*}
	\opnorm{S_N(D)}\le C_q,\qquad
	\opnorm{S_N(D)-I}\le \frac{C_q}{N},\qquad
	\opnorm{S_{N+1}(D)-S_N(D)}\le \frac{C_q}{N^2} .
\end{equation*}
Here $C_q$ depends only on $\alpha,b,m,q$.
\end{lemma}
\begin{proof}
Apply~Theorem~\ref{thm:hm} to $S_N$, $S_N-1$ and $S_{N+1}-S_N$.
The required symbol bounds are~\eqref{eq:symbol-bounds} and
\eqref{eq:delta-symbol} at $\eta=0$, as in Lemma~\ref{lem:T-real}.
\end{proof}

\begin{lemma}[The shifted multiplier $T_N(D-i\alpha)$]\label{lem:T-lower}
If $b+\alpha<\mu_m$, then $T_N(D-i\alpha)$ satisfies~
\begin{align*}
	\opnorm{T_N(D-i\alpha)}\le C_q,\quad
	\opnorm{T_N(D-i\alpha)-I}\le \frac{C_q}{N},\\
	\opnorm{T_{N+1}(D-i\alpha)-T_N(D-i\alpha)}\le \frac{C_q}{N^2} 
\end{align*}
for $N \geq m$.
Here $C_q$ depends only on $\alpha,b,m,q$.
\end{lemma}
\begin{proof}
For $\sigma(\xi)=F(\xi-i\alpha)$ the supremum in~Theorem~\ref{thm:hm}
equals $\Mnorm[-\alpha]{F}$. Apply~\eqref{eq:symbol-bounds}
and~\eqref{eq:delta-symbol} with $\eta=-\alpha$ to
$T_N$, $T_N-1$ and $T_{N+1}-T_N$, respectively.
\end{proof}

\begin{lemma}[The shifted multiplier $S_N(D-i\alpha)$]\label{lem:S-lower}
%
If $b+\alpha<\mu_m$, then $S_N(D-i\alpha)$ satisfies~
\begin{align*}
	\opnorm{S_N(D-i\alpha)}\le C_q,\quad
	\opnorm{S_N(D-i\alpha)-I}\le \frac{C_q}{N},\\
	\opnorm{S_{N+1}(D-i\alpha)-S_N(D-i\alpha)}\le \frac{C_q}{N^2} 
\end{align*}
for $N \geq m$.
Here $C_q$ depends only on $\alpha,b,m,q$.
\end{lemma}
\begin{proof}
Use the analogous $\mathfrak M_{-\alpha}$ estimates as in
Lemma~\ref{lem:T-lower}.
\end{proof}

\begin{lemma}[The shifted multiplier $T_N(D+i\alpha)$]\label{lem:T-upper}
The operators $T_N(D+i\alpha)$ satisfy~
\begin{align*}
	\opnorm{T_N(D+i\alpha)}\le C_q,\qquad
	\opnorm{T_N(D+i\alpha)-I}\le \frac{C_q}{N},\\
	\opnorm{T_{N+1}(D+i\alpha)-T_N(D+i\alpha)}\le \frac{C_q}{N^2} 
\end{align*}
for $N \geq m$.
Here $C_q$ depends only on $\alpha,b,m,q$.
\end{lemma}
\begin{proof}
At $\eta=+\alpha$, the standing hypothesis $|b|<\mu_m$ gives
\eqref{eq:height}. Apply~Theorem~\ref{thm:hm} to the three symbols
as in Lemma~\ref{lem:T-lower}, now using $\mathfrak M_{+\alpha}$.
\end{proof}

\begin{lemma}[The shifted multiplier $S_N(D+i\alpha)$]\label{lem:S-upper}
The operators $S_N(D+i\alpha)$ satisfy~
\begin{align*}
	\opnorm{S_N(D+i\alpha)}\le C_q,\quad
	\opnorm{S_N(D+i\alpha)-I}\le \frac{C_q}{N},\\
	\opnorm{S_{N+1}(D+i\alpha)-S_N(D+i\alpha)}\le \frac{C_q}{N^2} 
\end{align*}
for $N \geq m$.
Here $C_q$ depends only on $\alpha,b,m,q$.
\end{lemma}
\begin{proof}
Analogous to the proof of Lemma~\ref{lem:T-upper}.
\end{proof}

For a fixed $d>0$, direct substitution in~\eqref{eq:S} gives
\begin{equation}\label{eq:shift-b}
 M_N(\xi-id;b)=M_N(\xi;b+d)\qquad(M=T\text{ or }S),
\end{equation}
where the second argument denotes the parameter $b$. Condition~\eqref{eq:height}
at $\eta=-d$ reads $b+d<\mu_m$. The proofs of
Lemmas~\ref{lem:T-lower} and~\ref{lem:S-lower} then apply
with $\mathfrak M_{-d}$ and a constant that may depend on $d$.
For $d=a=\alpha(2-\alpha)$ the condition is $b+a<\mu_m$.

The condition $b+d<\mu_m$ is sharp for the pair over all real $N\ge m$.
If $b+d\ge\mu_m$, take $N_*=\sqrt{(b+d)^2+a}$. Then $N_*\ge m$ and
$\mu_{N_*}=b+d<N_*$. The numerator of $S_{N_*}(\xi;b+d)$ contains
$\Gamma(-i\xi/\alpha)$, and its other Gamma factors are finite
and nonzero at zero. The resulting pole precludes a bounded ${L^q(\R)}$
multiplier by \cite[§ 2.5.5]{Gra:14}.

\begin{lemma}[Inverse identities on each line]\label{lem:multipliers}
On $L^q(\R)$ one has $T_N(D)S_N(D)=S_N(D)T_N(D)=I$.
If $b+\alpha<\mu_m$, then
\[
 T_N(D-i\alpha)S_N(D-i\alpha)=S_N(D-i\alpha)T_N(D-i\alpha)=I .
\]
At $D+i\alpha$ the two products equal $I$ under $|b|<\mu_m$ alone.
More generally, the two products at $D+i\eta$ equal $I$ on each fixed
line satisfying~\eqref{eq:height}. For both families $M_N(D+i\eta)$,
the three operator estimates of Lemma~\ref{lem:T-real} hold uniformly for $0\le\eta\le\alpha$.
\end{lemma}
\begin{proof}
Fix such a line. By~\eqref{eq:S}, the scalar symbols
$T_N(\xi+i\eta)$ and $S_N(\xi+i\eta)$ have product $1$ in either order.
Plancherel's theorem gives both operator identities on $L^2(\R)\cap L^q(\R)$.
Both factors are bounded on $L^q(\R)$ by~Theorem~\ref{thm:hm} and
Lemma~\ref{lem:uniform-symbols} at this same height. Density extends
the identities to all of $L^q(\R)$. For the uniform operator estimates,
use Corollary~\ref{cor:uniform-contour} in~\eqref{eq:symbol-bounds}
and~\eqref{eq:delta-symbol}, then apply~Theorem~\ref{thm:hm} separately at
each height.
\end{proof}

\begin{corollary}[Weight identity in the strict regime]\label{cor:strict-weight}
For $|b|<\mu_N$, the extensions of $T_N(D)$ and $S_N(D)$ are inverses
on $\mathcal E_q$. On ${L^q(\R)}$ the two boundary lines satisfy
\[
 S_N(D+i\alpha)=H_N(D)S_N(D),\qquad
 T_N(D+i\alpha)H_N(D)=T_N(D).
\]
\end{corollary}
\begin{proof}
Apply Lemmas~\ref{lem:T-real}, \ref{lem:S-real}, \ref{lem:T-upper} and~\ref{lem:S-upper} with $m=N$. Use the uniform contour
bound of Corollary~\ref{cor:uniform-contour} in Lemma~\ref{lem:glue}.
The identities follow from~\eqref{eq:recurrence} by Fourier multiplication.
\end{proof}

\subsubsection{The outer regime}

The sign of $b$ determines the support of the Green's function and the
choice of symbol in~\eqref{eq:outerS}.

\begin{proposition}[{The one-sided Green's function of $P_N(D)$}]\label{prop:outer}
Let $0<\alpha<2$, $1<q<\infty$, $N\ge1$, and $|b|>N$. The inverse
of $P_N(D)$ maps $L^q(\R)$ to $W^{2,q}(\R)$. {Its convolution kernel is supported in $[0,\infty)$ for $b>N$ and in $(-\infty,0]$ for $b<-N$.} The symbol $\widetilde S_N$ in~\eqref{eq:outerS} and its
reciprocal are analytic on a neighborhood of $0\le\Ima z\le\alpha$,
are bounded there with the Mikhlin bounds on each boundary line for
this fixed $N$, and obey
$\widetilde S_N(z+i\alpha)=H_N(z)\widetilde S_N(z)$.
\end{proposition}

We first establish the strip estimates used in the proof of Proposition~\ref{prop:outer}.

\begin{lemma}\label{lem:outer-symbol}
The symbols $\tilde{S}_N$ and $\tilde{T}_N$ as in~\eqref{eq:outerS} (henceforth called the {\textit{outer symbols}}) are analytic and nonzero on a neighborhood of the
closed upper strip. For $M=\widetilde S_N$ or $\widetilde T_N$,
uniformly in $0\le\eta\le\alpha$ as $|\xi|\to\infty$, we have
\[
 M(\xi+i\eta)=1+O(|\xi|^{-1}),\qquad
 \partial_\xi M(\xi+i\eta)=O(|\xi|^{-2}).
\]
\end{lemma}
\begin{proof}
For $b>N$ every real part of the arguments in the definition of $\tilde{S}_N$ is at least
$(b-N)/\alpha$; for $b<-N$ every real part of the arguments is at least
$(-N-b)/\alpha$. Both inequalities persist with a smaller positive
margin on an open neighborhood. The ratio asymptotics used in the proof of 
Lemma~\ref{lem:fixed-line} now apply with leading power zero since the
two numerator shifts have the same sum as the two denominator shifts. The derivative asymptotics follow as in the proof of Lemma~\ref{lem:fixed-line}.
\end{proof}

\begin{corollary}[Uniform outer contour bound]\label{cor:outer-bound}
For $|b|>N$, both outer symbols have a common finite bound over the
closed upper strip $\{z\in\mathbb{C} : 0\leq\textrm{Im}(z)\leq\alpha\}$. For fixed $b$ this bound can be chosen simultaneously
for all integer modes $1\le N<|b|$.
\end{corollary}
\begin{proof}
Use Lemma~\ref{lem:outer-symbol} at infinity and continuity on a compact
rectangle. For fixed $b$ the indicated set of modes is finite; take
the maximum of the bounds if it is nonempty.
\end{proof}

\begin{proof}[Proof of Proposition~\ref{prop:outer}]
Lemma~\ref{lem:stream-scalar} gives the inverse $P_N(D)^{-1}$. The formulas in
Subsection~\ref{sec:stream-modes} give the support of its convolution kernel.

The recurrence follows from the Gamma identity in
Lemma~\ref{lem:fixed-line}. Lemma~\ref{lem:outer-symbol} and
Corollary~\ref{cor:outer-bound} give the boundary multiplier
estimates and the uniform bound on the strip.
\end{proof}

\begin{lemma}\label{lem:out-T0}
The multiplier $\widetilde T_N(D)$ is bounded on ${L^q(\R)}$.
\end{lemma}
\begin{proof}
Lemma~\ref{lem:outer-symbol} gives the $\mathfrak M_0$ bound;
apply the Mikhlin-Hörmander multiplier theorem from Theorem~\ref{thm:hm}.
\end{proof}

\begin{lemma}\label{lem:out-S0}
The multiplier $\widetilde S_N(D)$ is bounded on ${L^q(\R)}$.
\end{lemma}
\begin{proof}
The same $\mathfrak M_0$ argument applies to $\widetilde S_N$.
\end{proof}

\begin{lemma}\label{lem:out-Tplus}
The multiplier $\widetilde T_N(D+i\alpha)$ is bounded on ${L^q(\R)}$.
\end{lemma}
\begin{proof}
Use the $\mathfrak M_{+\alpha}$ bound of Lemma~\ref{lem:outer-symbol}
and the Mikhlin-Hörmander multiplier theorem from Theorem~\ref{thm:hm}.
\end{proof}

\begin{lemma}\label{lem:out-Splus}
The multiplier $\widetilde S_N(D+i\alpha)$ is bounded on ${L^q(\R)}$.
\end{lemma}
\begin{proof}
Apply the same proof as for Lemma~\ref{lem:out-Tplus} to $\widetilde S_N$.
\end{proof}

\begin{lemma}\label{lem:out-Tminus}
For $b>N$ the multiplier $\tilde{T}_N(D-i\alpha)$ is bounded. For $b<-N$ it is bounded except
at $b=-N-\alpha$, where it has a simple pole.
\end{lemma}
\begin{proof}
Recall from Corollary~\ref{cor:orders} that $k_0$ and $k_-$
are the orders of $S_N$ at $0$ and $-i\alpha$, respectively,
and are related by~\eqref{eq:lower-order}.
Here $k_0=0$. For $b>N$, $b+\alpha>N$, so~\eqref{eq:lower-order}
gives $k_-=0$. For $b<-N$, one has $b+\alpha<\mu$ since
$N+\mu\ge\alpha$ (for $N=1$, $\mu=|1-\alpha|$; for $N\ge2$
use $N\ge2>\alpha$). Thus the only possible positive $k_-$ occurs at
$b+\alpha=-N$, where $k_-=1$. The reciprocal then has a pole.
\end{proof}

\begin{lemma}\label{lem:out-Sminus}
For $b>N$ the multiplier $\tilde{S}_N(D-i\alpha)$ is bounded. For $b<-N$ it is bounded except
when $b=-\mu-\alpha$ lies in this open regime; there it has a simple pole.
\end{lemma}
\begin{proof}
In the negative outer regime the only possible negative $k_-$ in
\eqref{eq:lower-order} occurs at $b+\alpha=-\mu$. This equality
requires $\mu>0$ in this regime, so the order is $-1$.
\end{proof}

\begin{corollary}[Outer inverse and weight identities]\label{cor:out-inverse}
For $A=D$ and $A=D+i\alpha$ one has
$\widetilde T_N(A)\widetilde S_N(A)=\widetilde S_N(A)\widetilde T_N(A)=I$.
At $A=D-i\alpha$ the same holds whenever both multipliers in
Lemmas~\ref{lem:out-Tminus} and~\ref{lem:out-Sminus} are bounded.
The real-line operators extend to bounded inverse maps on $\mathcal E_q$,
intertwining multiplication by $w$ with the respective upper-line operators.
\end{corollary}
\begin{proof}
For each stated line apply Lemma~\ref{lem:fixed-line}. For the extensions,
Corollary~\ref{cor:outer-bound} supplies the strip bound for both
symbols in Lemma~\ref{lem:glue}.
\end{proof}

In the strict and outer regimes, write $T$ for the extension on
$\mathcal E_q$ associated with $T_N$. Thus, with the preceding
notation $T_{{+}}=T_N(D+i\alpha)$, Lemma~\ref{lem:compatibility} gives
$T(Dv)=D(T_0v)$ and $T^{-1}(wv)=wT_{{+}}^{-1}v$ for $v\in {L^q(\R)}$.

\subsubsection{The negative endpoint}

We now fix a nonzero mode $n$, put $N=|n|$, and take
$b=-\mu_N$ with $\mu_N>0$. We use the symbols in~\eqref{eq:S}.

\begin{lemma}[Endpoint symbol estimates]\label{lem:end-symbol}
The symbol $S_N$ is analytic on a neighborhood of $0\le\mathrm{Im} z\le\alpha$.
Its only zero on this strip is a simple zero at $i\alpha$.
The reciprocal $T_N$ has a simple pole there and is regular and nonzero
elsewhere on the strip.
\end{lemma}
\begin{proof}
In the denominator of $S_N$, the factor $\Gamma(1+iz/\alpha)$ has a
simple pole at $z=i\alpha$. The real parts of the other three Gamma
arguments are bounded below on the strip by $(N-\mu_N)/\alpha$,
$2\mu_N/\alpha$ and $(N+\mu_N)/\alpha$, respectively. All are positive.
Since $1/\Gamma$ is entire with simple zeros at the nonpositive integers,
the first assertion follows. Taking the reciprocal implies the second claim.
\end{proof}

\begin{corollary}[Endpoint contour bound]\label{cor:end-bound}
Fix $0<\alpha<2$ and $N=|n|$ for a nonzero angular mode $n$,
with $\mu_N>0$, and set $b=-\mu_N$. Then one has
\[
 \sup_{0\le\Ima z\le\alpha}|S_N(z)|<\infty,\qquad
 \sup_{0\le\Ima z\le\alpha-\varepsilon}|T_N(z)|<\infty
 \quad \text{for } 0<\varepsilon<\alpha.
\]
\end{corollary}
\begin{proof}
	By Lemma~\ref{lem:end-symbol} the symbol $S_N$ does not have a pole on $0\le\Ima z\le\alpha$, whereas $T_N$ does not have a pole on $0\le\Ima z\le\alpha-\epsilon$ but does have one at $i\alpha$.
Now, the claim follows from Lemma~\ref{lem:fixed-line}.
\end{proof}

\begin{lemma}[Endpoint $T_N(D)$]\label{lem:end-T0}
The operator $T_0=T_N(D)$ is bounded on ${L^q(\R)}$.
\end{lemma}
\begin{proof}
The symbol does not have a pole on the real line, see Lemma~\ref{lem:end-symbol}.
Lemma~\ref{lem:fixed-line} implies the claim.
\end{proof}

\begin{lemma}[Endpoint $S_N(D)$]\label{lem:end-S0}
The operator $S_0=S_N(D)$ is bounded on ${L^q(\R)}$.
\end{lemma}
\begin{proof}
The same argument as in Lemma~\ref{lem:end-T0} applies to $S_N$.
\end{proof}
\begin{lemma}[Endpoint $S_N(D+i\alpha)$]\label{lem:end-Splus}
The operator $S_{{+}}=S_N(D+i\alpha)$ is bounded and injective on ${L^q(\R)}$.
It is not bounded from below.
\end{lemma}
\begin{proof}
The shifted symbol is regular on the whole line, so Lemma~\ref{lem:fixed-line}
gives boundedness. Its only zero is at frequency zero. If $S_{{+}}v=0$, division
by the smooth symbol away from zero shows that $\widehat v$ is supported
at zero. Thus $v$ is a polynomial, and the only polynomial in $L^q(\R)$ is zero.
For the lack of a lower bound take a nonzero $f$ with $\widehat f\in C_c^\infty(\R)$
and put $f_\varepsilon(s)=\varepsilon^{1/q}f(\varepsilon s)$. The norm
$\|f_\varepsilon\|_q=\|f\|_q$ is fixed. After undoing the dilation, the
output has Fourier transform $S_N(i\alpha+\varepsilon\xi)\widehat f(\xi)$,
which tends to zero in $C_c^\infty$ on a fixed compact set. The output
norm therefore tends to zero.
\end{proof}

\begin{lemma}[Endpoint $T_N(D+i\alpha)$]\label{lem:end-Tplus}
The symbol $T_N(\xi+i\alpha)$ does not define a bounded multiplier on ${L^q(\R)}$.
\end{lemma}
\begin{proof}
By Lemma~\ref{lem:end-symbol} the symbol 
has a simple pole at $\xi=0$. Hence, the claim follows from
Lemma~\ref{lem:fixed-line}.
\end{proof}

At $b=-\mu_N$ with $\mu_N>0$, $S_N(D)$ is an isomorphism on
$L^q(\R)$ with inverse $T_N(D)$. On $L_w^q(\R)$ its extension acts by
\[
 S_w(wg)=wS_N(D+i\alpha)g,\qquad g\in L^q(\R),
\]
by Lemma~\ref{lem:weighted-compatibility}. Since multiplication by $w$
is an isometry onto $L_w^q(\R)$, Lemma~\ref{lem:end-Splus} shows that
$S_w$ is bounded and injective there, and has no bounded inverse.

\begin{lemma}[Endpoint $T_N(D-i\alpha)$]\label{lem:end-Tminus}
The operator $T_N(D-i\alpha)$ is bounded on $L^q(\R)$ exactly when
$N+\mu_N\ne\alpha$. When $N+\mu_N=\alpha$, the shifted symbol has a
simple pole at frequency zero. When $2\mu_N=\alpha$, it has a simple zero there.
\end{lemma}
\begin{proof}
At $b=-\mu_N$, the order of $S_N$ at zero is zero. Formula~\eqref{eq:lower-order}
shows that the order of $S_N$ at $-i\alpha$ is
\[
 k_-=-\mathbf1_{\{2\mu_N=\alpha\}}+\mathbf1_{\{N+\mu_N=\alpha\}}.
\]
The two equalities are disjoint since $N>\mu_N$. Furthermore, the order of $T_N$ at $-i\alpha$ is
$-k_-$, so the claim follows from Lemma~\ref{lem:fixed-line}.
\end{proof}

\begin{lemma}[Endpoint $S_N(D-i\alpha)$]\label{lem:end-Sminus}
The operator $S_N(D-i\alpha)$ is bounded on $L^q(\R)$ exactly when
$2\mu_N\ne\alpha$. When $2\mu_N=\alpha$, the shifted symbol has a simple pole
at frequency zero. When $N+\mu_N=\alpha$, it has a simple zero there.
\end{lemma}
\begin{proof}
Use the order $k_-$ computed in the proof of Lemma~\ref{lem:end-Tminus}
and apply Lemma~\ref{lem:fixed-line} to $S_N$.
\end{proof}

\begin{corollary}[Endpoint inverse identities]\label{cor:end-inverse}
On $L^q(\R)$ one has $T_0S_0=S_0T_0=I$. The two inverse identities hold
at $D-i\alpha$ precisely when $2\mu_N\ne\alpha$ and $N+\mu_N\ne\alpha$.
At $D+i\alpha$, the bounded operator $S_{{+}}$ has no bounded inverse.
\end{corollary}
\begin{proof}
Multiply the reciprocal symbols on each line on which both do not have poles and
use the inverse criterion of Lemma~\ref{lem:fixed-line}. The exceptions
on the lower line follow from Lemmas~\ref{lem:end-Tminus}
and~\ref{lem:end-Sminus}. On the upper line apply Lemma~\ref{lem:end-Splus}.
\end{proof}
\begin{lemma}[The injective endpoint extension]\label{lem:endpoint}\label{lem:end-extension}
Let $S_0=T_0^{-1}$ and $S_{{+}}=S_N(D+i\alpha)$ be the bounded operators above.
Then $S_0$ has a bounded injective extension $\widetilde S$ to the space
$\mathcal E_q$ in~\eqref{eq:sum-space}. For every $V\in L^q(\R)$,
\[
 \widetilde S(DV)=D(S_0V),\qquad
 \widetilde S(wV)=wS_{{+}}V.
\]
\end{lemma}
\begin{proof}
Corollary~\ref{cor:end-bound} and Lemmas~\ref{lem:weighted-compatibility}
and~\ref{lem:compatibility}, applied to $S_N$, give the extension and both
identities. To prove injectivity, fix $r>0$ and write
\[
 S_N(z)=Q(z)\frac{iz+\alpha}{iz-r},\qquad
 Q(z)=S_N(z)\frac{iz-r}{iz+\alpha}.
\]
The simple zero at $i\alpha$ cancels, and $iz-r$ vanishes only at $-ir$.
Thus $Q$ and $Q^{-1}$ are analytic on a neighborhood of the closed
upper strip. On compact subsets their boundary Mikhlin estimates follow
from smoothness. At infinity the Gamma-ratio estimates of
Lemma~\ref{lem:fixed-line} and the rational factor give those estimates
and uniform boundedness on the strip. The extensions of the multipliers $Q$ and $Q^{-1}$
to $\mathcal E_q$ are therefore inverses by Lemma~\ref{lem:compatibility}.

Write $J_r=(r-iD)^{-1}$ as in the proof of Lemma~\ref{lem:compatibility}.
The rational factor acts as $I-(r+\alpha)J_r$ on each summand of
$\mathcal E_q$, by Fourier multiplication and conjugation by $w$,
respectively. Hence $\widetilde S F=0$ implies
$(iD+\alpha)J_rF=0$, so $J_rF=cw$ for a constant $c$.
Here $J_rF\in L^q(\R)+L_w^q(\R)$, whereas $w\notin L^q(\R)+L_w^q(\R)$.
Indeed, $w=f+wg$ with $f,g\in L^q(\R)$ would imply
$1=w^{-1}f+g\in L^q(-\infty,0)$ since $w^{-1}\le1$ on that half-line.
Thus $J_rF=0$, and $F=(r-iD)J_rF=0$.
\end{proof}

\subsubsection[Assembly on the angular spaces and Hilbert-space unitarity]{Assembly on the angular spaces and Hilbert-space {unitarity}}

For fixed $b$, all sufficiently large frequencies satisfy $|b|<\mu_N$.
We use the uniform estimates for these frequencies and treat the finitely
many remaining modes individually.

\begin{proof}[{Proof of Proposition~\ref{prop:assembled-multiplier}.}]
Let $m_*=\max\{m,K+1\}$, with $K=\max\{1,\lceil|b|\rceil\}$.
If $N<K$ then $N<|b|$, while $N>K$ gives
$\mu_N\ge\mu_{K+1}>K\ge |b|$ since $a\le1$.
Thus only the mode $N=K$ can violate the modal condition, and it is
retained exactly when $m\mid K$. On $N\ge m_*$, Lemmas~\ref{lem:T-real}
and~\ref{lem:S-real} give the $O(N^{-1})$ approximation to the identity
and the $O(N^{-2})$ successive differences. Lemma~\ref{lem:multipliers}
gives both scalar inverse identities. The Abel series in
Corollary~\ref{cor:assembly-generic-cut} therefore defines inverse bounded
multipliers on $Y_{m_*}^{\mathrm{cut}}$ with coefficients
$T_N(D)$ and $S_N(D)$.

Write $R_{m_*}$ for the Abel series with coefficients $T_N(D)$. For a finite symmetric angular sum the complete
multiplier is
\[
 R_{m_*} P_{m_*}^{\mathrm{cut}} F+
 \sum_{\substack{n\in m\Z\\0<|n|<m_*}}
      (T_{|n|}(D)F_n)e^{in\theta}.
\]
The first term preserves $m$-fold symmetry. The sum is finite and its
coefficient projections are bounded. Each selected pair in that sum is
boundedly invertible by Lemma~\ref{lem:multipliers},
Corollary~\ref{cor:end-inverse}, or Corollary~\ref{cor:out-inverse},
according to its regime. Replacing $R_{m_*}$
by its inverse and $T_N$ by $S_N$ gives the inverse on finite angular
sums and hence on $Y_m$ by density. None of these bounds depends on $\beta$.
\end{proof}

The multiplier estimates depend only on absolute frequency, so the same
nonlocality-removing transformation acts on the cutoff space.
\par\nopagebreak[4]
\begin{corollary}\label{cor:assembled-multiplier-cut}
Assume \eqref{eq:orders-cut},
or equivalently, let $N\ge m$ satisfies $-\mu_N\le b<\mu_N$
or $N<|b|$, then
\begin{equation}\label{eq:Tcut-definition}
 (\mathcal T_m^{\mathrm{cut}}F)_0=F_0,\qquad
 (\mathcal T_m^{\mathrm{cut}}F)_n=T_{|n|}(D)F_n\quad(|n|\ge m)
\end{equation}
defines a bounded isomorphism
$\mathcal T_m^{\mathrm{cut}}:Y_m^{\mathrm{cut}}\to Y_m^{\mathrm{cut}}$.
Its inverse is the identity on the radial coefficient and acts as $S_{|n|}(D)$
on every coefficient $|n|\ge m$. Both norms are independent of $\beta$.
The restriction to $Y_m$ is exactly $\mathcal T_m$.
\end{corollary}
\begin{proof}
Use the same high-frequency operator $R_{m_*} P_{m_*}^{\mathrm{cut}}$ as in
Proposition~\ref{prop:assembled-multiplier} and sum the remaining terms over
all $m\le |n|<m_*$. {The only possible exceptional
frequency, $K$, is retained exactly when $m\le K$.} The condition~\eqref{eq:orders-cut} makes each of these modal multipliers boundedly invertible. The coefficient formulas for the resulting
operator and its inverse agree on the symmetric subspace.
\end{proof}
\begin{corollary}[Uniform contour bounds on the retained modes]\label{cor:assembled-contours}
Assume the condition on $m$ of Proposition~\ref{prop:assembled-multiplier}
or Corollary~\ref{cor:assembled-multiplier-cut}, respectively. There is a
constant $C=C(\alpha,b,m)$ such that, for every retained nonzero frequency
$N=|n|$,
\[
 \sup_{\xi\in\R,\ 0\le\eta\le\alpha}|S_N(\xi+i\eta)|\le C.
\]
The same bound holds for $T_N$ on every such mode with $b\ne-\mu_N$.
At a retained endpoint $b=-\mu_N$, $T_N$ has a pole at $i\alpha$.
\end{corollary}
\begin{proof}
For $N\ge m_*$, Corollary~\ref{cor:uniform-contour} bounds both symbols
uniformly. There are finitely many lower retained frequencies. For each
one take the bound from Corollary~\ref{cor:uniform-contour} with $m=N$ in
the strict regime, Corollary~\ref{cor:outer-bound} in the outer regimes,
or Corollary~\ref{cor:end-bound} for $S_N$ at the negative endpoint.
Taking the maximum gives the claimed constant.
The endpoint pole is identified in Lemma~\ref{lem:end-Tplus}.
\end{proof}

For a fixed mode with $\mu_N>0$, the interval for $b$ translates into the following interval for $\gamma$.
\begin{equation}\label{eq:weightinterval}
 -\mu_N\le b<\mu_N
 \quad\Longleftrightarrow\quad
 q(2-\sqrt{N^2-a})-2<\gamma\le q(2+\sqrt{N^2-a})-2.
\end{equation}
The equality at the left endpoint in $b$ is included; the opposite endpoint
is not.

\medskip 

We next identify, in the Hilbert case $q=2$, exactly which admissible weight
makes this multiplier unitary. Unlike the coordinate maps $\mathcal U_m$ and $E_m$,
$\mathcal T_m$ preserves the Hilbert norm if and only if $\gamma=2+\alpha$.
\begin{lemma}\label{lem:T-hilbert}
 {Fix $0<\alpha<2$.} Let $q=2$, $\gamma=2+\alpha$, and choose
an integer $m\ge2$, or take $m=1$ with $0<\alpha\le2/3$. Then the map
$\mathcal T_m:Y_m\to Y_m$ is unitary. Conversely, among the weights
$\gamma$ satisfying the weight condition in \eqref{eq:orders-sym} with $q=2$,
$\mathcal T_m$ is unitary if and only if $\gamma=2+\alpha$. 
\end{lemma}
\begin{proof}
For this weight, \eqref{eq:parameters} gives
$b=-\alpha/2$ and $c=1/2-2/\alpha$. The admissibility condition is
\begin{equation}\label{eq:hilbert-admissibility}
 m^2\ge 2\alpha-\tfrac34\alpha^2.
\end{equation}
Its right-hand side is at most $4/3$ on $0<\alpha<2$, so it holds for
$m\ge2$. For $m=1$, it holds precisely when $0<\alpha\le2/3$.
The equality case is included by Lemma~\ref{lem:endpoint}.
{Here $|b|=\alpha/2<1$, so every retained nonzero frequency
uses~\eqref{eq:S}.} On a nonzero angular mode of absolute frequency $N$, \eqref{eq:S} becomes{\begin{equation}\label{eq:hilbert-symbol}
 T_N(z)=
 \frac{\Gamma(\tfrac12+(N-iz)/\alpha)
       \Gamma(\tfrac12+(\mu_N+iz)/\alpha)}
      {\Gamma(\tfrac12+(\mu_N-iz)/\alpha)
       \Gamma(\tfrac12+(N+iz)/\alpha)}.
\end{equation}}
The Gamma function satisfies
$\Gamma(\overline z)=\overline{\Gamma(z)}$ away from its poles.
For {$z=\xi$}, each denominator factor in \eqref{eq:hilbert-symbol}
is the complex conjugate of the corresponding numerator factor with
the same real part. Hence numerator and denominator have the same
modulus, proving {$|T_N(\xi)|=1$} for every real $\xi$.
Plancherel's theorem in $s$ and in the angular variable, summing over
$n\in m\Z$, proves that $\mathcal T_m$ preserves the Hilbert norm.
Its bounded inverse from Proposition~\ref{prop:assembled-multiplier}
proves surjectivity, and hence unitarity.

For the converse, suppose $q=2$ and the {Gamma multiplier defined by~\eqref{eq:calT}} is unitary.
{Choose a retained $N$ so large that $|b|<\mu_N$. Unitarity on that mode
forces its continuous symbol to have modulus one on the real axis, in particular
$|T_N(0)|=1$.}
At $z=0$, \eqref{eq:logS} remains valid even at $b=-\mu_N$,
since both digamma arguments are positive there. The digamma function
is strictly increasing on $(0,\infty)$, as follows from
$\Psi'(x)=\sum_{j=0}^\infty(x+j)^{-2}>0$.
Therefore the integrand in \eqref{eq:logS} has the strict sign of
$2b+\alpha$ throughout $[\mu_N,N]$. This interval has positive length
because $a=\alpha(2-\alpha)>0$, so $S_N(0)=1$ if and only if
$b=-\alpha/2$. Since $S_N(0)>0$ and $b=1-\gamma/2$ when $q=2$,
$|T_N(0)|=1$ forces $\gamma=2+\alpha$.
\end{proof}

The same unit-modulus symbols preserve the Hilbert norm on every retained
frequency of the cutoff space.
\par\nopagebreak[4]
\begin{corollary}\label{cor:Tcut-hilbert}
 {Fix $0<\alpha<2$.} Let $q=2$, and choose
an integer $m\ge2$, or take $m=1$ with $0<\alpha\le2/3$. Then the map $\mathcal{T}_m^{\mathrm{cut}} \colon Y_m^{\mathrm{cut}}\to Y_m^{\mathrm{cut}}$ is unitary if and only if $\gamma=2+\alpha$.
\end{corollary}
\begin{proof}
The admissibility check \eqref{eq:hilbert-admissibility} and the scalar
identity {$|T_N(\xi)|=1$} hold for every $N\ge m$.
Plancherel's theorem now sums over $n=0$ and $|n|\ge m$.
Together with the inverse in Corollary~\ref{cor:assembled-multiplier-cut},
this proves unitarity on the cutoff space. The necessity argument in Lemma~\ref{lem:T-hilbert} applies to any sufficiently large admissible frequency.
\end{proof}

This completes the construction of the similarity multiplier on the
admissible modes. The spectral classifications in
Subsections~\ref{sec:other-weights} and~\ref{sec:other-weights-phi} also
require the zeros and poles of the symbols from~\eqref{eq:S} at the
remaining weights.

\subsubsection{The open intervals}

Recall that the symbols $T_N$ and $S_N$ are given by \eqref{eq:S}.
Fix $N=|n|\ge1$ and write $\mu=\mu_N$. In the first interval
the interior zero belongs to $S_N$ and in the second to $T_N$.

\begin{lemma}[Zeros and poles in the two open intervals]\label{lem:gap}
If $-N<b<-\mu$, then $S_N$ has a single zero on $0\le\Ima z\le\alpha$,
a simple zero at $z=i(\alpha+b+\mu)$, and has no pole on this strip.
If $\mu<b<N$, then $T_N$ has a single zero on this strip,
a simple zero at $z=i(b-\mu)$, and has no pole there.
Both zeros lie strictly inside the strip. In either case the reciprocal
has a simple pole at the same point.
\end{lemma}
\begin{proof}
In the variable $u=b+iz$ the possible poles of $S_N$ are
$-N-(k+1)\alpha$ and $\mu+k\alpha$, $k=0,1,\ldots$.
Its possible zeros are $-\mu-(k+1)\alpha$ and $N+k\alpha$.
Coincident factors cancel. A point in either list corresponds to a
point in the closed upper strip precisely when it lies in $[b-\alpha,b]$.
We have
\begin{equation}\label{eq:gapwidth}
 0<N-\mu\le\alpha .
\end{equation}
Indeed, $\mu=|1-\alpha|$ for $N=1$, and
$(N-\mu)/\alpha=(2-\alpha)/(N+\mu)<1$ for $N\ge2$.
For $-N<b<-\mu$ the only listed value in $[b-\alpha,b]$ is
$-\mu-\alpha$, a zero. For $\mu<b<N$ the only such value is $\mu$,
a pole. In each case the corresponding point is interior, the factor
is simple and no other factor cancels it. Since $u=b-\Ima z$ at
$\Rea z=0$, this gives the stated heights.
\end{proof}

\begin{corollary}[Contour bounds in the open intervals]\label{cor:gap-strip}
For fixed $N,b$, $S_N$ is bounded on $0\le\Ima z\le\alpha$ when
$-N<b<-\mu$, and $T_N$ is bounded there when $\mu<b<N$.
For the reciprocal (i.e. for $T_N$  when $-N<b<-\mu$ or for $S_N$ when $\mu<b<N$), a contour shift necessarily crosses the interior pole and we get an additional term from the residue theorem.
\end{corollary}
\begin{proof}
The strip bounds follow from Lemmas~\ref{lem:gap} and~\ref{lem:fixed-line}.
For the reciprocal (i.e. for $T_N$  when $-N<b<-\mu$ or for $S_N$ when $\mu<b<N$), apply the residue theorem at the simple pole, or
subtract the principal part before shifting the contour.
\end{proof}

\begin{lemma}\label{lem:gapops}
Suppose that $-N<b<-\mu_N$ or $\mu_N<b<N$.
Then $T_N(D)$, $S_N(D)$, $T_N(D+i\alpha)$ and $S_N(D+i\alpha)$
are bounded on $L^q(\mathbb R)$. On each of the lines
$\operatorname{Im}z=0$ and $\operatorname{Im}z=\alpha$,
the two corresponding operators are inverses of one another.

Let $k_-$ denote the order of $S_N$ at $z=-i\alpha$, as in
Corollary~\ref{cor:orders}. Then $T_N(D-i\alpha)$ is bounded on
$L^q(\mathbb R)$ exactly when $k_-\le 0$, and $S_N(D-i\alpha)$
is bounded on $L^q(\mathbb R)$ exactly when $k_-\ge 0$.
The two operators are bounded inverses of one another exactly
when $k_-=0$, or equivalently when
$b+\alpha\notin\{-N,-\mu_N,\mu_N,N\}$.
\end{lemma}
\begin{proof}
\emph{{Step 1: the multiplier $T_N$.}}
Lemma~\ref{lem:gap} excludes poles on both upper-strip boundaries.
Apply Lemma~\ref{lem:fixed-line} on each line.
The order of $S_N$ at zero is zero, so by~\eqref{eq:lower-order}
the order of $T_N$ at $-i\alpha$ is $j_\mu(t)-j_N(t)$.

\emph{{Step 2: $S_N$ and the inverse identities.}}
The boundary argument is the same for $S_N$. On the lower line its
order is the negative of that of $T_N$. Lemma~\ref{lem:fixed-line}
gives both inverse identities on each line where both symbols are bounded.
Since $\mu<N$, on the lower line their orders vanish simultaneously
precisely when $t\notin\{-N,-\mu,\mu,N\}$.
\end{proof}

\begin{corollary}[{A} nontrivial kernel on the sum space]\label{cor:gap-kernel}
Let $F=S_N$ for $-N<b<-\mu$ and $F=T_N$ for $\mu<b<N$.
Write $i\eta_0$ for the zero of $F$ found in Lemma~\ref{lem:gap}. The extension
of $F(D)$ to $\mathcal E_q$ has kernel
$\operatorname{span}\{e^{-\eta_0 s}\}$.
\end{corollary}
%
\begin{proof}
Let \(F=S_N\) when \(-N<b<-\mu\), and let \(F=T_N\) when
\(\mu<b<N\). In either case, Lemma~\ref{lem:gap} gives a simple
zero at \(z=i\eta_0\), where \(0<\eta_0<\alpha\).

\medskip
\noindent\emph{{Step 1: factor out the simple zero.}}
Fix \(r>0\) and write
\[
  F(z)=Q(z)\frac{iz+\eta_0}{iz-r},
  \qquad
  Q(z)=F(z)\frac{iz-r}{iz+\eta_0}.
\]
Since \(iz+\eta_0=i(z-i\eta_0)\), the simple zero of \(F\) at
\(z=i\eta_0\) cancels the zero in the denominator of \(Q\).
Moreover, \(iz-r=-(\eta_0+r)\neq 0\) at \(z=i\eta_0\), so
\(Q(i\eta_0)\neq 0\) after cancellation. Thus \(Q\) and \(1/Q\)
are analytic on a neighborhood of the closed upper strip and
satisfy the same bounds at infinity as in
Lemma~\ref{lem:fixed-line}. By the multiplier argument in the
proof of Lemma~\ref{lem:endpoint}, \(Q(D)\) extends to a bounded
invertible operator on \(\mathcal E_q\), with inverse \((1/Q)(D)\).

Let \(J_r=(r-\partial_s)^{-1}\). Since \(\partial_s\) has symbol
\(iz\), the identity
\[
  \frac{iz+\eta_0}{iz-r}
  =1-\frac{r+\eta_0}{r-iz}
\]
implies
\[
  F(D)=Q(D)\bigl[I-(r+\eta_0)J_r\bigr]
  \qquad\text{on }\mathcal E_q.
\]
By invertibility of \(Q(D)\), we therefore have
\[
  F(D)v=0
  \quad\Longleftrightarrow\quad
  v=(r+\eta_0)J_rv.
\]

\medskip
\noindent\emph{{Step 2: identify the possible kernel elements.}}
Suppose that $v\in\mathcal E_q$ satisfies $F(D)v=0$, and set
$u=J_rv$. By the definition of $J_r$ this yields
\begin{equation*}
  (r-\partial_s)u=v=(r+\eta_0)u.
\end{equation*}
By subtracting $ru$ from both sides we obtain
\begin{equation*}
     u'+\eta_0u=0 .
\end{equation*}
Multiplication by
\(e^{\eta_0s}\) yields
\[
  \frac{d}{ds}\bigl(e^{\eta_0s}u\bigr)=0.
\]
A distribution with zero derivative on \(\mathbb R\) is constant.
Hence \(u(s)=Ce^{-\eta_0s}\) for some constant \(C\). Since
\(v=(r+\eta_0)u\), it follows that
\[
  \ker_{\mathcal E_q}F(D)
  \subseteq \operatorname{span}\{e^{-\eta_0s}\}.
\]

\medskip
\noindent\emph{{Step 3: verify membership in the sum space.}}
Let $f(s)=e^{-\eta_0s}$ and write $f=f_++f_-$, where
\begin{equation*}
  f_+(s)=e^{-\eta_0s}\mathbf{1}_{[0,\infty)}(s),
  \qquad
  f_-(s)=e^{-\eta_0s}\mathbf{1}_{(-\infty,0)}(s).
\end{equation*}
Since $\eta_0>0$,
\begin{equation*}
  \|f_+\|_{L^q(\mathbb R)}^q
  =\int_0^\infty e^{-q\eta_0s}\,ds
  =\frac{1}{q\eta_0}<\infty.
\end{equation*}
Thus $f_+\in L^q(\mathbb R)$.

For the negative half, recall that $f_-\in L_w^q(\mathbb R)$
if \(f_-/w\in L^q(\mathbb R)\). The estimate
$w(s)\ge c e^{-\alpha s}$ for \(s<0\), with $c>0$, gives
\begin{equation*}
  \left\|\frac{f_-}{w}\right\|_{L^q(\mathbb R)}^q
  =\int_{-\infty}^0
    \left|\frac{e^{-\eta_0s}}{w(s)}\right|^q\,ds
  \le c^{-q}\int_{-\infty}^0 e^{q(\alpha-\eta_0)s}\,ds
  =\frac{c^{-q}}{q(\alpha-\eta_0)}<\infty,
\end{equation*}
where the integral converges since $\eta_0<\alpha$.
Consequently, $f_-\in L_w^q(\mathbb R)$, and the decomposition
$f=f_++f_-$ shows that
\begin{equation*}
  f\in L^q(\mathbb R)+L_w^q(\mathbb R)\mathrel\subseteq\mathcal E_q.
\end{equation*}

\medskip
\noindent\emph{{Step 4: the reverse inclusion.}}
Since $f'=-\eta_0f\in\mathcal E_q$, we have
\begin{equation*}
  (r-\partial_s)f=(r+\eta_0)f.
\end{equation*}
Applying $J_r=(r-\partial_s)^{-1}$ yields
\begin{equation*}
  f=(r+\eta_0)J_rf.
\end{equation*}
Thus $f$ satisfies the kernel equation from Step~1, so
$F(D)f=0$. By linearity, every multiple of $f$ also lies in
the kernel. Combining this with the inclusion from Step~2 gives the claim.
\end{proof}

\subsubsection{The positive endpoint}

At the positive endpoint $b=\mu_N$, the zero of $T_N$ lies on the real line.
We determine its effect on the range of $T_N(D)$.

\begin{lemma}\label{lem:positive}
{Suppose $b=\mu_N>0$.} The multiplier $T_N(D)$ is bounded and injective on ${L^q(\R)}$. Its symbol has a simple
zero at frequency zero, where $S_N$ has a pole. On the upper line
$T_N(D+i\alpha)$ and $S_N(D+i\alpha)$ are bounded inverses.
On the lower line $T_N(D-i\alpha)$ is always bounded, and
$S_N(D-i\alpha)$ is bounded precisely when $N-\mu=\alpha$.
In that case the lower-line multipliers are inverses.
\end{lemma}
\begin{proof}

\emph{{Step 1: the multiplier $T_N$.}}
The interval $[\mu-\alpha,\mu]$ satisfies the requirements of Lemma~\ref{lem:gap}
only at the simple pole $u=\mu$ of $S_N$. Hence $T_N$ is analytic on the
closed upper strip, with a simple zero at $z=0$ and no zero on the upper
boundary. Lemma~\ref{lem:fixed-line} gives boundedness on both lines.
Injectivity on ${L^q(\R)}$ follows as in Lemma~\ref{lem:end-Splus}: a vector
in the kernel has Fourier transform supported at zero and hence is a
polynomial, which cannot lie in $L^q(\R)$. On the lower line the order of $S_N$ is
$-1+\mathbf1_{\{\mu+\alpha=N\}}$ by~\eqref{eq:lower-order}, so the
order of $T_N$ is nonnegative.

\smallskip 

\emph{{Step 2: $S_N$ and the inverse identities.}}
Take the reciprocal on each line. Lemma~\ref{lem:fixed-line} gives the
claimed boundedness and both inverse identities wherever the two
symbols are bounded.
\end{proof}

\begin{corollary}[Contour bound at the positive endpoint]\label{cor:positive-strip}
If $b=\mu>0$, $T_N$ is bounded on $0\le\Ima z\le\alpha$. Moreover,
$\int_\R T_N(D)f\dd s=0$ whenever $f\in {L^q(\R)}$ and $T_N(D)f\in L^1(\R)$.
\end{corollary}
\begin{proof}
The strip bound follows from Lemmas~\ref{lem:positive} and~\ref{lem:fixed-line}.
On the real line write $T_N(z)=iz(iz-r)^{-1}Q(z)$ with $r>0$.
Removal of the simple zero makes $Q(D)$ bounded and invertible.
Thus $T_N(D)f=\partial_s g$, where
$g=(\partial_s-r)^{-1}Q(D)f\in W^{1,q}(\R)$. If $g'\in L^1(\R)$,
the limits of $g$ at both ends exist and are zero since $g\in {L^q(\R)}$.
Integration gives the assertion.
\end{proof}

\subsubsection{The double root}

Here the two endpoints coincide, and the Gamma ratios reduce
to rational functions.

\begin{lemma}[The double root $N=\alpha=1$, $b=\mu=0$]\label{lem:double}
On the real line $T_N(D)$ is bounded and injective on ${L^q(\R)}$ and $S_N(D)$
is unbounded. On the line of $D+i$, $S_N$ is bounded and injective and
$T_N$ is unbounded. On the line of $D-i$ the two are bounded inverses.
Neither symbol is bounded throughout the closed upper strip.
\end{lemma}
\begin{proof}
At $N=\alpha=1$, Gamma recurrence reduces~\eqref{eq:S} to
$T_N(z)=-u/(1+u)$ and $S_N(z)=-(1+u)/u$, where $u=b+iz$.
For $b=0$ the zero of $T_N$ is at $z=0$ and its pole is at $z=i$.
Evaluate these rational symbols on each line and use the Fourier
support argument from Lemma~\ref{lem:positive} at the simple zeros.
\end{proof}

\subsection{The angular change of variables}

 {With $w$ as} in \eqref{eq:H}, define
\begin{equation}\label{eq:E-S}
 E:Y\to Y,\qquad
 (EF)(s,\theta)=F(s,\theta+\beta w(s)),
\end{equation}
with inverse
\[
 (E^{-1}F)(s,\theta)=F(s,\theta-\beta w(s)).
\]
The symmetric restriction is
\begin{equation}\label{eq:Em-definition}
 E_m:=E|_{Y_m}:Y_m\to Y_m.
\end{equation}

\begin{lemma}\label{lem:bounded-changes}
Fix $\alpha>0$,  {$1<q<\infty$} and $m\ge1$. The map
$E_m:Y_m\to Y_m$ is an isometric isomorphism, with inverse
$E^{-1}|_{Y_m}$. On every allowed mode,
\[
 (E_mF)_n(s)=e^{in\beta w(s)}F_n(s)\qquad(n\in m\Z).
\]
\end{lemma}
\begin{proof}
For almost every fixed $s$, the change in $\theta$ is a translation of
$\T$, so it preserves the angular integral of $|F|^q$.
Integration in $s$ proves the isometry. Both translations preserve the
identity $F(s,\theta+2\pi/m)=F(s,\theta)$ and are inverse to one another.
The coefficient formula follows by a change of angular variable.
\end{proof}

Since the angular change of variables multiplies rather than mixes
Fourier coefficients, it preserves the cutoff condition as well.
\par\nopagebreak[4]
\begin{corollary}\label{cor:Ecut}
With the same parameters, the map
\begin{equation}\label{eq:Ecut-definition}
 E_m^{\mathrm{cut}}:=E|_{Y_m^{\mathrm{cut}}}:
 Y_m^{\mathrm{cut}}\to Y_m^{\mathrm{cut}}
\end{equation}
is an isometric isomorphism with inverse $E^{-1}|_{Y_m^{\mathrm{cut}}}$.
On every retained coefficient it multiplies by $e^{in\beta w(s)}$.
\end{corollary}
\begin{proof}
The coefficient formula for $E$ and $E^{-1}$ preserves precisely the
vanishing conditions in \eqref{eq:Ycut}. Their ambient norm identities
therefore restrict to the cutoff space.
\end{proof}

\medskip 

Angular translation is unitary in the Hilbert case for every weight,
without a frequency admissibility restriction.
\par\nopagebreak[4]
\begin{corollary}\label{cor:E-hilbert}
Fix $\alpha>0$,  {$q=2$}, $\gamma\in\R$, and $m\ge1$.
Then the map $E_m:Y_m\to Y_m$ is unitary. 
\end{corollary}
\begin{proof}
Lemma~\ref{lem:bounded-changes} gives a surjective linear isometry on
the Hilbert space $Y_m$. It is therefore unitary.
\end{proof}

The cutoff angular map has the same unrestricted Hilbert-space property.
\par\nopagebreak[4]
\begin{corollary}\label{cor:Ecut-hilbert}
Fix $\alpha>0$,  {$q=2$}, $\gamma\in\R$, and $m\ge1$.
Then the map $E_m^{\mathrm{cut}}:Y_m^{\mathrm{cut}}\to Y_m^{\mathrm{cut}}$
is unitary. 
\end{corollary}
\begin{proof}
Apply the same Hilbert-space observation to the cutoff isometry in
Corollary~\ref{cor:Ecut}.
\end{proof}

For fixed $\alpha,q,\gamma$, choose an integer $m$ satisfying
\eqref{eq:admissible}. Only finitely many positive integers $N$ satisfy
$N<|b|<m$. If $\mathcal F\subset\{n\in\Z\setminus\{0\}:|n|<|b|\}$,
define the enlarged cutoff space
\[
 X_{m,\mathcal F}^{\mathrm{cut}}
 :=X_m^{\mathrm{cut}}\oplus\bigoplus_{n\in\mathcal F}X^{(n)},
 \qquad
 Y_{m,\mathcal F}^{\mathrm{cut}}
 :=Y_m^{\mathrm{cut}}\oplus\bigoplus_{n\in\mathcal F}Y^{(n)},
\]
with the inherited function norms. On each added mode use $P_{|n|}(D)^{-1}$ with its one-sided Green's function and the multiplier $\widetilde T_{|n|}$ from
Proposition~\ref{prop:outer}; on the original cutoff space use
$\mathcal T_m^{\mathrm{cut}}$. More precisely, the extended multiplier is
\[
 \mathcal T_{m,\mathcal F}^{\mathrm{cut}}F
 :=\mathcal T_m^{\mathrm{cut}}P_m^{\mathrm{cut}}F
   +\sum_{n\in\mathcal F}
       (\widetilde T_{|n|}(D)F_n)(s)e^{in\theta}.
\]
The corresponding extension of $\mathcal K_m^{\mathrm{cut}}$ is
\[
 \mathcal K_{m,\mathcal F}^{\mathrm{cut}}h
 :=\mathcal K_m^{\mathrm{cut}}P_{m,X}^{\mathrm{cut}}h
   +\sum_{n\in\mathcal F}(K_{|n|}h_n)(r)e^{in\theta}.
\]
These extra terms form finite sums of bounded maps. The inverse multiplier
uses $\widetilde S_{|n|}(D)$ on each added coefficient. The change of radial coordinates $s=\log r$ and the
angular maps retain their explicit formulas and map these enlarged spaces
onto their cylinder counterparts. The bounded coordinate maps therefore extend to this enlarged cutoff space. 
On each added mode the Green's function of $P_{|n|}(D)$ is given in
Subsection~\ref{sec:stream-modes} for $N<|b|$.

\subsection[The assembled similarity]{Conclusion}

\begin{proof}[Proof of Proposition~\ref{prop:similarity-transform}]
The three maps are
\[
 X_m\xrightarrow{\ \mathcal U_m\ }Y_m
 \xrightarrow{\ \mathcal T_m\ }Y_m
 \xrightarrow{\ E_m\ }Y_m.
\]
Lemmas~\ref{lem:U} and \ref{lem:bounded-changes}, together with
Proposition~\ref{prop:assembled-multiplier}, prove that each arrow is a bounded isomorphism.
Composing gives $\mathcal{S}_m = E_m \mathcal{T}_m \mathcal{U}_m$ is a bounded isomorphism.
Since $\mathcal U_m$ and $E_m$ are isometries,
\[
 \|\mathcal S_m\| = \|\mathcal T_m\|, \qquad 
 \|\mathcal S_m^{-1}\|
 =\|\mathcal T_m^{-1}\|.
\]
The right-hand sides are independent of $\beta$.
\end{proof}

\begin{proof}[Proof of Corollary~\ref{cor:similarity-transform-cut}]
Corollaries~\ref{cor:Ucut}, \ref{cor:assembled-multiplier-cut} and
\ref{cor:Ecut} give the separate chain
\[
 X_m^{\mathrm{cut}}\xrightarrow{\ \mathcal U_m^{\mathrm{cut}}\ }
 Y_m^{\mathrm{cut}}\xrightarrow{\ \mathcal T_m^{\mathrm{cut}}\ }
 Y_m^{\mathrm{cut}}\xrightarrow{\ E_m^{\mathrm{cut}}\ }Y_m^{\mathrm{cut}}.
\]
The same composition proves the assertions. Each restriction agrees with
its symmetric counterpart.
\end{proof} 

Combining the three unitary factors shows that the complete similarity
transformation preserves the norm at the distinguished Hilbert weight.
\par\nopagebreak[4]
\begin{corollary}\label{cor:S-hilbert}
 {Fix $0<\alpha<2$.} Let $q=2$, $\gamma=2+\alpha$, and choose
an integer $m\ge2$, or take $m=1$ with $0<\alpha\le2/3$. Then the map $\mathcal S_m \colon X_m \to Y_m$ is unitary. 
\end{corollary}
\begin{proof}
The factors in $\mathcal{S}_m = E_m \mathcal{T}_m \mathcal{U}_m$ are unitary by
Corollary~\ref{cor:U-hilbert}, Lemma~\ref{lem:T-hilbert}, and
Corollary~\ref{cor:E-hilbert}. Their composition is unitary.
\end{proof}

The cutoff factorization yields the same norm-preserving explicit
transformation without rotational symmetry.
\par\nopagebreak[4]
\begin{corollary}\label{cor:Scut-hilbert}
 {Fix $0<\alpha<2$.} Let $q=2$, $\gamma=2+\alpha$, and choose
an integer $m\ge2$, or take $m=1$ with $0<\alpha\le2/3$. Then the map $\mathcal S_m^{\mathrm{cut}} \colon X_m^{\mathrm{cut}}\to Y_m^{\mathrm{cut}}$ is unitary. 
\end{corollary}
\begin{proof}
Use the cutoff factorization $\mathcal{S}_m^{cut} = E_m^{cut} \mathcal{T}_m^{cut} \mathcal{U}_m^{cut}$ and
Corollaries~\ref{cor:Ucut-hilbert}, \ref{cor:Tcut-hilbert}, and
\ref{cor:Ecut-hilbert}.
\end{proof}


\section{The operator similar to \texorpdfstring{$L_{ss,m}$}{Lss,m}}
\label{sec:selfsimilar}

\subsection[The mode-wise transformed operators]{The {mode-wise} transformed operators}

Recall the operators $C_n$ from \eqref{eq:modal-definitions} and $G_n$ from \eqref{eq:scalar-models}, 
\begin{equation*}
	 \begin{aligned}
		C_ng&=\alpha^{-1}\partial_s g+cg-in\beta wH_N(D)g,
		&\Dom(C_n)&=\{g\in {L^q(\R)}:C_ng\in {L^q(\R)}\}, \\
		G_ng&=\alpha^{-1}iDg+cg-in\beta wg,
		&\Dom(G_n)&=\{g\in {L^q(\R)}:G_ng\in {L^q(\R)}\}.
	\end{aligned}
\end{equation*}
Furthermore, recall
$E_n$ given by
\begin{equation*}
	 E_n:{L^q(\R)}\to {L^q(\R)},\qquad
	(E_ng)(s)=e^{in\beta w(s)}g(s) .
\end{equation*}
We first establish the transformed operators for each similarity transform
on a single angular mode, and then assemble them on the symmetric and cutoff spaces.

{For $n\ne0$, identify $h(r,\theta)=u(r)e^{in\theta}\in X^{(n)}$
with its coefficient $h_n=u$ as in~\eqref{eq:single-mode-spaces}.}
\begin{equation}\label{eq:single-log-map}
 {(\mathcal Uh)_n(s)=(\mathcal Uu)(s)=e^{\kappa s}u(e^s)}.
\end{equation}
{With this identification $\mathcal U:X^{(n)}\to L^q(\R)$ is a bounded
isomorphism. The substitution $r=e^s$ gives
$\|\mathcal Uu\|_{L^q(\R)}=(2\pi)^{-1/q}\|h\|_X$.
We use the same identification for single-mode operators and their domains.}
For $N=|n|$ and $b\ne\pm N$, let $L_{ss}^{(n)}$ be the maximal
realization on $X^{(n)}$ of
\[
 L_{ss}^{(n)}(ue^{in\theta})
 =\left[u+\alpha^{-1}r\partial_ru
       -in\beta r^{-\alpha}(u+aK_Nu)\right]e^{in\theta}.
\]
Thus membership of $ue^{in\theta}$ in its domain means that the whole
expression in brackets belongs to ${L_\gamma^q(\R)}$. {Whenever {the stream function is defined} on the chosen space,
this is the restriction of its self-similar operator to $X^{(n)}$ for each
retained $n$, namely the multiples of $m$ on $X_m$, or all $|n|\ge m$ on
$X_m^{\mathrm{cut}}$.}

\begin{lemma}\label{lem:modal-log}
Let $0<\alpha<2$, $1<q<\infty$,  {$\gamma\in\R$}, $n\ne0$,
and $N=|n|$. If $b\ne\pm N$, then
\begin{equation}\label{eq:modal-log-domain}
 {\mathcal U}L_{ss}^{(n)}{\mathcal U^{-1}}=C_n,
 \qquad
 {\mathcal U}\Dom(L_{ss}^{(n)})=\Dom(C_n).
\end{equation}
\end{lemma}
\begin{proof}
For ${u(e^\cdot)\in L_\gamma^q(\R)}$, consider $g(s)=e^{\kappa s}u(e^s)$. The change of
variables $r=e^s$ and the stream-function imply
\begin{equation*}
 \begin{aligned}
 e^{\kappa s}(r\partial_ru)(e^s)&=(iD-\kappa)g(s),\\
 e^{\kappa s}e^{-\alpha s}u(e^s)&=w(s)g(s),\\
 e^{\kappa s}(K_Nu)(e^s)&=\bigl(P_N(D)^{-1}g\bigr)(s).
 \end{aligned}
\end{equation*}
For the last identity, write $K_Nu=r^{-2}f_n$ and
$f_n(e^s)=e^{bs}\psi_n(s)$ as in \eqref{eq:stream}. Then
$P_N(D)\psi_n=g$ and $b=2-\kappa$, so
$e^{\kappa s}(K_Nu)(e^s)=\psi_n(s)=P_N(D)^{-1}g(s)$.
Consequently,
\begin{equation*}
 \begin{aligned}
 {\bigl(\mathcal U L_{ss}^{(n)}(ue^{in\theta})\bigr)_n}
 &=g+\alpha^{-1}(iD-\kappa)g
       -in\beta w\bigl(I+aP_N(D)^{-1}\bigr)g\\
 &=\alpha^{-1}iDg+cg-in\beta wH_N(D)g=C_ng.
 \end{aligned}
\end{equation*}
From here it is straight-forward that the maximal-domains definitions coincide. 
\end{proof}

The multiplier $T_0=T_N(D)$ is the one used in
Lemma~\ref{lem:compatibility}.
\begin{proposition}\label{prop:modal}
Let $0<\alpha<2$, $1<q<\infty$, $n\ne0$, $N=|n|$, and $|b|<\mu_N$. Then
\begin{equation}\label{eq:modaldomain}
 T_0C_nT_0^{-1}=G_n,
 \qquad
 \Dom(G_n)=T_0\Dom(C_n)=E_n^{-1}W^{1,q}(\R).
\end{equation}
\end{proposition}
\begin{proof}
We first identify the domain of $G_n$. The product rule for distributions gives
\begin{equation*}
 (\alpha^{-1}iD+c)(E_nV)=E_nG_nV.
\end{equation*}
Since $|e^{in\beta w(s)}|=1$, multiplication by $E_n$ and by $E_n^{-1}$ preserves the ${L^q(\R)}$ norm. The identity above then gives $\Dom(G_n)=E_n^{-1}W^{1,q}$.

{We next record the algebra behind the similarity transform.} The recurrence
\eqref{eq:recurrence} is equivalent to
{$T_N(z+i\alpha)H_N(z)=T_N(z)$}. Together with the weighted multiplier
identity \eqref{eq:weightedidentity} and its extension in
Lemma~\ref{lem:compatibility}, this implies, for {$U,V\in {L^q(\R)}$}, that
\begin{equation}\label{eq:keymax}
 \begin{aligned}
 T\bigl(wH_N(D)U\bigr)&=wT_{{+}}H_N(D)U=wT_0U,\\
 T^{-1}(wV)&=wT_{{+}}^{-1}V=wH_N(D)T_0^{-1}V.
 \end{aligned}
\end{equation}
{These equalities are initially identities in $\mathcal E_q$; they do not
presuppose that either side belongs to ${L^q(\R)}$.} Since Fourier multipliers
commute with $D$, it follows that
\begin{equation*}
 TC_nU= T_N(D) (\alpha^{-1} i D U + c U - i n\beta w H(D)U)
 =
 \alpha^{-1}iD(T_0U)+cT_0U-in\beta wT_0U=G_nT_0U.
\end{equation*}
We now use this identity to prove the domain correspondence.

 {Let $U\in\Dom(C_n)$.} Its defining equation implies
\begin{equation*}
 in\beta wH_N(D)U=\alpha^{-1}iDU+cU-C_nU\in W^{-1,q}.
\end{equation*}
Thus $wH_N(D)U$ belongs to $W^{-1,q}\cap {{L_w^q(\R)}}$. By Lemma~\ref{lem:compatibility}, we may apply \eqref{eq:keymax} in this intersection and obtain $G_nT_0U=T_0C_nU\in {L^q(\R)}$. Conversely, if $V\in\Dom(G_n)$, its defining equation gives $wV\in W^{-1,q}\cap {{L_w^q(\R)}}$. Applying the identity for $T^{-1}$ gives $C_nT_0^{-1}V=T_0^{-1}G_nV\in {L^q(\R)}$.  {Thus}
\begin{equation*}
 \Dom(T_0C_nT_0^{-1})=T_0\Dom(C_n)=\Dom(G_n).
\end{equation*}
For $V\in\Dom(G_n)$, put $U=T_0^{-1}V$. The distributional identity then yields
\begin{equation*}
 T_0C_nT_0^{-1}V=G_nV
\end{equation*}
in ${L^q(\R)}$. This proves the claimed operator equality on the domain identified above.
\end{proof}

In this proof we have only required the whole expression $C_nU$ to belong to ${L^q(\R)}$. We have not required its derivative and singular term to belong to ${L^q(\R)}$ separately, since they may cancel.

\begin{lemma}[The self-similar endpoint domain $b=-\mu_N$]\label{lem:endpoint-domains}
Let $0<\alpha<2$, $1<q<\infty$, $n\ne0$, and $N=|n|$.
If $\mu_N>0$ and $b=-\mu_N$, the conclusions of
Proposition~\ref{prop:modal} remain valid, with $T_0=T_N(D)$
defined by the same symbol \eqref{eq:S} on the {real} axis.
\end{lemma}
\begin{proof}
Use $S_0$, $S_{{+}}$, and the bounded injective extension $\widetilde S$
from Lemma~\ref{lem:endpoint}, and set $T_0=S_0^{-1}$. For every $V\in {L^q(\R)}$, all terms in the next
calculation belong to $\mathcal E_q$: the derivative belongs to
$W^{-1,q}$, while the terms multiplied by $w$ belong to ${L_w^q(\R)}$.
The recurrence $H_N(D)S_0=S_{{+}}$ and the derivative extension imply
\begin{equation*}
 \begin{aligned}
 C_nS_0V
 &=S_0(\alpha^{-1}iD+c)V-in\beta wH_N(D)S_0V\\
 &=\widetilde S(\alpha^{-1}iD+c)V-in\beta wS_{{+}}V
 =\widetilde S G_nV.
 \end{aligned}
\end{equation*}
This is an identity of distributions, without any prior assumption that
$G_nV$ or $C_nS_0V$ belongs to ${L^q(\R)}$.
If $V\in\Dom(G_n)$, then $G_nV\in {L^q(\R)}$ and
$\widetilde S G_nV=S_0G_nV\in {L^q(\R)}$. Hence
$S_0V\in\Dom(C_n)$ and $C_nS_0V=S_0G_nV$.

For the reverse inclusion take $U\in\Dom(C_n)$ and consider $V=T_0U$.
Then $V\in {L^q(\R)}$ and $S_0V=U$. Consider the defect
\begin{equation*}
 R:=G_nV-T_0C_nU.
\end{equation*}
Here $DV\in W^{-1,q}$, $wV\in{L_w^q(\R)}$, and
$V,T_0C_nU\in {L^q(\R)}\subset W^{-1,q}$, so $R\in\mathcal E_q$.
Since $\widetilde S$ agrees with $S_0$ on ${L^q(\R)}$, the preceding
identity yields
\[
 \widetilde S R=C_nS_0V-S_0T_0C_nU=C_nU-C_nU=0.
\]
Its injectivity on $\mathcal E_q$ therefore gives $R=0$.
Thus $G_nV=T_0C_nU\in {L^q(\R)}$.

Finally, the distributional product rule gives
\begin{equation*}
 (\alpha^{-1}iD+c)(E_nV)=E_nG_nV.
\end{equation*}
Since $E_n$ and its inverse are isometries, this identity is equivalent
to $\Dom(G_n)=E_n^{-1}W^{1,q}(\R)$ and completes all assertions of
Proposition~\ref{prop:modal} at the endpoint. 
\end{proof}

\begin{lemma}[The self-similar domain for $|b|>N$]\label{lem:outer-ss-domains}
Under the hypotheses of Proposition~\ref{prop:modal}, with $|b|>N$
in place of $|b|<\mu_N$, its domain and intertwining identities
\eqref{eq:modaldomain} hold with $T_0=\widetilde T_N(D)$ from~\eqref{eq:outerS}.
\end{lemma}
\begin{proof}
Corollary~\ref{cor:outer-bound} gives the strip bounds for
$\widetilde T_N$ and $\widetilde S_N$. Their inverse extensions in
Corollary~\ref{cor:out-inverse} and the recurrence~\eqref{eq:recurrence}
give both identities in~\eqref{eq:keymax} on the sum space. Applying them to the two maximal expressions as in
the proof of Proposition~\ref{prop:modal} gives
$T_0\Dom(C_n)=\Dom(G_n)$ and $T_0C_nT_0^{-1}=G_n$.
The product rule for $E_n$ yields the stated domain of $G_n$.
\end{proof}

Finally, multiplication by $E_n$ removes the remaining angular transport
term. For the radial mode set $G_0=C_0=\alpha^{-1}iD+c$ on
$W^{1,q}(\R)$ and $E_0=I$.

\begin{lemma}[The angular change on a single mode]\label{lem:modal-shear}
Let $\alpha>0$, $1<q<\infty$,  {$c\in\R$}, and $n\in\Z$.
Define
\[
 A_n=\alpha^{-1}iD+c,\qquad \Dom(A_n)=W^{1,q}(\R).
\]
Then
\begin{equation}\label{eq:modal-shear-domain}
 E_nG_nE_n^{-1}=A_n,\qquad
 E_n\Dom(G_n)=\Dom(A_n).
\end{equation}
\end{lemma}
\begin{proof}
Since $w'=-\alpha w$, the distributional product rule yields
\[
 \begin{aligned}
 (\alpha^{-1}iD+c)(E_nV)
 =e^{in\beta w}\bigl(\alpha^{-1}iDV+cV-in\beta wV\bigr)=E_nG_nV
 \end{aligned}
\]
for every
$V\in {L^q(\R)}$.
Both multiplying factors $e^{in\beta w}$ and $e^{-in\beta w}$ are
smooth locally and have modulus one. Thus $G_nV\in {L^q(\R)}$ if and only if
{$(\alpha^{-1}iD+c)(E_nV)\in {L^q(\R)}$}, which is equivalent to $E_nV\in W^{1,q}(\R)$ using $E_nV\in {L^q(\R)}$. 
\end{proof}

Combining Lemma~\ref{lem:modal-log}, Proposition~\ref{prop:modal},
{and Lemmas~\ref{lem:endpoint-domains}, \ref{lem:outer-ss-domains}
and~\ref{lem:modal-shear}, we obtain, for $-\mu_N\le b<\mu_N$ or
$|b|>N$ (with $T_N=\widetilde T_N$ in the latter case),}
$\mathcal S^{(n)}:=E_nT_N(D){\mathcal U}$ and
\begin{equation*} 
 \mathcal S^{(n)}L_{ss}^{(n)}(\mathcal S^{(n)})^{-1}=A_n,\qquad
 \mathcal S^{(n)}\Dom(L_{ss}^{(n)})=W^{1,q}(\R).
 \end{equation*}
We next combine
these scalar identities in the inherited cylinder norm.

\subsection{The full transformed operators}

Assume the weight condition in~\eqref{eq:orders-sym},
that is, $-\mu_K\le b<\mu_K$ or $m\nmid K$. Define on $Y_m$
\[
 \mathcal H_m:=I_{Y_m}+a\mathcal U_m\mathcal K_m\mathcal U_m^{-1}.
\]
This operator collects the nonlocal stream-function contribution we want to remove by the multiplier $\mathcal T_m$.

\begin{lemma}[The assembled nonlocal factor]\label{lem:assembled-H}
The map $\mathcal H_m$ is bounded on $Y_m$, with
$\|\mathcal H_m\|\le1+a\|\mathcal K_m\|$. For every $F\in Y_m$,
\[
 (\mathcal H_mF)_n=H_{|n|}(D)F_n\quad(n\in m\Z\setminus\{0\}),
 \qquad (\mathcal H_mF)_0=F_0.
\]
It preserves each angular mode and commutes with the angular projections
and the Fej\'er operators.
\end{lemma}
\begin{proof}
The bound follows from boundedness of $\mathcal K_m$ and the fact that
$\mathcal U_m$ is an isometry. On a finite angular sum, the definition of
$\mathcal K_m$ gives the multiplier $P_{|n|}(D)^{-1}$ on the $n$th
coefficient; hence $I+a\mathcal U_m\mathcal K_m\mathcal U_m^{-1}$ acts there
as $I+aP_{|n|}(D)^{-1}=H_{|n|}(D)$. The zero coefficient of
$\mathcal K_m$ vanishes. Boundedness and density of finite angular sums
extend these formulas to every $F\in Y_m$. Taking coefficients now proves
the commutation assertions.
\end{proof}

Define
\begin{equation}\label{eq:maxfull}
 \begin{aligned}
 \mathscr C_mF&=\alpha^{-1}iDF+cF-\beta w\partial_\theta\mathcal H_mF,
 &\Dom(\mathscr C_m)&=\{F\in Y_m:\mathscr C_mF\in Y_m\},\\
 \mathscr G_mF&=\alpha^{-1}iDF+cF-\beta w\partial_\theta F,
 &\Dom(\mathscr G_m)&=\{F\in Y_m:\mathscr G_mF\in Y_m\}.
 \end{aligned}
\end{equation}
These expressions are distributions on $\R\times\T$. Further, we define 
\begin{equation}\label{eq:translation-model}
 \mathscr A_mF=\alpha^{-1}iDF+cF,\qquad
 \Dom(\mathscr A_m)=\{F\in Y_m:DF\in Y_m\}
 =W^{1,q}(\R;L^q(\T))\cap Y_m,
\end{equation}
where
$W^{1,q}(\R;L^q(\T)):=\{F\in Y:\partial_sF\in Y\}$.
The scalar coefficients of these expressions are $C_nF_n$, $G_nF_n$,
and $A_nF_n$, respectively, with $C_0=G_0=A_0$.

\begin{proposition}\label{prop:translation-domains}
Fix $0<\alpha<2$, $1<q<\infty$,  {$\gamma\in\R$}, and $m\ge1$
satisfying the condition in~\eqref{eq:orders-sym}. Then
\begin{equation}\label{eq:main-conjugacy}
 \mathcal S_m L_{ss,m}\mathcal S_m^{-1}=\mathscr A_m,
 \qquad
 \mathcal S_m\Dom(L_{ss,m})=\Dom(\mathscr A_m).
\end{equation}
More precisely, the intermediate operator identities are
\begin{equation}\label{eq:translationfull}
 \mathcal U_mL_{ss,m}\mathcal U_m^{-1}=\mathscr C_m,
 \qquad
 \mathcal T_m\mathscr C_m\mathcal T_m^{-1}=\mathscr G_m,
 \qquad E_m\mathscr G_mE_m^{-1}=\mathscr A_m,
\end{equation}
and every identity includes equality of the corresponding maximal domains.
\end{proposition}
\begin{proof}
For every $h\in X_m$, the calculation in Lemma~\ref{lem:modal-log},
the radial identity $C_0=A_0$, and Lemma~\ref{lem:assembled-H} imply
\[
 \mathcal U_m\mathscr L_{ss}h=\mathscr C_m\mathcal U_mh
\]
distributionally on the cylinder $\T \times \R$. Indeed, the two sides have the same
angular coefficients. The isometry $\mathcal U_m$ therefore identifies
the maximal domains in both directions and proves the first identity in
\eqref{eq:translationfull}. In particular, $\mathscr C_m$ is closed.
The operators $\mathscr G_m$ and $\mathscr A_m$ are also closed: their
expressions are continuous from $Y_m$ to local distributions, so the
distributional-limit argument of Lemma~\ref{lem:well-defined-sym} applies.

Define $N=|n|$ for a retained nonzero frequency. If $N<K$ then
$N<|b|$, while $N>K$ yields $\mu_N\ge\mu_{K+1}>K\ge|b|$.
The mode $N=K$ is retained precisely if $m\mid K$, in which case the
weight condition yields $-\mu_K\le b<\mu_K$.
Proposition~\ref{prop:modal} and Lemmas~\ref{lem:endpoint-domains}
and~\ref{lem:outer-ss-domains} therefore establish the similarity transform from $C_n$ to $G_n$,
including their domains, for every retained $n\ne0$.
On the radial mode the multiplier is the identity. Take
$F\in\Dom(\mathscr C_m)$ and the Fej\'er operators $F_j^Y$ from
\eqref{eq:Fejer}. Angular projections commute with the expressions, so
each coefficient $F_n$ belongs to $\Dom(C_n)$ and the scalar identities
imply
\[
 \mathscr G_m\mathcal T_mF_j^YF
 =\mathcal T_mF_j^Y\mathscr C_mF.
\]
Both sides are finite angular sums. As $j\to\infty$,
$\mathcal T_mF_j^YF\to\mathcal T_mF$ and the right-hand side converges
to $\mathcal T_m\mathscr C_mF$ in $Y_m$.
Closedness of $\mathscr G_m$ gives one domain inclusion and the
operator identity. Starting with $V\in\Dom(\mathscr G_m)$,
the inverse scalar identities leads to
\[
 \mathscr C_m\mathcal T_m^{-1}F_j^YV
 =\mathcal T_m^{-1}F_j^Y\mathscr G_mV.
\]
Closedness of $\mathscr C_m$ gives the reverse inclusion. Only the whole
expressions are required to belong to $Y_m$; their drift and singular
terms may cancel.

Finally, Lemma~\ref{lem:bounded-changes} gives
$(E_mF)_n=E_nF_n$. Hence Lemma~\ref{lem:modal-shear} yields, for
$F\in\Dom(\mathscr G_m)$,
\[
 \mathscr A_mE_mF_j^YF=E_mF_j^Y\mathscr G_mF.
\]
Fej\'er convergence, boundedness of $E_m$, and closedness of
$\mathscr A_m$ give $E_mF\in\Dom(\mathscr A_m)$ and
$\mathscr A_mE_mF=E_m\mathscr G_mF$.
Applying the inverse scalar identities to
$V\in\Dom(\mathscr A_m)$ and using closedness of $\mathscr G_m$
we obtain the reverse domain inclusion. This proves the third identity in
\eqref{eq:translationfull}. By composing the three similarities, using
$\mathcal S_m=E_m\mathcal T_m\mathcal U_m$, we conclude
\eqref{eq:main-conjugacy}.
\end{proof}

For the cutoff space, define separately
\begin{equation}\label{eq:cut-model-definitions}
 \begin{aligned}
 \mathcal H_m^{\mathrm{cut}}
 &=I_{Y_m^{\mathrm{cut}}}
   +a\mathcal U_m^{\mathrm{cut}}\mathcal K_m^{\mathrm{cut}}
      (\mathcal U_m^{\mathrm{cut}})^{-1},\\
 \mathscr C_m^{\mathrm{cut}}F
 &=\alpha^{-1}iDF+cF-\beta w\partial_\theta\mathcal H_m^{\mathrm{cut}}F,
 &\Dom(\mathscr C_m^{\mathrm{cut}})
 &=\{F\in Y_m^{\mathrm{cut}}:\mathscr C_m^{\mathrm{cut}}F\in Y_m^{\mathrm{cut}}\},\\
 \mathscr G_m^{\mathrm{cut}}F
 &=\alpha^{-1}iDF+cF-\beta w\partial_\theta F,
 &\Dom(\mathscr G_m^{\mathrm{cut}})
 &=\{F\in Y_m^{\mathrm{cut}}:\mathscr G_m^{\mathrm{cut}}F\in Y_m^{\mathrm{cut}}\},\\
 \mathscr A_m^{\mathrm{cut}}F&=\alpha^{-1}iDF+cF,
 &\Dom(\mathscr A_m^{\mathrm{cut}})
 &=\{F\in Y_m^{\mathrm{cut}}:DF\in Y_m^{\mathrm{cut}}\}.
 \end{aligned}
\end{equation}

The same reduction is needed on the larger space that removes low frequencies without imposing rotational symmetry.
\par\nopagebreak[4]
\begin{corollary}\label{cor:translation-domains-cut}
Fix $0<\alpha<2$, $1<q<\infty$,  {$\gamma\in\R$}, and an
order satisfying the condition in~\eqref{eq:orders-cut},
that is, $-\mu_K\le b<\mu_K$ or $m>K$. Then
\[
 \mathcal S_m^{\mathrm{cut}}L_{ss,m}^{\mathrm{cut}}
      (\mathcal S_m^{\mathrm{cut}})^{-1}=\mathscr A_m^{\mathrm{cut}},
\]
and
\[
 \mathcal S_m^{\mathrm{cut}}\Dom(L_{ss,m}^{\mathrm{cut}})
 =\Dom(\mathscr A_m^{\mathrm{cut}})
 =W^{1,q}(\R;L^q(\T))\cap Y_m^{\mathrm{cut}}.
\]
The intermediate conjugacies are
\[
 \begin{aligned}
 \mathcal U_m^{\mathrm{cut}}L_{ss,m}^{\mathrm{cut}}
       (\mathcal U_m^{\mathrm{cut}})^{-1}&=\mathscr C_m^{\mathrm{cut}},\\
 \mathcal T_m^{\mathrm{cut}}\mathscr C_m^{\mathrm{cut}}
       (\mathcal T_m^{\mathrm{cut}})^{-1}&=\mathscr G_m^{\mathrm{cut}},\\
 E_m^{\mathrm{cut}}\mathscr G_m^{\mathrm{cut}}
       (E_m^{\mathrm{cut}})^{-1}&=\mathscr A_m^{\mathrm{cut}}.
 \end{aligned}
\]
\end{corollary}
\begin{proof}
The cutoff retains $N=K$ precisely when $m\le K$. The frequency
comparison in the preceding proof therefore gives either $-\mu_N\le b<\mu_N$
or $|b|>N$ for every retained $N\ge m$. Lemma~\ref{lem:modal-log},
Proposition~\ref{prop:modal}, and Lemmas~\ref{lem:endpoint-domains},
\ref{lem:outer-ss-domains} and~\ref{lem:modal-shear} give the scalar
identities in both cases. On the radial mode the
logarithmic change gives $C_0=G_0=A_0$, while the other factors are the
identity. The operators in \eqref{eq:cut-model-definitions} are closed
by the same distributional-limit argument as above.
Corollary~\ref{cor:angular-cut} supplies Fej\'er convergence on
$Y_m^{\mathrm{cut}}$. Together with the bounded maps
$\mathcal U_m^{\mathrm{cut}}$, $\mathcal T_m^{\mathrm{cut}}$, and
$E_m^{\mathrm{cut}}$, this allows each step of the preceding proof to
be carried out on the cutoff space.
Composing these identities proves the assertions.
\end{proof}

\subsection{Properties of the transformed operator}\label{sec:other-weights}

We consider the first derivative 
\begin{equation*}
    iD \colon \mathrm{W}^{1,q}(\R) \subset {L^q(\R)} \to {L^q(\R)}  \colon f \mapsto \partial_s f 
\end{equation*}
and note that it generates the strongly continuous translation group 
\begin{equation*}
    T_{iD}(\tau) f (s) = f(\tau + s) . 
\end{equation*}
By \cite[Proposition on p.22]{Nag:86} the closure of {$iD \otimes I$} generates a strongly continuous group on the space $Y = \mathrm{L}^q(\R \times \T) = {L^q(\R)} \hat{\otimes}_q \mathrm{L}^q(\T)$, where the tensor product carries the spatial $L^q$ norm described in Corollary~\ref{cor:tensor-operators-Lq}. It is the tensor product (semi-)group associated to the translation group and trivial semigroup $I$ on $\mathrm{L}^q(\T)$ with generator $0$, i.e.
{\begin{equation*}
    T(\tau) = T_{iD}(\tau) \otimes I . 
\end{equation*}}
By abusing notation we denote the closure again by {$iD$}. Rescaling of the semigroup, see \cite[Section II.2.2]{EN:00} yields that
\begin{equation*}
    W(\tau) = e^{c \tau} T(\alpha^{-1} \tau) 
\end{equation*}
is a strongly continuous group on $Y$, generated by
{$\mathscr A:=\alpha^{-1}iD+c$} on
$\Dom(\mathscr A)=\Dom(D)=W^{1,q}(\R;L^q(\T))$.
Finally, we note that $Y_m$ and $Y_m^{\mathrm{cut}}$ are closed subspaces of $Y$ and invariant under $W(\tau)$, since the semigroup only acts on the $s$-variable as a (rescaled) shift semigroup. Now, \cite[Section II.2.3]{EN:00} implies that the subspace semigroups
\begin{equation*}
    W_m(\tau) := W(\tau)|_{Y_m} \qquad \text{ and }
    \qquad W_m^{\mathrm{cut}}(\tau) := W(\tau)|_{Y_m^{\mathrm{cut}}}
\end{equation*}
are strongly continuous groups on $Y_m$ and $Y_m^{\mathrm{cut}}$, respectively. Their generators are precisely $\mathscr A_m$ and $\mathscr A_m^{\mathrm{cut}}$, respectively.

\begin{proposition}\label{prop:translation-properties}
Fix $\alpha>0$, $1<q<\infty$, $c\in\R$ and $m\ge1$.
The operator $\mathscr A_m$ in \eqref{eq:translation-model} generates a
strongly continuous group $(W_m(\tau))_{\tau \in \R}$ on $Y_m$. It is given by $W_m(\tau) = W(\tau)|_{Y_m}$ with
\begin{equation}\label{eq:Wgroup}
 W(\tau):Y\to Y,\qquad
 (W(\tau) F)(s,\theta)=e^{c\tau}F(s+\tau/\alpha,\theta)
 \quad(\tau\in\R).
\end{equation}
Its norm, spectra and bounds are
\[
 \begin{gathered}
 \|W_m(\tau)\|_{\mathcal L(Y_m)}=e^{c\tau}\quad(\tau\in\R),\\
 \sigma(\mathscr A_m)=c+i\R,\qquad
 \sigma_p(\mathscr A_m)=\varnothing,\qquad
 \omega_0(\mathscr A_m)=s(\mathscr A_m)=c.
 \end{gathered}
\]
\end{proposition}
\begin{proof}
We already know from the discussion at the beginning of this subsection that $\mathscr A_m$ is the generator of a strongly continuous group on $Y_m$, which is given by \eqref{eq:Wgroup}. Moreover, we have
\begin{equation}
	\| W_m(\tau) \|_{\mathcal{L}(Y_m)}
	\leq \| W(\tau) \|_{\mathcal{L}(Y)}
	= e^{c \tau} \cdot \| T(\alpha^{-1} \tau) \|_{\mathcal{L}(Y)}
	= e^{c \tau} \cdot \| T_{iD}(\alpha^{-1} \tau) \|_{\mathcal{L}({L^q(\R)})} \cdot 
	\| I \|_{\mathcal{L}(\mathrm{L}^q(\T))}
	= e^{c \tau} . \label{eq:W_m}
\end{equation}
This implies $s(\mathscr A_m) \leq \omega_0(\mathscr A_m) \leq c$. 
Since translation in $s$ preserves the product measure and the angular symmetry, equality holds in \eqref{eq:W_m}.

The angular projection onto $Y_m$ commutes with the translation group
and its resolvents, so the ambient resolvent restricts to the
resolvent on $Y_m$. Thus the spectral inclusions below hold for this
restriction. Using Lemma~\ref{lem:tensor-operators}, we obtain
{\begin{equation*}
	\sigma(\mathscr A_m)
	\subseteq \sigma(\mathscr A)
	= \{ \alpha^{-1} \lambda + c \colon \lambda \in \sigma(iD) \}
	= c + i \R 
\end{equation*}}
and for the point spectrum
\begin{equation*}
	\sigma_p(\mathscr A_m)
	\subseteq \sigma_p(\mathscr A)
	= \{ \alpha^{-1} \lambda + c \colon \lambda \in \sigma_p(iD) \}
	= \emptyset . 
\end{equation*}
To show that every $c+i\eta$ lies in the spectrum, choose
$\chi\in C_c^\infty(\R)$ with $\|\chi\|_q=1$ and set
\[
F_R(s,\theta)=(2\pi)^{-1/q}R^{-1/q}\chi(s/R)e^{i\alpha\eta s}.
\]
These radial functions lie in $\Dom(\mathscr A_m)$ and satisfy
\[
\|F_R\|_Y=1,\qquad
\|(\mathscr A_m-c-i\eta)F_R\|_Y
=\frac{\|\chi'\|_q}{\alpha R}\longrightarrow0.
\]    
We conclude $\sigma(\mathscr A_m) = c + i \R$ and hence $c = s(\mathscr A_m) \leq \omega_0(\mathscr A_m) \leq c$.
\end{proof}

Removing finitely many angular frequencies leaves the translation model and its spectral line unchanged.
\par\nopagebreak[4]
\begin{corollary}\label{cor:translation-properties-cut}
Fix the same parameters. The operator $\mathscr A_m^{\mathrm{cut}}$
generates $W_\tau^{\mathrm{cut}}:=W(\tau)|_{Y_m^{\mathrm{cut}}}$, where the
formula \eqref{eq:Wgroup} is used on $Y_m^{\mathrm{cut}}$. It satisfies
 \begin{equation*}
 \|W_\tau^{\mathrm{cut}}\|_{\mathcal L(Y_m^{\mathrm{cut}})}=e^{c\tau},\qquad
 \sigma(\mathscr A_m^{\mathrm{cut}})=c+i\R,\qquad
 \sigma_p(\mathscr A_m^{\mathrm{cut}})=\varnothing,\qquad
 \omega_0(\mathscr A_m^{\mathrm{cut}})=s(\mathscr A_m^{\mathrm{cut}})=c.
 \end{equation*}
\end{corollary}
\begin{proof}
The proof is analogous to the one of Proposition~\ref{prop:translation-properties}.
\end{proof}

We now classify the spectrum of a single nonzero angular mode,
including the weights for which the maximal realization does not generate
a semigroup. Throughout we choose the stream function by~\eqref{eq:physical-stream-choice}.

\begin{theorem}[The self-similar operator on a nonzero mode]\label{thm:classification}
Fix $0<\alpha<2$, $1<q<\infty$,  {$\gamma\in\R$} and
$n\in\Z\setminus\{0\}$. Put $N=|n|$.
\begin{enumerate}[label=\textup{(\roman*)}]
\item If $-\mu_N\le b<\mu_N$ or $|b|>N$, the operator $L_{ss}^{(n)}$
generates a strongly continuous group. Its spectrum is $c+i\R$, its
point spectrum is empty, and its growth bound is $c$. For $\tau\in\R$,
$\|e^{\tau L_{ss}^{(n)}}\|\le M e^{c\tau}$ with $M$ depending only on
$\alpha,q,\gamma,N$.
\item If
\begin{equation}\label{eq:badbands}
 -N<b<-\mu_N\qquad\text{or}\qquad\mu_N\le b<N ,
\end{equation}
then $\sigma(L_{ss}^{(n)})=\C$ and $L_{ss}^{(n)}$ does not generate a
strongly continuous semigroup. In the first interval every
$\lambda\notin c+i\R$ is an eigenvalue. In the second interval the point
spectrum is empty, including at $N=\alpha=1$, $b=0$.
\item\label{case:ss-no-stream} If $|b|=N$, there are data in $X^{(n)}$ with no
stream function satisfying the integrability condition in~\eqref{eq:physical-stream-choice}.
\end{enumerate}
\end{theorem}
For cases \textup{(i)} and \textup{(ii)}, we work in the logarithmic variable $s$ and write $\mu=\mu_N$,
$H=H_N(D)$ and $w(s)=e^{-\alpha s}$. For $F=S_N$ or $T_N$, write
$F_0=F(D)$ and $F_+=F(D+i\alpha)$ whenever the corresponding
multiplier is bounded. In the interiors of the intervals in~\eqref{eq:badbands},
we distinguish the two domains by testing $wHU$ and $wT_0U$ for membership
in $L^q(\R)$.

\begin{lemma}[Weighted domains in the open intervals]\label{lem:classification-weighted-domains}
In each open interval there exists $U\in W^{1,q}(\R)$ such that
\[
\begin{array}{lll}
 -N<b<-\mu & wHU\in L^q(\R),    & wT_0U\notin L^q(\R),\\[2pt]
 \mu<b<N   & wHU\notin L^q(\R), & wT_0U\in L^q(\R).
\end{array}
\]
\end{lemma}
\begin{proof}
Take $F=S_N$ in the first interval and $F=T_N$ in the second.
Recall the contour identity for $f\in C_c^\infty(\R)$,
\begin{equation}\label{eq:mode-contour-shift}
 e^{-\sigma s}F(D)f
 =F(D-i\sigma)\bigl(e^{-\sigma\cdot}f\bigr)(s).
\end{equation}
It follows by shifting Fourier inversion when $F$ is analytic on a
neighborhood of the closed strip between $\Ima z=0$ and $\Ima z=-\sigma$,
has at most polynomial growth there, and is a bounded multiplier on each line. At $\sigma=-\alpha$, Corollary~\ref{cor:gap-strip}
and Lemma~\ref{lem:glue} give the extension $\mathcal F_E$ on
$\mathcal E_q$ with $\mathcal F_E(wX)=wF_+X$ for $X\in L^q(\R)$.

By Corollary~\ref{cor:gap-kernel}, $k(s)=e^{-\eta s}$ lies in the
kernel of $\mathcal F_E$ for some $0<\eta<\alpha$.
Choose a smooth cutoff $\chi$ equal to one on $(-\infty,-1]$ and zero
on $[0,\infty)$. Decompose $k=wX+Y$ by taking
\[
 X(s)=\chi(s)e^{(\alpha-\eta)s},\qquad
 Y(s)=(1-\chi(s))e^{-\eta s}.
\]
Then $X\in W^{1,q}(\R)$ and $Y\in L^q(\R)$. On the left half-line
$wX$ agrees with $k$ for $s\le-1$, so $wX\notin L^q(\R)$.
Yet $\mathcal F_Ek=0$ gives $wF_+X=-F_0Y\in L^q(\R)$.

Lemma~\ref{lem:gapops} and~\eqref{eq:recurrence} give
$T_0S_0=S_+T_+=I$ and $HS_0=S_+$. In the first interval choose
$U=S_0X$, so $HU=S_+X$ and $T_0U=X$. In the second choose
$U=S_0T_+X$, so $HU=X$ and $T_0U=T_+X$. In each case $U\in W^{1,q}$
because the bounded multipliers commute with differentiation.
\end{proof}

\begin{lemma}[Comparison with the transport operator]\label{lem:classification-domain-inclusions}
In the open intervals let $A=S_0G_nT_0$ with $\Dom(A)=T_0^{-1}\Dom(G_n)$.
Then
\[
 A\subsetneq C_n\quad(-N<b<-\mu),\qquad
 C_n\subsetneq A\quad(\mu<b<N).
\]
\end{lemma}
\begin{proof}
In the lower interval, the extension $\mathcal S_E$ of $S_0$ from
Lemma~\ref{lem:glue} satisfies $\mathcal S_E(wV)=wS_+V=wHS_0V$.
It also satisfies $\mathcal S_E(\partial_sV)=\partial_sS_0V$.
Thus for $V\in\Dom(G_n)$ we have
$C_nS_0V=\mathcal S_EG_nV=S_0G_nV\in L^q(\R)$, which gives $A\subset C_n$.
In the upper interval we use the extension $\mathcal T_E$ of $T_0$.
Here $\mathcal T_E(wHU)=wT_+HU=wT_0U$ by~\eqref{eq:recurrence}.
For $U\in\Dom(C_n)$ this gives $G_nT_0U=T_0C_nU\in L^q(\R)$,
and hence $C_n\subset A$.

For $U\in W^{1,q}(\R)$ both $U$ and $T_0U$ have derivatives in $L^q(\R)$.
Since $n\beta\ne0$, the maximal domains in~\eqref{eq:modal-definitions}
and~\eqref{eq:scalar-models} therefore give
\[
 U\in\Dom(C_n)\iff wHU\in L^q(\R),\qquad \text{and}\qquad 
 U\in\Dom(A)\iff wT_0U\in L^q(\R).
\]
Lemma~\ref{lem:classification-weighted-domains} now makes each inclusion strict.
\end{proof}

\begin{lemma}[Resolvents of proper extensions and restrictions]\label{lem:classification-proper-domains}
Let $A$ and $B$ be operators on a Banach space and let $\lambda\in\rho(A)$.
If $A\subsetneq B$, then $\lambda$ is an eigenvalue of $B$.
If $B\subsetneq A$, then $B-\lambda$ is injective and its range is proper.
\end{lemma}
\begin{proof}
If $A\subsetneq B$, choose $u\in\Dom(B)\setminus\Dom(A)$ and put
$z=(A-\lambda)^{-1}(B-\lambda)u$. Then $u-z\ne0$ and
$(B-\lambda)(u-z)=(B-\lambda)u - (A-\lambda)z = 0$. If $B\subsetneq A$, take instead
$u\in\Dom(A)\setminus\Dom(B)$. Injectivity of $A-\lambda$ gives
both injectivity of $B-\lambda$ and the fact that $(A-\lambda)u$
has no preimage in $\Dom(B)$.
\end{proof}

\begin{lemma}[The multiplier at $b=\mu$]\label{lem:modal-endpoint-intertwinings}
If $b=\mu$, the multiplier $T_0$ is bounded and injective on $L^q(\R)$.
Its range is $\{g':g\in W^{1,q}(\R)\}$, and on the maximal domains
\begin{equation}\label{eq:injectiveintertwining}
 T_0C_n\subset G_nT_0,\qquad T_0B_n\subset M_nT_0.
\end{equation}
\end{lemma}
\begin{proof}
For $\mu>0$, Lemma~\ref{lem:positive} gives
injectivity. In the proof of Corollary~\ref{cor:positive-strip},
$T_0=iD(iD-r)^{-1}Q(D)$ for $r>0$ with $Q(D)$ boundedly
invertible. Since $(iD-r)^{-1}$ maps $L^q(\R)$ onto $W^{1,q}(\R)$,
this yields the stated range. The strip bound in the same corollary
and Lemma~\ref{lem:glue} imply $\mathcal T_E(wHu)=wT_0u$, as in
Lemma~\ref{lem:classification-domain-inclusions}. Applying $\mathcal T_E$
to each expression in~\eqref{eq:modal-definitions} leads to~\eqref{eq:injectiveintertwining}.

If $\mu=0$, then $N=\alpha=1$. By~\eqref{eq:H} and Lemma~\ref{lem:double},
\[
 H=\frac{D^2}{D^2+1},\qquad
 T_0=-\frac{iD}{iD+1}.
\]
Again $T_0$ is bounded and injective and has the asserted range.
Since $(iD+1)(wv)=w\,iDv$ and
$iD T_0+(iD-1)H=0$, we have
$(iD+1)M_nT_0u=-iD B_nu$ in distributions.
Adding the commuting term $iD+c$ gives
$(iD+1)G_nT_0u=-iD C_nu$.
Thus for $u\in\Dom(B_n)$ the difference $M_nT_0u-T_0B_nu$ and
for $u\in\Dom(C_n)$ the difference $G_nT_0u-T_0C_nu$ are each
annihilated by $iD+1$. Each belongs to $\mathcal E_q=W^{-1,q}+wL^q$
by~\eqref{eq:sum-space}, and each is a multiple of $w=e^{-s}$.

\medskip 

Choose $\phi\in C_c^\infty(\R)$ with $\int_{\R} \phi = 1$, $K = \supp \phi$ and consider $\psi_j(s) = e^{s}\phi(s+j)$. Then 
\begin{equation*}
    \langle w, \psi_j \rangle 
    = \int_{\R} e^{-s} e^{s} \phi(s+j) \, ds = \int_{\R} \phi (s') \, d s'
    = 1 . 
\end{equation*}
For $F \in W^{-1,q}(\R)$ consider $h(s) e^{s} \phi(s)$. Using $\psi_j(s) = e^{-j} h(s+j)$ we obtain 
\begin{equation*}
    \psi_j'(s) = e^{-j} h'(s+j) 
\end{equation*}
with $h'(s) = e^{s}(\phi(s)+\phi'(s))$.
Translation invariance implies
\begin{equation*}
    \| \psi_j \|_{W^{1,q'}}
    = e^{-j} \| h \|_{W^{1,q'}},
    \qquad 
    |\langle F, \psi_j \rangle|
    \leq e^{-j} \| F \|_{W^{-1,q}}
    \cdot \| h \|_{W^{1,q'}}
    \to 0 .
\end{equation*}
For $v \in L^q(\R)$, the exponential factor cancels. Hölder inequality implies 
\begin{equation*}
    | \langle w v , \psi_j \rangle |
    = \left| \int_{K-j} v(s) \phi(s+j) \, ds \right|
    \leq \| v \|_{L^q(K-j)} \cdot \| \phi \|_{L^{q'}} .
\end{equation*}
Choosing $R> 0$ with $K \subset [-R,R]$ we obtain
\begin{equation*}
    \| v \|_{L^q(K-j)}^q
    \leq \int_{-\infty}^{R-j} |v(s)|^q\, ds
    \to 0 ,
\end{equation*}
since $v \in L^q(\R)$.
Thus for $cw = F + wv$ for $c \in \R$ we obtain
\begin{equation*}
    c = \langle c w , \psi_j \rangle
    = \langle F, \psi_j \rangle + \langle wv,\psi_j \rangle 
    \to 0 .
\end{equation*}
This implies $\mathrm{span}(w) \cap \mathcal{E}_q = \{ 0 \}$, and therefore in particular $w \not \in \mathcal{E}_q$.We conclude the desired identity~\eqref{eq:injectiveintertwining}.
\end{proof}

\begin{lemma}[The zero-integral obstruction]\label{lem:modal-zero-obstruction}
Suppose $b=\mu$ and put $Y=\operatorname{ran}T_0$ in $L^q(\R)$.
If $R$ acts boundedly and consistently on $L^1(\R)$ and $L^q(\R)$
and $RY\subset Y$, then $R^t1$ is constant, where the transpose is
taken for the bilinear pairing $\int_\R fh\dd s$ on $L^1\times L^\infty$.
In particular, $C_n-\lambda$ is not onto for $\lambda\notin c+i\R$,
and $C_n$ has no eigenvalues.
\end{lemma}
\begin{proof}
By Lemma~\ref{lem:modal-endpoint-intertwinings}, each $v\in L^1\cap Y$
has the form $g'$ with $g\in W^{1,q}$. Since $g'\in L^1$, $g$ has
limits at both ends, and $g\in L^q$ makes both limits zero. Hence
$\int_\R v=0$. Now take $\phi\in C_c^\infty(\R)$. Since $\phi'\in Y$,
we have $R\phi'\in L^1\cap Y$, and
\[
 \int_\R (R^t1)\phi'\dd s=\int_\R R\phi'\dd s=0.
\]
This implies that the distributional derivative of $R^t1$ is zero.

For $\lambda\notin c+i\R$, put $R=(G_n-\lambda)^{-1}$.
The similarity transform of Lemma~\ref{lem:modal-shear} and the
translation resolvent yields consistent bounded operators on $L^1$ and $L^q$.
If $C_n-\lambda$ were onto, writing $f=(C_n-\lambda)u$ would give
$RT_0f=T_0u$ by~\eqref{eq:injectiveintertwining}. Thus $RY\subset Y$
and $h=R^t1$ would be constant. For every $\phi\in C_c^\infty(\R)$,
\[
 \int_\R h(G_n-\lambda)\phi\dd s=\int_\R\phi\dd s.
\]
For constant $h$ this requires $h(c-\lambda-in\beta w)=1$, impossible
since $w$ varies with $s$ and $n\beta\ne0$. Finally, $G_n$ has no
eigenvalues, and the injective intertwining~\eqref{eq:injectiveintertwining}
gives the same conclusion for $C_n$.
\end{proof}

\begin{proof}[Proof of Theorem~\ref{thm:classification}]
In case \textup{(i)}, Lemma~\ref{lem:modal-log}, Proposition~\ref{prop:modal}
and Lemmas~\ref{lem:endpoint-domains}, \ref{lem:outer-ss-domains}
and~\ref{lem:modal-shear} imply similarity to $\alpha^{-1}\partial_s+c$
on $W^{1,q}(\R)$. The generated $C_0$-group follows from rescaling of the translation group, its spectrum is $c+i\R$, and it has no eigenvalues.
The similarity bounds are independent of $\beta$, so
$\|e^{\tau L_{ss}^{(n)}}\|\le Me^{c\tau}$ for $\tau\in\R$.
Together with the spectral bound $c$ this gives growth bound $c$.

In case \textup{(ii)}, $C_n$ is closed by~\eqref{eq:modal-definitions},
since its expression depends continuously on $U\in L^q(\R)$ in distributions.
Its domain contains $P_N(D)C_c^\infty(\R)$ because $HP_N(D)=P_N(D)+a$.
This set is dense since $P_N(D)$ maps $W^{2,q}(\R)$ onto $L^q(\R)$ by
Lemma~\ref{lem:stream-scalar}.
For $\lambda\notin c+i\R$, the operator $A-\lambda$ in
Lemma~\ref{lem:classification-domain-inclusions} is bijective since $A$
is similar to $G_n$. Lemma~\ref{lem:classification-proper-domains}
therefore gives an eigenvalue at each such $\lambda$ in the lower interval
and failure of surjectivity in the upper interval. In the latter, $C_n$
has no eigenvalues because $A$ has none. Lemma~\ref{lem:modal-zero-obstruction}
gives the endpoint assertions.

Thus $\sigma(C_n)$ contains the complement of $c+i\R$ and, by
closedness, all of $\C$. Lemma~\ref{lem:modal-log} transfers these
conclusions to $L_{ss}^{(n)}$. A strongly continuous semigroup
generator has a right half-plane in its resolvent set, which contradicts the previous facts.

For case~\ref{case:ss-no-stream}, choose $g\in C_c^\infty(\R)$ of nonzero
integral and take $h(r,\theta)=(\mathcal U^{-1}g)(r)e^{in\theta}$.
Then $h\in X^{(n)}$ by~\eqref{eq:scalar-log}. At $b=\pm N$,
Lemma~\ref{lem:res} rules out a stream function satisfying~\eqref{eq:physical-stream-choice}
for this datum.
\end{proof}

\subsection{Consequences in polar coordinates}

Define the transport formula on the full cylinder by
\begin{equation}\label{eq:transport-group}
 (\mathscr F_\tau F)(s,\theta)
 =e^{c\tau}F(s+\tau/\alpha,
          \theta+\beta(e^{-\tau}-1)w(s)).
\end{equation}
It preserves the symmetric space. We write $W_\tau$ for $W(\tau)$,
restricted to the relevant angular space when composed with $\mathcal S_m$.

Returning to polar coordinates gives an explicit evolution formula for the original self-similar operator.
\par\nopagebreak[4]
\begin{corollary}\label{cor:groups}
For an $m$ satisfying~\eqref{eq:orders-sym}, the $C_0$-group on $X_m$ is
\begin{equation}\label{eq:ss-group}
 e^{\tau L_{ss,m}}
 =\mathcal S_m^{-1}W_\tau\mathcal S_m
 =\mathcal U_m^{-1}\mathcal T_m^{-1}
       \mathscr F_\tau\mathcal T_m\mathcal U_m\qquad(\tau\in\R).
\end{equation}
In particular, all the conclusions of Theorem~\ref{thm:main}{\textup{(i)}} hold\footnote{
The quasi-contractivity assertion of Theorem~\ref{thm:main}\textup{(i)}
is proved in Subsection~\ref{sec:hilbert}.}, with
$M=\|\mathcal T_m^{-1}\|\,\|\mathcal T_m\|$.
\end{corollary}
\begin{proof}
Under the condition in~\eqref{eq:orders-sym},
Proposition~\ref{prop:translation-domains} gives the similarity on the
maximal domain, and Proposition~\ref{prop:translation-properties} gives the
group, spectrum  {and upper norm bound.}

Direct substitution gives
$E_m^{-1}W_\tau E_m=\mathscr F_\tau|_{Y_m}$, proving the second formula.
The spectral bound $c$ gives the lower bound for the growth bound, so the
latter is also $c$. 
\end{proof}

The same explicit evolution formula is available for perturbations in the cutoff space.
\par\nopagebreak[4]
\begin{corollary}\label{cor:ss-groups-cut}
For $m$ satisfying~\eqref{eq:orders-cut}, the $C_0$-group on
$X_m^{\mathrm{cut}}$ is
\[
 \begin{aligned}
 e^{\tau L_{ss,m}^{\mathrm{cut}}}
 &=(\mathcal S_m^{\mathrm{cut}})^{-1}
      W_\tau^{\mathrm{cut}}\mathcal S_m^{\mathrm{cut}}\\
 &=(\mathcal U_m^{\mathrm{cut}})^{-1}(\mathcal T_m^{\mathrm{cut}})^{-1}
       \mathscr F_\tau\mathcal T_m^{\mathrm{cut}}\mathcal U_m^{\mathrm{cut}}
       \qquad(\tau\in\R).
 \end{aligned}
\]
Consequently Corollary~\ref{cor:main-cut}{\textup{(i)}} holds\footnote{Its quasi-contractivity assertion is proved in Subsection~\ref{sec:hilbert}.}, with
$M_{\mathrm{cut}}=\|(\mathcal T_m^{\mathrm{cut}})^{-1}\|
\,\|\mathcal T_m^{\mathrm{cut}}\|$.
\end{corollary}
\begin{proof}
The cutoff similarity with its maximal domain follows from
Corollary~\ref{cor:translation-domains-cut} under the condition
in~\eqref{eq:orders-cut}. 
Corollary~\ref{cor:translation-properties-cut} now gives its group and spectra.

The formula
\eqref{eq:transport-group} preserves all retained cutoff frequencies, and
$(E_m^{\mathrm{cut}})^{-1}W_\tau^{\mathrm{cut}}E_m^{\mathrm{cut}}
=\mathscr F_\tau|_{Y_m^{\mathrm{cut}}}$. The same spectral-bound argument
proves the exact growth bound in Corollary~\ref{cor:main-cut}{\textup{(i)}}.
\end{proof}

\begin{proof}[Proof of \textup{(ii)} and \textup{(iii)} of
Theorem~\ref{thm:main} and Corollary~\ref{cor:main-cut}]
In both cases, the space retains the mode $n=K$.
If $|b|=K$, Lemma~\ref{lem:res} gives data on that mode for which the stream function does not exist. Otherwise $b$ lies
in~\eqref{eq:badbands} for $N=K$. The bounded projection $\Pi_K^X$
preserves the maximal domain and commutes with the operator there.
Any resolvent of the full operator would therefore commute with
$\Pi_K^X$ and restrict to a resolvent on $X^{(K)}$.
This contradicts Theorem~\ref{thm:classification}\textup{(ii)},
which gives $\sigma(L_{ss}^{(K)})=\C$. Thus the full spectrum is
$\C$, which precludes strongly continuous semigroup generation.
\end{proof}

\subsection[Non-quasi-contractivity]{{Non-quasi-contractivity}}\label{sec:hilbert}

In this subsection we study the question of quasi-contractivity of the semigroup generated by $L_{ss}$. 

\par\nopagebreak[4]
\begin{corollary}\label{cor:unitary-ss}
 {Fix $0<\alpha<2$.} Let $q=2$, $\gamma=2+\alpha$, and choose
an integer $m\ge2$, or take $m=1$ with $0<\alpha\le2/3$.
Then $\mathcal S_m:X_m\to Y_m$ is unitary, the normalized group
$e^{-c\tau}e^{\tau L_{ss,m}}$ is unitary, and
\[
 \mathcal S_mL_{ss,m}\mathcal S_m^{-1}
 =\alpha^{-1}iD+\frac12-\frac2\alpha,
 \qquad
 \mathcal S_m\Dom(L_{ss,m})=W^{1,2}(\R;L^2(\T))\cap Y_m.
\]
Therefore $L_{ss,m}$ generates a quasi-contractive group, and its norm and spectra satisfy
\[
 \begin{gathered}
 \|e^{\tau L_{ss,m}}\|_{\mathcal L(X_m)}
 =e^{(1/2-2/\alpha)\tau}\qquad(\tau\in\R),\\
 \sigma(L_{ss,m})=\left(\frac12-\frac2\alpha\right)+i\R,
 \qquad\sigma_p(L_{ss,m})=\varnothing,
 \qquad\omega_0(L_{ss,m})=s(L_{ss,m})=\frac12-\frac2\alpha.
 \end{gathered}
\]
\end{corollary}
\begin{proof}
	Corollary~\ref{cor:S-hilbert} shows that $\mathcal{S}_m$ is unitary. The similarity transform from Proposition~\ref{prop:translation-domains} yields
	\begin{equation*}
		\mathcal S_mL_{ss,m}\mathcal S_m^{-1}
		=\alpha^{-1}iD+\frac12-\frac2\alpha,
		\qquad
		\mathcal S_m\Dom(L_{ss,m})=W^{1,2}(\R;L^2(\T))\cap Y_m.
	\end{equation*}
	Finally, the assertions follow from the corresponding results for $\alpha^{-1} \partial_s + c$ with $c = \frac{1}{2}-\frac{2}{\alpha}$.
\end{proof}

This exact norm formula also holds for the angular cutoff realization.
\par\nopagebreak[4]
\begin{corollary}\label{cor:unitary-ss-cut}
With the same parameters,
$\mathcal S_m^{\mathrm{cut}}:X_m^{\mathrm{cut}}\to Y_m^{\mathrm{cut}}$ is
unitary and
{\[
 \mathcal S_m^{\mathrm{cut}}L_{ss,m}^{\mathrm{cut}}
       (\mathcal S_m^{\mathrm{cut}})^{-1}
 =\alpha^{-1}iD+\frac12-\frac2\alpha
\]}
with domain $W^{1,2}(\R;L^2(\T))\cap Y_m^{\mathrm{cut}}$.
On the cutoff space, $L_{ss,m}^{\mathrm{cut}}$ generates a quasi-contractive group with
\[
 \begin{gathered}
 \|e^{\tau L_{ss,m}^{\mathrm{cut}}}\|_{\mathcal L(X_m^{\mathrm{cut}})}
 =e^{(1/2-2/\alpha)\tau}\qquad(\tau\in\R),\\
 \sigma(L_{ss,m}^{\mathrm{cut}})=\left(\frac12-\frac2\alpha\right)+i\R,
 \qquad\sigma_p(L_{ss,m}^{\mathrm{cut}})=\varnothing,\\
 \omega_0(L_{ss,m}^{\mathrm{cut}})=s(L_{ss,m}^{\mathrm{cut}})
 =\frac12-\frac2\alpha.
 \end{gathered}
\]
\end{corollary}
\begin{proof}
This follows from Corollaries~\ref{cor:Scut-hilbert},  \ref{cor:translation-domains-cut},
 and~\ref{cor:translation-properties-cut}.
\end{proof}

\begingroup
\definecolor{qochre}{HTML}{806000}
\newcommand{\qrev}[1]{{\color{qochre}\hypersetup{linkcolor=qochre,citecolor=qochre,urlcolor=qochre}#1}}
We denote the dual pairing between ${L_\gamma^q(\R^2)}$ and ${L_\gamma^{q'}(\R^2)}$ with $q'=q/(q-1)$
by
 $\langle u,v\rangle_{\gamma}:=\int_{\R^2}u\overline v\,|x|^\gamma\dd x$.
Consider the duality map $j_q(u)=|u|^{q-2}u$ if $u\ne0$ and
$j_q(u)=0$ else $u=0$, see \cite[Examples~II.3.26(ii)--(iii)]{EN:00}. 
The normalized duality functional at
$u\ne0$ is represented by $\|u\|_{q,\gamma}^{2-q}j_q(u)$.
On a closed subspace $Z$ with the inherited norm we restrict this
functional to $Z$. 

For a densely defined closed operator $L\colon\Dom(L)\subset Z\to Z$,
fix $\omega\in\R$ and suppose that $\lambda -L$ is onto for some
$\lambda>\omega$. The Lumer--Phillips theorem \cite[Theorem~II.3.15]{EN:00}
applied to $L-\omega $, in conjunction with
\cite[Proposition~II.3.23 and Examples~II.3.26(ii)--(iii)]{EN:00},
implies that $L$ generates a quasi-contractive semigroup on $Z$
with $\|e^{tL}\|\le e^{\omega t}$ if and only if $L$ is
quasi-dissipative with constant $\omega$, i.e.
\begin{equation}\label{eq:hilbert-qc-necessary}
 \Rea\langle Lu,j_q(u)\rangle_\gamma
 \le\omega\|u\|_{q,\gamma}^q\qquad (u\in\Dom(L)).
\end{equation}

\begin{lemma}\label{lem:ss-annuli}
Fix $0<\alpha<2$,  {$1<q<\infty$} and
$(q,\gamma)\ne(2,2+\alpha)$. Let $n\ne0$ with $|n|\ne|b|$.
On $X^{(n)}$ there are smooth functions
$\Omega^k\in\Dom(L_{ss}^{(n)})$, $k>0$, of fixed nonzero norm,
and a constant $Q>0$ independent of $k$ such that
\begin{equation}\label{eq:quadratic-scaling}
 \Rea\langle L_{ss}^{(n)}\Omega^k,j_q(\Omega^k)\rangle_\gamma
 = c\|\Omega^k\|_{q,\gamma}^q+k^\alpha Q= c\|\Omega^1\|_{q,\gamma}^q+k^\alpha Q,\qquad\text{with}\quad 
 c=1-\frac{\gamma+2}{q\alpha}.
\end{equation}
\end{lemma}
\begin{proof}
We consider $\Omega(r,\theta)=u(r)e^{in\theta}$ with
\begin{equation*}
 u=(\Delta_n f)=f''+\frac1r f'-\frac{n^2}{r^2}f .
\end{equation*}
We take $f\in C_c^\infty((0,\infty);\C)$, so $r^{-2}f\in {L_\gamma^q(\R)}$.
Lemma~\ref{lem:stream-scalar} implies that $f$ is the stream function. We recall that
\begin{equation*}
	L_{ss}^{(n)} (u e^{i n \theta} )
	= ( u + \alpha^{-1} r \partial_r u - in \beta r^{-\alpha} u - in a \beta r^{-\alpha -2} f ) e^{i n \theta} .
\end{equation*}
Testing with $\overline{j_q(\Omega)}=\overline{j_q(u)}e^{-in\theta}$ yields
\begin{align*}
 \langle L_{ss}^{(n)}\Omega,j_q(\Omega)\rangle_\gamma
 &= 2\pi\int_0^\infty |u(r)|^q r^{\gamma+1}\dd r
 +2\pi\alpha^{-1}\int_0^\infty \partial_ru(r)\,\overline{j_q(u)(r)}\,r^{\gamma+2}\dd r\\
 &\quad-2\pi i n\beta\int_0^\infty |u(r)|^q r^{\gamma-\alpha+1}\dd r
 -2\pi i n a\beta\int_0^\infty f(r)\,\overline{j_q(u)(r)}\,r^{\gamma-\alpha-1}\dd r .
\end{align*}
Note that the third term is purely imaginary, since its integral part is real.
For the second term we calculate using integration by parts
\begin{align*}
 q\Rea\int_0^\infty \partial_ru\,\overline{j_q(u)}\,r^{\gamma+2}\dd r
 &=\int_0^\infty \partial_r(|u|^q)\,r^{\gamma+2}\dd r\\
 &=-(\gamma+2)\int_0^\infty |u|^q r^{\gamma+1}\dd r ,
\end{align*}
and we conclude
\begin{equation*}
 \frac{2\pi}{\alpha}\Rea\int_0^\infty \partial_ru\,\overline{j_q(u)}\,r^{\gamma+2}\dd r
 =-\frac{\gamma+2}{q\alpha}\|\Omega\|_{q,\gamma}^q .
\end{equation*}
Write $Q_q(f)$ for the real part of the fourth term, so that
\[
 Q_q(f)=2\pi n a\beta\,\Ima\int_0^\infty
 f\,\overline{j_q(\Delta_n f)}\,r^{\gamma-\alpha-1}\dd r .
\]

Suppose first that $q=2$. Now, we specify $f$ as $f(r)=h(r)e^{id\log r}$
with a real $h\in C_c^\infty((1,2))$, and
$d\in\R$ chosen so that $n\beta d(\gamma-\alpha-2)>0$.
This yields
\begin{equation*}
	\bar{u}(r) = e^{-i d \log r} \left(h''(r) + \frac{h'(r)}{r} - \frac{n^2+d^2}{r^2} \, h(r) - i \cdot \frac{2d}{r} h'(r) \right)  
\end{equation*}
This implies 
\begin{align*}
	f(r) \bar{u}(r)
	&= h(r) \cdot \left(h''(r) + \frac{h'}{r} - \frac{n^2+d^2}{r^2} \, h(r) - i \cdot \frac{2d}{r} h'(r) \right) \\
	&= h(r) \cdot \left(h''(r) + \frac{h'}{r} - \frac{n^2+d^2}{r^2} \, h(r) \right)
	- i \cdot \frac{2d}{r} \cdot h(r) h'(r) .
\end{align*}
Since $h$ is real the first summand is real and therefore its integral weighted by the real weight $r^{\gamma-\alpha-1}$ does not contribute to 
\begin{align*} 
\Rea \left(-2 \pi i n a \beta \int_0^\infty f(r) \bar{u}(r) \, r^{\gamma-\alpha-1} dr\right) 
&= 2 \pi n a \beta \Ima \int_0^\infty f(r) \bar{u}(r) \, r^{\gamma-\alpha-1} dr \\
&= -4 \pi n a \beta d \int_0^\infty h(r) h'(r) \, r^{\gamma-\alpha-2} d r .
\end{align*} 
Furthermore, integration by parts yields
\begin{equation*}
	\int_0^\infty h(r) h'(r) \, r^{\gamma-\alpha-2} d r
	= -\int_0^\infty h'(r) h(r) \, r^{\gamma-\alpha-2} d r
	- (\gamma-\alpha-2) \cdot \int_0^\infty |h(r)|^2 \, r^{\gamma-\alpha-3} d r
\end{equation*}
and hence
\begin{equation*}
	-4 \pi n a \beta d \int_0^\infty h(r) h'(r) \, r^{\gamma-\alpha-2} d r
	=
	2 \pi n a \beta d\cdot(\gamma-\alpha-2) \, \int_0^\infty |h(r)|^2 \, r^{\gamma-\alpha-3} d r := Q > 0 
\end{equation*}

Now suppose that $q\ne2$. Write $N=|n|$ and choose real
$f_1\in C_c^\infty((1,4))$ equal to $r^N$ on $(2,3)$. Then
$u_1=\Delta_n f_1$ vanishes on $(2,3)$. Take a nonnegative,
nonzero $\varphi\in C_c^\infty((2,3))$. Solve $\Delta_n g=\varphi$
on $(1/2,5)$, where the coefficients of the ordinary differential
equation are smooth. Multiply a real solution by a smooth cutoff
supported in $(1/2,5)$ and equal to one on a neighborhood of $[1,4]$.
The resulting $f_2$ satisfies $u_2:=\Delta_n f_2=\varphi$ on $[1,4]$.
In particular $u_1u_2=0$ everywhere. For $f=f_1+it f_2$, $t>0$,
disjointness gives
\[
 j_q(\Delta_n f)=j_q(u_1)+i\,t^{q-1}j_q(u_2).
\]
Consequently, with $\rho(r)=r^{\gamma-\alpha-1}$,
\begin{align*}
 \frac{Q_q(f)}{2\pi n a\beta}&=tA-t^{q-1}B,\\
 A&=\int_0^\infty f_2j_q(u_1)\rho\dd r,\qquad
 B=\int_0^\infty f_1j_q(u_2)\rho\dd r
   =\int_2^3 r^N\varphi^{q-1}\rho\dd r>0 .
\end{align*}
Since $q-1\ne1$, the expression $tA-t^{q-1}B$ cannot vanish for
every $t>0$. Fix $t$ for which it is nonzero. Conjugating $f$ if
necessary changes the sign of $Q_q(f)$ while keeping $n$ fixed.
Thus in both cases we have obtained $Q:=Q_q(f)>0$.

Therefore, we conclude
\begin{equation*}
 \Rea\langle L_{ss}^{(n)}\Omega,j_q(\Omega)\rangle_\gamma
 =\left(1-\frac{\gamma+2}{q\alpha}\right)\|\Omega\|_{q,\gamma}^q+Q .
\end{equation*}

Now, we rescale $\Omega^k(x)=k^{{\kappa}}\Omega(kx)$
with $\kappa=(\gamma+2)/q$.
Note that $\|\Omega^k\|_{{q},\gamma}=\|\Omega\|_{{q},\gamma}$ for all $k>0$.
Moreover, a direct calculation shows that the stream function is given by
$f^k(r)=k^{\kappa-2}f(kr)$, since
$\Delta_n f^k(r)=k^\kappa u(kr)=:u^k(r)$.
Both it and the vorticity are supported on an annulus, so $\Omega^k\in\Dom(L_{ss}^{(n)})$.

For $q=2$ we have $f^k(r)=h^k(r)e^{id\log(kr)}$, where
$h^k(r)=k^{(\gamma-2)/2}h(kr)$. Now, the calculations from above and a change
of variables imply for the contribution from the Biot--Savart term that
\begin{align*}
	-\int_0^\infty h^k(r) (h^k)'(r) \, r^{\gamma-\alpha-2} d r
	&=
	\frac{(\gamma-\alpha-2)}{2} \, \int_0^\infty |h^k(r)|^2 \, r^{\gamma-\alpha-3} d r \\
	&= \frac{(\gamma-\alpha-2)}{2} \cdot k^{\gamma-2} \, \int_0^\infty |h(\tilde{r})|^2 \, \tilde{r}^{\gamma-\alpha-3} k^{\alpha+3-\gamma} k^{-1} d \tilde{r} \\
	&= \frac{(\gamma-\alpha-2)}{2} \cdot k^{\alpha} \, \int_0^\infty |h(\tilde{r})|^2 \, \tilde{r}^{\gamma-\alpha-3} d \tilde{r}
\end{align*}
For $q\ne2$ the same change of variables gives the scaling of
$Q_q$ directly. Since $j_q(u^k)(r)=k^{\kappa(q-1)}j_q(u)(kr)$,
we obtain
\begin{align*}
 Q_q(f^k)&=2\pi n a\beta\,k^{q\kappa-2}
   \Ima\int_0^\infty f(kr)\overline{j_q(u)(kr)}\,r^{\gamma-\alpha-1}\dd r\\
 &= k^{q\kappa-2-\gamma+\alpha}Q_q(f)=k^\alpha Q .
\end{align*}
Thus in both cases
\begin{equation*}
 \Rea\langle L_{ss}^{(n)}\Omega^k,j_q(\Omega^k)\rangle_\gamma
 =\left(1-\frac{\gamma+2}{q\alpha}\right)\|\Omega^k\|_{q,\gamma}^q+k^\alpha Q .
 \qedhere
\end{equation*}
\end{proof}

This rules out quasi-contractivity in the
inherited norm at every admissible pair $(q,\gamma)\ne(2,2+\alpha)$.

\begin{proposition}\label{prop:quasi-ss}
Fix $0<\alpha<2$,  {$1<q<\infty$} and
$(q,\gamma)\ne(2,2+\alpha)$.
Let $m\ge1$ satisfy \eqref{eq:orders-sym}. Then the semigroup generated
by $L_{ss,m}$ is not quasi-contractive on $X_m$.
\end{proposition}
\begin{proof}
Take a positive multiple $n$ of $m$ with $|b|<\mu_n$. We use  $\Omega^k$ and $\Omega = \Omega^1$ from Lemma~\ref{lem:ss-annuli}. Note that
$\Omega^k \in \Dom(L_{ss,m})$. On this mode $L_{ss,m}$ and $L_{ss}^{(n)}$ coincide.
Hence
\[
 \Rea\langle L_{ss,m}\Omega^k,j_q(\Omega^k)\rangle_\gamma
 =c\|\Omega\|_{q,\gamma}^q+k^\alpha Q\longrightarrow+\infty
 \qquad (k\to\infty),
\]
where $c$ is independent of $k$. This {contradicts}~\eqref{eq:hilbert-qc-necessary}.
\end{proof}

The obstruction to quasi-contractivity persists when all sufficiently high angular frequencies are retained.
\begin{corollary}\label{cor:quasi-ss-cut}
With the same  {$\alpha,q,\gamma$}, let $m$ satisfy \eqref{eq:orders-cut}. The semigroup generated by $L_{ss,m}^{\mathrm{cut}}$ is not
quasi-contractive in the inherited norm of $X_m^{\mathrm{cut}}$.
\end{corollary}
\begin{proof}
Choose any retained $n\ge m$ with $|b|<\mu_n$.
On this mode $L_{ss,m}^{\mathrm{cut}}$ agrees with
$L_{ss}^{(n)}$. The same data as in Lemma~\ref{lem:ss-annuli} contradict
\eqref{eq:hilbert-qc-necessary} in the inherited cutoff norm.
\end{proof}

\begin{proof}[Proof of the quasi-contractivity assertions in Theorem~\ref{thm:main}\textup{(i)}
and Corollary~\ref{cor:main-cut}\textup{(i)}]
At $q=2$ and $\gamma=2+\alpha$ one has $b=-\alpha/2$ and $K=1$.
Thus on $X_m$ and $X_m^{\mathrm{cut}}$ the admissible parameters are $m\ge2$ and also $m=1$
when $0<\alpha\le2/3$, by~\eqref{eq:hilbert-admissibility}.
Corollaries~\ref{cor:unitary-ss} and~\ref{cor:unitary-ss-cut} {yield} the
exact norm $e^{c\tau}$. For every other pair $(q,\gamma)$,
Proposition~\ref{prop:quasi-ss} and Corollary~\ref{cor:quasi-ss-cut}
imply the failure of quasi-contractivity on the respective spaces.
\end{proof}

The failure of the quasi-contractivity of the full operator $L_{ss}$ stems from its failure on one mode. We can prove the following stronger statement: in fact not only on one admissible mode but on all admissible modes the semigroup fails to be quasi-contractive. 

\begin{corollary}\label{cor:quasi-mode}
Let  {$1<q<\infty$}, $(q,\gamma)\ne(2,2+\alpha)$
and $n\ne0$. On each mode
as in Theorem~\ref{thm:classification}\textup{(i)}, the
semigroup generated by $L_{ss}$ is not quasi-contractive on $X^{(n)}$.
\end{corollary}
\begin{proof}
Apply Lemma~\ref{lem:ss-annuli} at this fixed $n$.
The compactly supported stream function from Lemma~\ref{lem:ss-annuli} satisfies
\eqref{eq:physical-stream-choice} also when $|b|>N$. Equation~\eqref{eq:quadratic-scaling}
contradicts~\eqref{eq:hilbert-qc-necessary} on $X^{(n)}$.
\end{proof}
\endgroup



\section{The operator similar to \texorpdfstring{$L_{\phi,m}$}{Lphi,m}}
\label{sec:physical}

\subsection{The transformed operator and its maximal domain}

For $n\ne0$, $N=|n|$ and $b\ne\pm N$, Lemma~\ref{lem:stream-scalar}
identifies the prescribed physical operator on $X^{(n)}$ with the
maximal operator $B_n$ in~\eqref{eq:modal-definitions} under the map
\eqref{eq:single-log-map}. In particular,
\begin{equation}\label{eq:single-physical-operators}
 L_{\phi}^{(n)}={\mathcal U^{-1}}B_n{\mathcal U},\qquad
 \Dom(L_{\phi}^{(n)})={\mathcal U^{-1}}\Dom(B_n).
\end{equation}

Recall the operators $B_n$ and $M_n$
from \eqref{eq:modal-definitions} and \eqref{eq:scalar-models}.
\begin{equation*}
	\begin{aligned}
		B_ng&=-in\beta wH_N(D)g,
		&\Dom(B_n)&=\{g\in {L^q(\R)}:B_ng\in {L^q(\R)}\},\\
		 M_ng&=-in\beta wg,
		&\Dom(M_n)&=\{g\in {L^q(\R)}:-in\beta wg\in {L^q(\R)}\}
	\end{aligned} 
\end{equation*}
As before, write $T_0=T_N(D)$, with $T_N=\widetilde T_N$ from
Proposition~\ref{prop:outer} when $|b|>N$.
\begin{proposition}[The physical change of variables and its domain]\label{prop:modal-physical}
Let $0<\alpha<2$, $1<q<\infty$,  {$n\ne0$} and $N=|n|$.
Suppose that $-\mu_N\le b<\mu_N$ or $|b|>N$. Then
\[
 T_0B_nT_0^{-1}=-in\beta w,\qquad
 \Dom(B_n)=T_0^{-1}\{V\in {L^q(\R)}:wV\in {L^q(\R)}\}.
\]
\end{proposition}
\begin{proof}
Suppose first that $|b|<\mu_N$ or $|b|>N$.
Corollary~\ref{cor:strict-weight} gives the weight identity
in the strict regime, and Corollary~\ref{cor:out-inverse} gives it in the
outer regimes.
If $U\in\Dom(B_n)$, then $F=wH_N(D)U$ belongs to
${L^q(\R)}\cap{L_w^q(\R)}$. Since the two definitions of $T$ agree there,
\eqref{eq:keymax} gives
\[
 TF=wT_{{+}}H_N(D)U=wT_0U.
\]
The left-hand side belongs to ${L^q(\R)}$. Thus $wT_0U\in {L^q(\R)}$, which is
the required condition on $T_0U$. Conversely, suppose that $V\in {L^q(\R)}$
and $wV\in {L^q(\R)}$. The inverse identity in \eqref{eq:keymax} gives
\[
 T^{-1}(wV)=wT_{{+}}^{-1}V=wH_N(D)T_0^{-1}V,
\]
so $T_0^{-1}V\in\Dom(B_n)$. These identities also give
$T_0B_nU=-in\beta wT_0U$ on the stated domain.

At $b=-\mu_N$ {with $\mu_N>0$}, use $S_0=S_N(D)=T_0^{-1}$,
{$S_{{+}}=S_N(D+i\alpha)$}, and the bounded injective extension
$\widetilde S$ from Lemma~\ref{lem:endpoint}. The recurrence
$H_N(D)S_0=S_{{+}}$ gives, for every $V\in {L^q(\R)}$,
\[
 B_nS_0V=-in\beta wS_{{+}}V=\widetilde S M_nV.
\]
If $V\in\Dom(M_n)$, then the right-hand side is $S_0M_nV\in {L^q(\R)}$,
so $S_0V\in\Dom(B_n)$. Conversely, for $U\in\Dom(B_n)$, the defect
\[
 R:=M_nT_0U-T_0B_nU\in\mathcal E_q
\]
satisfies $\widetilde S R=B_nU-S_0T_0B_nU=0$.
Injectivity gives $R=0$, proving the reverse domain inclusion and
the intertwining identity.  {By~\eqref{eq:scalar-models},}
$\Dom(M_n)=\{V\in {L^q(\R)}:wV\in {L^q(\R)}\}$.
\end{proof}

For the symmetric cylinder space, define
\begin{equation}\label{eq:physical-model}
 \mathscr M_mF=-\beta w\partial_\theta F,\qquad
 \Dom(\mathscr M_m)=\{F\in Y_m:-\beta w\partial_\theta F\in Y_m\}.
\end{equation}
Also define the physical-time operator after the change of variables $s=\log r$
\[
 \mathscr B_mF=-\beta w\partial_\theta\mathcal H_mF,\qquad
 \Dom(\mathscr B_m)=\{F\in Y_m:\mathscr B_mF\in Y_m\}.
\]

\begin{proposition}\label{prop:physical-conjugacy}
Fix $0<\alpha<2$, $1<q<\infty$,  {$\gamma\in\R$}, and $m\ge1$
satisfying \eqref{eq:orders-sym}. Then
\begin{equation}\label{eq:physical-fullconj}
 \mathcal S_mL_{\phi,m}\mathcal S_m^{-1}=\mathscr M_m,
 \qquad
 \mathcal S_m\Dom(L_{\phi,m})=\Dom(\mathscr M_m).
\end{equation}
More precisely,
\[
 \mathcal U_mL_{\phi,m}\mathcal U_m^{-1}=\mathscr B_m,
 \qquad
 \mathcal T_m\mathscr B_m\mathcal T_m^{-1}=\mathscr M_m,
 \qquad E_m\mathscr M_mE_m^{-1}=\mathscr M_m,
\]
and all three equalities include equality of domains.
\end{proposition}
\begin{proof}
The expression after the change of variables and its domain follow from
\eqref{eq:physical-maximal-definitions}, the formula for $\mathcal H_m$,
and the isometry $\mathcal U_m$.
On each nonzero allowed mode, the second
{identity follows from Proposition~\ref{prop:modal-physical}.
Indeed, every retained $N<K$ satisfies $N<|b|$, every $N>K$ satisfies
$|b|<\mu_N$, and~\eqref{eq:orders-sym} includes $N=K$ only if
$-\mu_K\le b<\mu_K$. On the radial mode both sides are zero.}
Fej\'er approximation and closedness combine these identities in exactly
the domain argument used in Proposition~\ref{prop:translation-domains}.
Here both $\mathscr B_m$ and $\mathscr M_m$ are closed by continuity of
their expressions into local distributions. Finally, $E_m$ commutes with
multiplication by $w$ and with $\partial_\theta$, in distributions.
Its bounded inverse therefore preserves the maximal domain of $\mathscr M_m$,
 {proving the third identity.}
\end{proof}

Define on the cutoff space
\begin{equation}\label{eq:physical-cut-model}
 \begin{aligned}
 \mathscr M_m^{\mathrm{cut}}F&=-\beta w\partial_\theta F,\qquad
 \Dom(\mathscr M_m^{\mathrm{cut}})
 =\{F\in Y_m^{\mathrm{cut}}:-\beta w\partial_\theta F\in Y_m^{\mathrm{cut}}\},\\
 \mathscr B_m^{\mathrm{cut}}F&=-\beta w\partial_\theta\mathcal H_m^{\mathrm{cut}}F,
 \qquad
 \Dom(\mathscr B_m^{\mathrm{cut}})
 =\{F\in Y_m^{\mathrm{cut}}:\mathscr B_m^{\mathrm{cut}}F\in Y_m^{\mathrm{cut}}\}.
 \end{aligned}
\end{equation}

The cutoff realization has the same angular-transport model, with its own maximal-domain identity.
\par\nopagebreak[4]
\begin{corollary}\label{cor:physical-conjugacy-cut}
With the parameters of Proposition~\ref{prop:physical-conjugacy},
let $m$ satisfy the cutoff condition~\eqref{eq:orders-cut}. Then
\[
 \mathcal S_m^{\mathrm{cut}}L_{\phi,m}^{\mathrm{cut}}
       (\mathcal S_m^{\mathrm{cut}})^{-1}=\mathscr M_m^{\mathrm{cut}},
 \qquad
 \mathcal S_m^{\mathrm{cut}}\Dom(L_{\phi,m}^{\mathrm{cut}})
 =\Dom(\mathscr M_m^{\mathrm{cut}}).
\]
The separate intermediate similarities are
\[
 \begin{aligned}
 \mathcal U_m^{\mathrm{cut}}L_{\phi,m}^{\mathrm{cut}}
     (\mathcal U_m^{\mathrm{cut}})^{-1}&=\mathscr B_m^{\mathrm{cut}},\\
 \mathcal T_m^{\mathrm{cut}}\mathscr B_m^{\mathrm{cut}}
     (\mathcal T_m^{\mathrm{cut}})^{-1}&=\mathscr M_m^{\mathrm{cut}},\\
 E_m^{\mathrm{cut}}\mathscr M_m^{\mathrm{cut}}
     (E_m^{\mathrm{cut}})^{-1}&=\mathscr M_m^{\mathrm{cut}},
 \end{aligned}
\]
again with equality of the maximal domains.
\end{corollary}
\begin{proof}
 {Condition~\eqref{eq:orders-cut}} puts every
$|n|\ge m$ in one of the two ranges of Proposition~\ref{prop:modal-physical}.
Use its modal identities and the radial zero identity. Fej\'er approximation on $Y_m^{\mathrm{cut}}$, boundedness
of $\mathcal T_m^{\mathrm{cut}}$ and closedness give the middle domain
identity in both directions. The isometry $\mathcal U_m^{\mathrm{cut}}$ and the
angular change give the other two identities.
\end{proof}

\subsection{The angular group and its spectral properties}\label{sec:other-weights-phi}

The following formula defines an isometry of the full cylinder space:
\begin{equation}\label{eq:Vgroup}
 (V_tF)(s,\theta)=F(s,\theta-\beta t w(s))
 \qquad(t\in\R).
\end{equation}

\begin{proposition}\label{prop:physical-properties}
Fix $\alpha>0$,  {$1<q<\infty$} and $m\ge1$. The operator
$\mathscr M_m$ generates the strongly continuous group $V_t|_{Y_m}$, with
\[
 \|V_t|_{Y_m}\|_{\mathcal L(Y_m)}=1\qquad(t\in\R).
\]
 {Moreover,}
\[
 \sigma(\mathscr M_m)=i\R,\qquad
 \sigma_p(\mathscr M_m)=\{0\},\qquad
 \ker\mathscr M_m=Y_{\mathrm{rad}}.
\]
 {Hence,}
$\omega_0(\mathscr M_m)=s(\mathscr M_m)=0$.
\end{proposition}
\begin{proof}
The group law and the norm follow from angular translation at each fixed
$s$. Strong continuity follows by dominated convergence, using the strong
continuity of translation on $L^q(\T)$ for almost every $s$.
The group preserves each angular mode. Its generator is contained in the
maximal realization \eqref{eq:physical-model}, by differentiation in
distributions. For $\Rea\lambda>0$, the group resolvent
\[
 R_\lambda F=\int_0^\infty e^{-\lambda t}V_tF\dd t
\]
solves $(\lambda-\mathscr M_m)R_\lambda F=F$ in distributions. The solution
in $Y_m$ is unique: on its $n$th angular coefficient the homogeneous equation
is $(\lambda+in\beta w)g_n=0$, whose multiplier has no zeros. Thus any element
of the maximal domain is the resolvent of its image under
$\lambda-\mathscr M_m$, and belongs to the generator domain. This proves
that the generator has exactly the stated domain.

The isometric group has no spectrum off $i\R$, by the positive- and
negative-time Laplace resolvents.  {On a nonzero mode $n$,}
the operator is multiplication by $-in\beta w$. Its essential range is
$-in\beta[0,\infty)$; every nonzero point on this ray has approximate
eigenfunctions supported in small intervals around the corresponding value
of $s$. The modes $m$ and $-m$ are present in $Y_m$, so these approximate
eigenfunctions give both imaginary half-rays in the spectrum. Zero is an
eigenvalue on the radial space. Thus the full spectrum is $i\R$.

If $\mathscr M_mF=\lambda F$, the equation on each nonzero coefficient is
$(-in\beta w-\lambda)F_n=0$. Each level set of $w$ has measure zero, so
$F_n=0$. Fej\'er convergence implies that $F$ is radial. The eigenvalue must
then be zero, and the kernel is exactly $Y_{\mathrm{rad}}$.
 {The norm and the spectral bound give the asserted growth bound.}
\end{proof}

The cutoff space retains both signs of the angular frequency and therefore the entire imaginary spectral axis.
\par\nopagebreak[4]
\begin{corollary}\label{cor:physical-properties-cut}
Fix the same parameters. The operator $\mathscr M_m^{\mathrm{cut}}$
generates the isometric strongly continuous group $V_t|_{Y_m^{\mathrm{cut}}}$.
 {Moreover,}
\[
 \sigma(\mathscr M_m^{\mathrm{cut}})=i\R,\qquad
 \sigma_p(\mathscr M_m^{\mathrm{cut}})=\{0\},\qquad
 \ker\mathscr M_m^{\mathrm{cut}}=Y_{\mathrm{rad}}.
\]
 {Hence,}
$\omega_0(\mathscr M_m^{\mathrm{cut}})=s(\mathscr M_m^{\mathrm{cut}})=0$.
\end{corollary}
\begin{proof}
The explicit group and its Laplace resolvents preserve all cutoff
frequencies. The coefficient-wise uniqueness proof identifies the maximal
domain there. The modes $m$ and $-m$, and the radial space, also belong to
$Y_m^{\mathrm{cut}}$. The spectral and eigenfunction arguments therefore
apply to this space separately.
\end{proof}

\begin{theorem}[The physical operator on a nonzero mode]\label{thm:classification-phi}
With the parameters of Theorem~\ref{thm:classification} and
{the stream function condition}~\eqref{eq:physical-stream-choice},
the following alternatives hold.
\begin{enumerate}[label=\textup{(\roman*)}]
\item If $-\mu_N\le b<\mu_N$ or $|b|>N$, $L_{\phi}^{(n)}$ generates a strongly
continuous group bounded uniformly in time by a constant depending only on
$\alpha,q,\gamma,N$. Its spectrum is $-in\beta[0,\infty)$ and its point
spectrum is empty. The physical rescaling identity of
Corollary~\ref{cor:physical-trace} holds on this mode.
\item In either interval~\eqref{eq:badbands}, the spectrum is $\C$ and
$L_{\phi}^{(n)}$ does not generate a strongly continuous semigroup. In
the first interval every $\lambda\notin i\R$ is an eigenvalue. In the
second interval the point spectrum is empty.
\item\label{case:physical-no-stream} If $|b|=N$, there are data in $X^{(n)}$ with no
stream function satisfying the integrability condition in~\eqref{eq:physical-stream-choice}.
\end{enumerate}
\end{theorem}
For cases \textup{(i)} and \textup{(ii)}, write $H=H_N(D)$ and $\mu=\mu_N$. In the admissible ranges,
$T_0$ denotes the multiplier of Proposition~\ref{prop:modal-physical},
including $\widetilde T_N(D)$ when $|b|>N$.

\begin{lemma}[Rescaling on a single mode]\label{lem:physical-modal-rescaling}
If $-\mu\le b<\mu$ or $|b|>N$, then on $X^{(n)}$
\[
 e^{\tau L_{ss}^{(n)}}=\mathcal D_\tau e^{(e^\tau-1)L_\phi^{(n)}}
 \qquad(\tau\in\R).
\]
\end{lemma}
\begin{proof}
Put $J=T_0\mathcal U$. In logarithmic coordinates write
\[
 (W_\tau f)(s)=e^{c\tau}f(s+\tau/\alpha),\qquad
 (V_t f)(s)=e^{-in\beta t w(s)}f(s).
\]
By~\eqref{eq:single-physical-operators} and Proposition~\ref{prop:modal-physical},
$Je^{tL_\phi^{(n)}}J^{-1}=V_t$. The mode-wise similarities used in
Theorem~\ref{thm:classification}\textup{(i)} give
$Je^{\tau L_{ss}^{(n)}}J^{-1}=E_n^{-1}W_\tau E_n$.
Since $w(s+\tau/\alpha)=e^{-\tau}w(s)$, this last operator is
$W_\tau V_{e^\tau-1}$. On the other hand,
$\mathcal U\mathcal D_\tau\mathcal U^{-1}=W_\tau$
by~\eqref{eq:dilation} and~\eqref{eq:single-log-map}. The Fourier
multiplier $T_0$ commutes with translation, so
$J\mathcal D_\tau J^{-1}=W_\tau$. Similarity proves the formula.
\end{proof}

\begin{lemma}[The physical domains in the open intervals]\label{lem:physical-open-intervals}
Let $S_0=S_N(D)$, $T_0=T_N(D)$ and $A=S_0M_nT_0$ with
$\Dom(A)=T_0^{-1}\Dom(M_n)$. Then
\[
 A\subsetneq B_n\quad(-N<b<-\mu),\qquad
 B_n\subsetneq A\quad(\mu<b<N).
\]
\end{lemma}
\begin{proof}
In the lower interval, take $V\in\Dom(M_n)$. Then $wV$ belongs to
$L^q(\R)\cap L_w^q(\R)$. The strip bound from Corollary~\ref{cor:gap-strip},
Lemma~\ref{lem:weighted-compatibility} and~\eqref{eq:recurrence} imply
\[
 S_0(wV)=wS_N(D+i\alpha)V=wHS_0V .
\]
Thus $B_nS_0V=S_0M_nV$, so $A\subset B_n$. In the upper interval,
$U\in\Dom(B_n)$ yields $wHU\in L^q(\R)\cap L_w^q(\R)$. By the corresponding
identity for $T_N$ we obtain $T_0(wHU)=wT_0U$, so $B_n\subset A$.
Here $S_0=T_0^{-1}$ by Lemma~\ref{lem:gapops}.
For both inclusions, $\Dom(B_n)$ is characterized by $wHU\in L^q(\R)$
and $\Dom(A)$ by $wT_0U\in L^q(\R)$. Lemma~\ref{lem:classification-weighted-domains}
therefore gives strictness in both intervals.
\end{proof}

\begin{lemma}[The physical resolvent at $b=\mu$]\label{lem:physical-endpoint-obstruction}
If $b=\mu$, then $B_n-\lambda$ is not onto for any $\lambda\notin i\R$
and $B_n$ has no eigenvalues.
\end{lemma}
\begin{proof}
For $\lambda\notin i\R$, the resolvent $R=(M_n-\lambda)^{-1}$ is
multiplication by the bounded function
\[
 m_\lambda(s)=\frac{1}{-in\beta w(s)-\lambda}.
\]
Set $Y=\operatorname{ran}T_0$. If $B_n-\lambda$ were onto, then for every
$f\in L^q(\R)$ we could write $f=(B_n-\lambda)u$. By
\eqref{eq:injectiveintertwining}, $T_0f=(M_n-\lambda)T_0u$, so
$RT_0f=T_0u$ and $RY\subset Y$. By \cite[Proposition~I.4.10]{EN:00}, multiplication
by $m_\lambda$ acts boundedly and consistently on $L^1(\R)$ and $L^q(\R)$. Hence
Lemma~\ref{lem:modal-zero-obstruction} would force $R^t1=m_\lambda$
to be constant. This is impossible since $w(s)=e^{-\alpha s}$ varies
with $s$ and $n\beta\ne0$.

Finally, by Lemma~\ref{lem:modal-endpoint-intertwinings}, $T_0$ is
injective and maps any eigenvector of $B_n$ to an eigenvector of $M_n$.
Every level set of $-in\beta w$ is empty or a singleton, so $M_n$ has no
eigenvalues \cite[Exercise~I.4.13(7)]{EN:00}.
\end{proof}

\begin{proof}[Proof of Theorem~\ref{thm:classification-phi}]
In case \textup{(i)}, $L_\phi^{(n)}$ is similar to $M_n$ via $J=T_0\mathcal U$ by Proposition~\ref{prop:modal-physical}
and~\eqref{eq:single-physical-operators}. The multiplication group is
strongly continuous by dominated convergence and has norm one.
Thus the physical group is bounded by $\|T_0^{-1}\|\,\|T_0\|$,
independently of $t$ and $\beta$, since $\mathcal U$ is a scalar
multiple of an isometry. The essential range of $-in\beta w$ gives
the spectrum $-in\beta[0,\infty)$, and its level sets have measure zero.
Lemma~\ref{lem:physical-modal-rescaling} yields the desired factorization.
For $t=e^\tau$, the rescaled orbit is $e^{(t-1)L_\phi^{(n)}}h$ and hence
converges strongly to $e^{-L_\phi^{(n)}}h$ as $t\downarrow0$.

In case \textup{(ii)}, $B_n=M_nH$ is closed because $M_n$ is closed and $H$
is bounded. Its domain contains the dense set $P_N(D)C_c^\infty(\R)$.
For $\lambda\notin i\R$, the operator $M_n-\lambda$ is bijective.
Lemmas~\ref{lem:physical-open-intervals} and~\ref{lem:classification-proper-domains}
therefore imply an eigenvalue at every such $\lambda$ in the lower interval
and failure of surjectivity in the upper interval. In the latter,
$B_n$ is a restriction of an operator with empty point spectrum.
Lemma~\ref{lem:physical-endpoint-obstruction} covers $b=\mu$, including
the double root. Closure of the spectrum gives $\sigma(B_n)=\C$ in
all these cases. By~\eqref{eq:single-physical-operators} the same holds
for $L_\phi^{(n)}$, which therefore cannot generate a strongly
continuous semigroup.

Case~\ref{case:physical-no-stream} follows from
Theorem~\ref{thm:classification}\ref{case:ss-no-stream}, since the physical
linearization uses the same stream function condition~\eqref{eq:physical-stream-choice}.
\end{proof}

We finish this section by proving that the conditions \eqref{eq:orders-sym} and \eqref{eq:orders-cut} are sharp. 

\begin{proof}[{Proof of Theorem \ref{thm:Lphi} \textup{(ii)} and \textup{(iii)}}]
	Since $m\mid K$, the space contains the mode $n=K$. 
    \smallskip 
    
    \textup{(ii)}: When $|b|<K$,
	{the Laplacian is invertible on each retained nonzero mode under condition~\eqref{eq:physical-stream-choice}}, and $b$ lies
	in one of the intervals~\eqref{eq:badbands} at $N=K$.
	Theorem~\ref{thm:classification-phi}\textup{(ii)}
	{shows that the operator on mode $n=K$ has spectrum $\C$.} For the maximal operator $L_\phi$,
	the bounded projection $\Pi_K^X$ preserves $\Dom(L_\phi)$ and commutes
	with $L_\phi$ there. Any resolvent of $L_\phi$ would therefore restrict to a
	resolvent on $\Pi_K^X X_m=X^{(K)}$, a contradiction. A strongly
	continuous semigroup generator has a right half-plane in its resolvent set.

    \smallskip 

    \textup{(iii)}:
    At $|b|=K$, {the transformed Poisson equation} requires an ${L^q(\R)}$ primitive.
	A smooth compactly supported datum with nonzero integral has none,
	as in Subsection~\ref{sec:stream-modes}.
\end{proof}

\begin{proof}[{{Proof of \textup{(ii)} and \textup{(iii)} of Corollaries~\ref{cor:main-cut} and~\ref{cor:Lphi-cut}}}]
	The cutoff space contains the mode $n=K$ whenever $m\le K$.
	The projection argument and the resonant datum in the {preceding proof} thus apply on $X_m^{\mathrm{cut}}$.
\end{proof}

{In case \textup{(i)} on either space, the physical evolution fixes every radial $h$ and the self-similar
evolution sends it to $e^\tau h(e^{\tau/\alpha}\,\cdot)$.
By~\eqref{eq:weighted-norm}, the latter has norm $e^{c\tau}\|h\|_X$.
Any nonzero radial $h$ therefore attains both growth rates.}

\subsection[Non-quasi-contractivity]{{Non-quasi-contractivity}}\label{sec:physical-hilbert}

In this subsection we study quasi-contractivity of the semigroup generated by
$L_\phi$ in the inherited norm. We begin with the case $q=2$ and
$\gamma=2+\alpha$.

\par\nopagebreak[4]
\begin{corollary}\label{cor:unitary-phi}
Fix $0<\alpha<2$. Let $q=2$, $\gamma=2+\alpha$, and choose an integer
$m\ge2$, or take $m=1$ with $0<\alpha\le2/3$. Then $e^{tL_{\phi,m}}$
is unitary on $X_m$, and
\[
 \begin{gathered}
 \|e^{tL_{\phi,m}}\|_{\mathcal L(X_m)}=1\qquad(t\in\R),\\
 \sigma(L_{\phi,m})=i\R,\qquad \sigma_p(L_{\phi,m})=\{0\},\qquad
 \ker L_{\phi,m}=X_{\mathrm{rad}},\\
 \omega_0(L_{\phi,m})=s(L_{\phi,m})=0.
 \end{gathered}
\]
\end{corollary}
\begin{proof}
Corollary~\ref{cor:S-hilbert} shows that $\mathcal S_m$ is unitary.
By Proposition~\ref{prop:physical-conjugacy},
\[
 \mathcal S_m L_{\phi,m}\mathcal S_m^{-1}=\mathscr M_m,\qquad
 \mathcal S_m\Dom(L_{\phi,m})=\Dom(\mathscr M_m).
\]
The group generated by $\mathscr M_m$ acts by angular translation and is
unitary on $Y_m$. Proposition~\ref{prop:physical-properties} gives its
norm and the spectral assertions. Since $\mathcal S_m$ maps the radial
subspace of $X_m$ onto that of $Y_m$, the kernel of $L_{\phi,m}$ is
$X_{\mathrm{rad}}$.
\end{proof}

The same norm formula holds on the cutoff space.

\par\nopagebreak[4]
\begin{corollary}\label{cor:unitary-phi-cut}
With the same parameters, $e^{tL_{\phi,m}^{\mathrm{cut}}}$ is unitary on
$X_m^{\mathrm{cut}}$, and
\[
 \begin{gathered}
 \|e^{tL_{\phi,m}^{\mathrm{cut}}}\|_{\mathcal L(X_m^{\mathrm{cut}})}
 =1\qquad(t\in\R),\\
 \sigma(L_{\phi,m}^{\mathrm{cut}})=i\R,\qquad
 \sigma_p(L_{\phi,m}^{\mathrm{cut}})=\{0\},\qquad
 \ker L_{\phi,m}^{\mathrm{cut}}=X_{\mathrm{rad}},\\
 \omega_0(L_{\phi,m}^{\mathrm{cut}})=s(L_{\phi,m}^{\mathrm{cut}})=0.
 \end{gathered}
\]
\end{corollary}
\begin{proof}
Apply Corollaries~\ref{cor:Scut-hilbert}, \ref{cor:physical-conjugacy-cut}
and~\ref{cor:physical-properties-cut} to the cutoff realization.
\end{proof}

For $1<q<\infty$, we use the weighted duality pairing
$\langle\cdot,\cdot\rangle_\gamma$ and the duality map
$j_q(u)=|u|^{q-2}u$, with $j_q(0)=0$, as in Subsection~\ref{sec:hilbert}.
If $L_\phi$ generates a quasi-contractive semigroup in the inherited norm,
then~\eqref{eq:hilbert-qc-necessary} gives
\[
 \Rea\langle L_\phi u,j_q(u)\rangle_\gamma
 \le \omega\|u\|_{q,\gamma}^q\qquad (u\in\Dom(L_\phi))
\]
for some $\omega\in\R$. We test this inequality on a single angular mode.

\begin{lemma}\label{lem:phi-annuli}
Fix $0<\alpha<2$, $1<q<\infty$, and $(q,\gamma)\ne(2,2+\alpha)$.
Let $n\ne0$ with $|n|\ne|b|$. On $X^{(n)}$ there are smooth annular
functions $\Omega^k\in\Dom(L_\phi^{(n)})$, $k>0$, of fixed nonzero norm,
and a constant $Q>0$ independent of $k$ such that
\begin{equation}\label{eq:phi-quadratic-scaling}
 \Rea\langle L_\phi^{(n)}\Omega^k,j_q(\Omega^k)\rangle_\gamma
 = k^\alpha Q .
\end{equation}
\end{lemma}
\begin{proof}
Take $f\in C_c^\infty((0,\infty);\C)$ and put
$u=\Delta_n f$, $\Omega(r,\theta)=u(r)e^{in\theta}$.
By Lemma~\ref{lem:stream-scalar}, $f$ is the selected stream function
coefficient. The physical operator acts by
\[
 L_\phi^{(n)}\Omega=-in\beta r^{-\alpha}(u+ar^{-2}f)e^{in\theta}.
\]
The right-hand side is smooth and supported on an annulus, so
$\Omega\in\Dom(L_\phi^{(n)})$. The term containing $u$ has zero real
pairing with $j_q(\Omega)$, since $u\overline{j_q(u)}=|u|^q$.
Consequently,
\[
 \Rea\langle L_\phi^{(n)}\Omega,j_q(\Omega)\rangle_\gamma
 =2\pi n a\beta\,\Ima\int_0^\infty
      f\,\overline{j_q(\Delta_n f)}\,r^{\gamma-\alpha-1}\dd r
 =:Q_q(f).
\]

Suppose first that $q=2$. Then $\gamma\ne2+\alpha$. Take
$f(r)=h(r)e^{id\log r}$ with real, nonzero $h\in C_c^\infty((1,2))$.
Since $\Ima(f\overline{\Delta_n f})=-d(h^2)'/r$, integration by parts gives
\begin{equation}\label{eq:quadratic}
 \Rea\langle L_\phi^{(n)}\Omega,\Omega\rangle_\gamma
 =2\pi n\beta a\,d(\gamma-2-\alpha)
   \int_0^\infty h^2r^{\gamma-\alpha-3}\dd r .
\end{equation}
Choose $d$ so that $n\beta d(\gamma-2-\alpha)>0$.

Now suppose that $q\ne2$. The expression $Q_q(f)$ is exactly the one
in the proof of Lemma~\ref{lem:ss-annuli}. For the real functions
$f_1,f_2$ constructed there, $\Delta_n f_1$ and $\Delta_n f_2$ have
disjoint supports. Hence $Q_q(f_1+itf_2)/(2\pi n a\beta)=tA-t^{q-1}B$
with $A\in\R$ and $B>0$. Since $q-1\ne1$, this is nonzero for some
$t>0$. Conjugating $f_1+itf_2$ if necessary gives $Q_q(f)>0$.

In either case set $Q=Q_q(f)>0$ and $\kappa=(\gamma+2)/q$. For $k>0$, put
\[
 \Omega^k(x)=k^\kappa\Omega(kx),\qquad f^k(r)=k^{\kappa-2}f(kr).
\]
Then $\|\Omega^k\|_{q,\gamma}=\|\Omega\|_{q,\gamma}$ and
$\Delta_n f^k(r)=k^\kappa u(kr)$. Thus $f^k$ is the selected stream
function coefficient and $\Omega^k$ belongs to the physical maximal
domain on this mode. Substituting $f^k$ in the pairing and changing
variables gives
\[
 Q_q(f^k)=k^{q\kappa-2-\gamma+\alpha}Q_q(f)=k^\alpha Q,
\]
which proves~\eqref{eq:phi-quadratic-scaling}.
\end{proof}

We now apply the lemma on $X_m$.

\begin{proposition}\label{prop:quasi-phi}
Fix $0<\alpha<2$, $1<q<\infty$, and $(q,\gamma)\ne(2,2+\alpha)$.
Let $m\ge1$ satisfy~\eqref{eq:orders-sym}. Then the semigroup generated
by $L_{\phi,m}$ is not quasi-contractive in the inherited norm of $X_m$.
\end{proposition}
\begin{proof}
Choose a positive multiple $n$ of $m$ with $n>|b|$.
The functions $\Omega^k$ of Lemma~\ref{lem:phi-annuli} belong to
$\Dom(L_{\phi,m})$, and on this mode $L_{\phi,m}$ agrees with $L_\phi^{(n)}$.
Hence
\[
 \Rea\langle L_{\phi,m}\Omega^k,j_q(\Omega^k)\rangle_\gamma
 =k^\alpha Q\longrightarrow+\infty\qquad(k\to\infty).
\]
Since $\|\Omega^k\|_{q,\gamma}$ is independent of $k$, this
contradicts~\eqref{eq:hilbert-qc-necessary}.
\end{proof}

The same argument applies to a mode retained by the cutoff.

\begin{corollary}\label{cor:quasi-phi-cut}
With the same $\alpha,q,\gamma$, let $m$ satisfy~\eqref{eq:orders-cut}.
Then the semigroup generated by $L_{\phi,m}^{\mathrm{cut}}$ is not
quasi-contractive in the inherited norm of $X_m^{\mathrm{cut}}$.
\end{corollary}
\begin{proof}
Choose $n\ge m$ with $n>|b|$. On this mode $L_{\phi,m}^{\mathrm{cut}}$
agrees with $L_\phi^{(n)}$. The data from Lemma~\ref{lem:phi-annuli}
therefore contradict~\eqref{eq:hilbert-qc-necessary} in the cutoff norm.
\end{proof}

\begin{proof}[Proof of the quasi-contractivity assertions in Theorem~\ref{thm:Lphi}\textup{(i)}
and Corollary~\ref{cor:Lphi-cut}\textup{(i)}]
At $q=2$ and $\gamma=2+\alpha$, one has $b=-\alpha/2$ and $K=1$.
By~\eqref{eq:hilbert-admissibility} the admissible orders on both spaces
are $m\ge2$ and also $m=1$ when $0<\alpha\le2/3$.
Corollaries~\ref{cor:unitary-phi} and~\ref{cor:unitary-phi-cut} give
the exact norm $1$. For every other admissible pair $(q,\gamma)$,
Proposition~\ref{prop:quasi-phi} and Corollary~\ref{cor:quasi-phi-cut}
rule out quasi-contractivity on the respective spaces.
\end{proof}

The annular test also applies to each nonzero mode on which the physical
operator generates a group.

\begin{corollary}\label{cor:quasi-mode-phi}
Let $1<q<\infty$, $(q,\gamma)\ne(2,2+\alpha)$ and $n\ne0$. On each mode
in Theorem~\ref{thm:classification-phi}\textup{(i)}, the semigroup generated
by $L_\phi^{(n)}$ is not quasi-contractive in the inherited norm of $X^{(n)}$.
\end{corollary}
\begin{proof}
Every such mode satisfies $|n|\ne|b|$. Apply Lemma~\ref{lem:phi-annuli}
at this fixed $n$. The norms of $\Omega^k$ are constant, while the left-hand
side of~\eqref{eq:phi-quadratic-scaling} tends to $+\infty$.
This contradicts~\eqref{eq:hilbert-qc-necessary} on $X^{(n)}$.
\end{proof}

\subsection{Consequences in polar coordinates}

Undoing the explicit transform yields the physical-time group in the original polar variables.
\par\nopagebreak[4]
\begin{corollary}\label{cor:physical-groups}
For an order $m$ satisfying~\eqref{eq:orders-sym}, the group on $X_m$ is
\begin{equation}\label{eq:groups}
 e^{tL_{\phi,m}}
 =\mathcal S_m^{-1}V_t\mathcal S_m
 =\mathcal U_m^{-1}\mathcal T_m^{-1}V_t\mathcal T_m\mathcal U_m
 \qquad(t\in\R).
\end{equation}
Consequently all the conclusions of Theorem~\ref{thm:Lphi}{\textup{(i)}} hold, with
$M=\|\mathcal T_m^{-1}\|\,\|\mathcal T_m\|$.
In the equivalent norm
\[
 \|h\|_{*,m}:=\|\mathcal T_m\mathcal U_mh\|_{Y_m}
              =\|\mathcal S_mh\|_{Y_m},
\]
the physical group is isometric and the self-similar group multiplies the
norm by $e^{c\tau}$.
\end{corollary}
\begin{proof}
Proposition~\ref{prop:physical-conjugacy} identifies the maximal
generator with $\mathscr M_m$ throughout~\eqref{eq:orders-sym}.
The first formula follows from Proposition~\ref{prop:physical-properties}.
Since $E_m$ commutes with $V_t$, the second formula follows.
Proposition~\ref{prop:physical-properties} gives the spectrum and growth
bound. The maps $\mathcal T_m$ and $E_m$ are the identity on the radial
mode, and $\mathcal U_m$ preserves it, so  {the physical kernel is
$X_{\mathrm{rad}}$.} The norm assertions follow from \eqref{eq:ss-group},
\eqref{eq:groups} and the isometries of the model groups.
{Together with the quasi-contractivity criterion in Subsection~\ref{sec:physical-hilbert},
this proves} Theorem~\ref{thm:Lphi}{\textup{(i)}}.
\end{proof}

The cutoff realization admits the same explicit group formula and invariant equivalent norm.
\par\nopagebreak[4]
\begin{corollary}\label{cor:physical-groups-cut}
For an $m$ satisfying~\eqref{eq:orders-cut},
\[
 \begin{aligned}
 e^{tL_{\phi,m}^{\mathrm{cut}}}
 &=(\mathcal S_m^{\mathrm{cut}})^{-1}V_t\mathcal S_m^{\mathrm{cut}}\\
 &=(\mathcal U_m^{\mathrm{cut}})^{-1}(\mathcal T_m^{\mathrm{cut}})^{-1}
     V_t\mathcal T_m^{\mathrm{cut}}\mathcal U_m^{\mathrm{cut}}
     \qquad(t\in\R).
 \end{aligned}
\]
All conclusions of Corollary~\ref{cor:Lphi-cut}{\textup{(i)}} follow, with
$M_{\mathrm{cut}}=\|(\mathcal T_m^{\mathrm{cut}})^{-1}\|
\,\|\mathcal T_m^{\mathrm{cut}}\|$.
The norm
\[
 \|h\|_{*,m,\mathrm{cut}}
 :=\|\mathcal T_m^{\mathrm{cut}}\mathcal U_m^{\mathrm{cut}}h\|_{Y_m^{\mathrm{cut}}}
\]
is preserved by the physical group and is multiplied by $e^{c\tau}$ by
the self-similar group.
\end{corollary}
\begin{proof}
Corollary~\ref{cor:physical-conjugacy-cut} identifies the maximal
generator throughout~\eqref{eq:orders-cut}. Apply
Corollaries~\ref{cor:physical-properties-cut} and~\ref{cor:ss-groups-cut}
and use the fact that $E_m^{\mathrm{cut}}$ commutes with $V_t$. These give the group, the
domain, the kernel, and the norm statements in the cutoff space.
Together with the quasi-contractivity criterion in Subsection~\ref{sec:physical-hilbert},
this proves Corollary~\ref{cor:Lphi-cut}{\textup{(i)}}.
\end{proof}


\subsection{Rescaling and the physical initial data}

Recall that Corollary~\ref{cor:physical-trace} identifies the physical
initial data of every self-similar linear orbit: the orbit starting from
$h$ at self-similar time $0$ corresponds to $e^{(t-1)L_{\phi,m}}h$, which
converges to $e^{-L_{\phi,m}}h$ as $t\downarrow0$.

\begin{proof}[Proof of Corollary~\ref{cor:physical-trace}]
After the change of variables $s=\log r$, the dilation \eqref{eq:dilation} becomes
\[
 (\mathcal U_m\mathcal D_\tau\mathcal U_m^{-1}F)(s,\theta)
 =e^{c\tau}F(s+\tau/\alpha,\theta)=W_\tau F(s,\theta).
\]
Since $w(s+\tau/\alpha)=e^{-\tau}w(s)$, the explicit group formulas imply
\[
 \mathscr F_\tau=W_\tau V_{e^\tau-1}\quad\text{on }Y_m.
\]
{Every selected scalar Fourier multiplier, including $\widetilde T_N(D)$ for $N<|b|$, commutes with translation in $s$.}
Consequently $\mathcal T_m$ commutes with $W_\tau$, first on finite angular
sums and then, by boundedness and density, on $Y_m$. It follows that
\[
 \begin{aligned}
 e^{\tau L_{ss,m}}
 &=\mathcal U_m^{-1}\mathcal T_m^{-1}
       W_\tau V_{e^\tau-1}\mathcal T_m\mathcal U_m\\
 &=\mathcal D_\tau\mathcal U_m^{-1}\mathcal T_m^{-1}
       V_{e^\tau-1}\mathcal T_m\mathcal U_m
 =\mathcal D_\tau e^{(e^\tau-1)L_{\phi,m}}.
 \end{aligned}
\]
The physical perturbation is
$\mathcal D_{-\log t}\Omega_{\mathrm{lin}}(\log t)$, proving
\eqref{eq:physical-linear-trace}. Strong continuity at time $-1$ gives the
limit $e^{-L_{\phi,m}}h$. It is nonzero for $h\ne0$ because this group
operator is invertible.

On every compact annulus, the weight is bounded above and below by positive
constants. Strong convergence in $X_m$ therefore implies local $L^q$
convergence there, hence distributional convergence. A nonzero element is
nonzero on at least one such annulus, so the limiting distribution on the
punctured plane is nonzero.
\end{proof}

\begin{proof}[Proof of Corollary~\ref{cor:physical-trace-cut}]
The formula for the dilation on $Y_m^{\mathrm{cut}}$ is
$\mathcal U_m^{\mathrm{cut}}\mathcal D_\tau
(\mathcal U_m^{\mathrm{cut}})^{-1}=W_\tau^{\mathrm{cut}}$.
The bounded cutoff multiplier commutes with this translation by its own
coefficient formula and density of cutoff Fej\'er sums. Therefore the same
composition, using the two cutoff group formulas, proves the factorization
on $X_m^{\mathrm{cut}}$. Rescaling, strong continuity, invertibility, and
local convergence on compact annuli give exactly the asserted initial data there.
\end{proof}

A remainder smaller than the natural self-similar growth rate cannot change the physical initial data of a linear orbit.
\par\nopagebreak[4]
\begin{corollary}\label{cor:trace-remainder}
Fix the parameters as in Theorem~\ref{thm:main} and let $m$ satisfy~\eqref{eq:orders-sym}. Let $h\in X_m$ and
$\rho(\tau)\in X_m$ for all sufficiently negative $\tau$, with
\[
 \Omega(\tau)=e^{\tau L_{ss,m}}h+\rho(\tau),\qquad
 \|\rho(\tau)\|_{X_m}=o(e^{c\tau})\quad(\tau\to-\infty).
\]
Then $\omega(t,x):=t^{-1}\Omega(\log t,t^{-1/\alpha}x)$ converges strongly
in $X_m$ to $e^{-L_{\phi,m}}h$ as $t\downarrow0$. Its initial data are
nonzero when $h\ne0$.
\end{corollary}
\begin{proof}
Changing variables in the weighted norm gives
\begin{equation}\label{eq:physical-norm-rescaling}
 \|t^{-1}F(t^{-1/\alpha}\,\cdot\,)\|_X=t^{-c}\|F\|_X.
\end{equation}
The physical remainder therefore has norm
$t^{-c}\|\rho(\log t)\|_{X_m}=t^{-c} o(e^{c \log t}) = t^{-c} o(t^c) = o(1) \to0$.
Corollary~\ref{cor:physical-trace} identifies the initial data of the linear part.
\end{proof}

The same persistence of initial data holds for the cutoff evolution.
\par\nopagebreak[4]
\begin{corollary}\label{cor:trace-remainder-cut}
Fix the parameters as in Corollary~\ref{cor:main-cut} and let $m$ satisfy~\eqref{eq:orders-cut}. Let
$h\in X_m^{\mathrm{cut}}$ and $\rho(\tau)\in X_m^{\mathrm{cut}}$, with
\[
 \Omega(\tau)=e^{\tau L_{ss,m}^{\mathrm{cut}}}h+\rho(\tau),\qquad
 \|\rho(\tau)\|_{X_m^{\mathrm{cut}}}=o(e^{c\tau})\quad(\tau\to-\infty).
\]
Then the physical rescaling of $\Omega$ converges strongly in
$X_m^{\mathrm{cut}}$ to $e^{-L_{\phi,m}^{\mathrm{cut}}}h$. These initial data are
nonzero when $h\ne0$.
\end{corollary}
\begin{proof}
Use \eqref{eq:physical-norm-rescaling} and the cutoff initial-data result,
Corollary~\ref{cor:physical-trace-cut}.
\end{proof}

Applying the group estimate on $X_m$ to the group and its inverse gives
\[
 M^{-1}e^{c\tau}\|h\|_{X_m}
 \le\|e^{\tau L_{ss,m}}h\|_{X_m}
 \le Me^{c\tau}\|h\|_{X_m}\qquad(\tau\in\R).
\]
Thus every orbit tends to zero as $\tau\to-\infty$ when $c>0$, whereas only
the zero orbit does so when $c\le0$. Zero physical initial data, in contrast,
require $\|\Omega(\tau)\|_X=o(e^{c\tau})$.
The cutoff estimates give the same distinction for its own group.
In particular, a nonzero linear orbit with a smaller remainder cannot
produce the original physical initial datum. This linear observation alone does not prove nonlinear uniqueness.
The nonlinear uniqueness theorem will be proved independently in the next
Section~\ref{sec:radial-uniqueness}, for the renormalized solution class
specified there; its proof uses rearrangement and conservation laws.

\section{Nonlinear uniqueness around radially monotone vortices}\label{sec:radial-uniqueness}

This section proves the following for the unforced Euler equations. Let
$\omega_*$ be a radial vortex of one sign whose modulus is radially nonincreasing, with
superlevel sets of finite measure. Then $\omega_*$ is the only renormalized weak
solution with datum $\omega_*$, among perturbations in $L^\infty_tL^1$ that satisfy
the integrability condition~\eqref{eq:rad-H} below. The result covers unbounded
and non-integrable profiles and in particular the power-law vortex~\eqref{eq:base}.

The proof uses conservation of the distribution function and asymptotic
conservation of truncated moments of inertia of the perturbation. A radially nonincreasing profile minimizes
the moment of inertia among nonnegative functions with its distribution function.
This mechanism underlies the stability theory of radially monotone vortices in a
disk \cite[Theorem~2]{MarchioroPulvirenti} (see also \cite{Burton}), of circular
patches in the plane \cite{SiderisVega}, and of bounded radially nonincreasing
vorticity in the plane \cite{ChoiLim}. For bounded and integrable data, uniqueness
among solutions with bounded vorticity is Yudovich's theorem~\cite{Yudovich}. The
proof below allows unbounded perturbations even there. It needs neither a bounded
background nor a moment condition on the perturbation. To our knowledge, this
statement is new.

\subsection{Setting}
We denote the Biot-Savart kernel by $K(x)=x^\perp/(2\pi|x|^2)$ with $x^\perp=(-x_2,x_1)$, so that $v=K*\omega$ for
integrable $\omega$. For $\varphi\in C^2(\R^2)$ with
$\|\nabla^2\varphi\|_{L^\infty}:=\sup_x|\nabla^2\varphi(x)|_{\mathrm{op}}<\infty$, put
\[
 H_\varphi(x,y)=K(x-y)\cdot\big(\nabla\varphi(x)-\nabla\varphi(y)\big).
\]
Although $K(x-y)$ is singular at $x=y$, the difference of gradients cancels
that singularity: for $x\ne y$,
\begin{equation}\label{eq:rad-H-bound}
 |H_\varphi(x,y)|\le \frac{1}{2\pi|x-y|}
       \|\nabla^2\varphi\|_{L^\infty}|x-y|
 =\frac{\|\nabla^2\varphi\|_{L^\infty}}{2\pi}.
\end{equation}
We set $H_\varphi=0$ on the diagonal, which has zero Lebesgue measure and does
not affect any integral below. Thus $H_\varphi$ is bounded and
$H_\varphi(x,y)=H_\varphi(y,x)$.

Throughout this section, the background $\omega_*$ always satisfies:
\begin{enumerate}[label=\textup{(A)}]
\item\label{rad:A} $\omega_*\in L^1_{\mathrm{loc}}(\R^2)$ is nonnegative, radially
  symmetric and nonincreasing in $|x|$, and $|\{\omega_*>s\}|<\infty$ for every
  $s>0$.
\end{enumerate}
Its velocity is $v_*=v_\theta(|x|)\,e_\theta$, where
$v_\theta(r)=r^{-1}\int_0^r\rho\,\omega_*(\rho)\dd\rho$. Then
$v_*\in L^1_{\mathrm{loc}}(\R^2)$, and $v_*=K*\omega_*$ if $\omega_*\in L^1$.
Condition \ref{rad:A} holds for the power-law vortex $\bar\omega$
of~\eqref{eq:base} with $\beta>0$, and then $v_*=\bar v$.

\begin{definition}\label{def:rad-weak}
Let $T>0$ and $h\in L^\infty(0,T;L^1(\R^2))$, with $v_h=K*h$, and assume
\begin{equation}\label{eq:rad-H}
 |h|\,|v_*|+\omega_*\,(|K|*|h|)\in L^1_{\mathrm{loc}}([0,T)\times\R^2).
\end{equation}
Then $\omega=\omega_*+h$ is a \emph{weak solution with datum $\omega_*$} if, for all
$\varphi\in C_c^\infty([0,T)\times\R^2)$,
\begin{equation}\label{eq:rad-weak}
 \int_0^T\!\!\int\big(h\,\partial_t\varphi+(h\,v_*+\omega_*v_h)\cdot\nabla\varphi\big)
 +\frac12\int_0^T\!\!\iint h(t,x)\,h(t,y)\,H_{\varphi(t)}(x,y)=0 .
\end{equation}
It is \emph{renormalized} if, in addition, with $v=v_*+v_h$,
\begin{equation}\label{eq:rad-renorm}
 \int_0^T\!\!\int G(\omega)\big(\partial_t\varphi+v\cdot\nabla\varphi\big)
 +\int G(\omega_*)\,\varphi(0,\cdot)=0
\end{equation}
for all such $\varphi$ and every bounded Lipschitz $G:\R\to\R$ that vanishes on a
neighborhood of $0$.
\end{definition}

\begin{remark}\label{rem:rad-def}\leavevmode
\begin{enumerate}[label=\textup{(\roman*)}]
\item \emph{Meaning.} Formally, \eqref{eq:rad-weak} is the vorticity equation for
  $\omega=\omega_*+h$ with $h(0)=0$, obtained by subtracting the stationary
  background equation. This is what we mean by a \emph{perturbative formulation};
  $h$ need not be small. The background self-interaction vanishes by radial
  symmetry, since $v_*$ is tangential. The quadratic term in $h$ is in the
  symmetrized form of Delort and Schochet \cite{Delort,Schochet} in order to deal with perturbation vorticity in $L^1$. In particular, if we suppose
  $\bar\omega$ denotes the radial power-law vortex of~\eqref{eq:base}, with
  velocity $\bar v$, then for this background the subtraction and symmetrization
  are essential: $\bar\omega\bar v\notin L^1_{\mathrm{loc}}$ for
  $\alpha\ge3/2$, and $K*\bar\omega$ does not converge absolutely at infinity
  for $\alpha\le1$. The radial formula defining $v_*$ and
  \eqref{eq:rad-weak} retain the stationary cancellation without needing to assign a
  value to either of these divergent expressions.
\item \emph{Integrability.} The integrals in \eqref{eq:rad-renorm} converge. If
  $G=0$ on $(-\delta,\delta)$, then
  $|G(\omega)|\le\|G\|_{L^\infty}\mathbf 1_{\{|\omega|\ge\delta\}}$, and by Chebyshev's inequality:
  $|\{|\omega(t)|\ge\delta\}|\le|\{\omega_*\ge\delta/2\}|+2\|h(t)\|_{L^1}/\delta$. This shows that $G(\omega)$ is integrable.
  To see the claimed velocity integrability, split $K=K_1+K_\infty$, where
  $K_1=K\mathbf 1_{\{|z|<1\}}\in L^1$ and
  $K_\infty=K\mathbf 1_{\{|z|\ge1\}}\in L^\infty$. Young's inequality gives
  \begin{equation}\label{eq:rad-velocity-split}
   v_h=v_{h,1}+v_{h,\infty},\qquad
   \|v_{h,1}(t)\|_{L^1}\le\|h(t)\|_{L^1},\qquad
   \|v_{h,\infty}(t)\|_{L^\infty}\le\frac{\|h(t)\|_{L^1}}{2\pi}.
  \end{equation}
  Thus $v_h\in L^\infty(0,T;L^1+L^\infty)$, and $G(\omega)v_h$ is integrable
  by pairing the $L^1$ and $L^\infty$ factors. The remaining
  factor $G(\omega)v_*$ is locally integrable because $G$ is bounded and
  $v_*\in L^1_{\mathrm{loc}}$.
\item \emph{Class of $G$.} Requiring \eqref{eq:rad-renorm} only for bounded
  $G\in C^1$ with bounded derivative that vanish near $0$ gives the same notion.
  Indeed, a bounded Lipschitz $G$ that vanishes on $(-\delta,\delta)$ is the
  uniform limit of mollifications $G_j$ of this kind that vanish on
  $(-\delta/2,\delta/2)$ and satisfy $|G_j|\le\|G\|_{L^\infty}$. Dominated
  convergence then passes to the limit in \eqref{eq:rad-renorm}. In a similar way, we could admit $G$ that vanish only at the origin; a similar approximation scheme would permit the proof later to go through.
\item \emph{The stationary solution.} With perturbation $h=0$, the background
  $\omega=\omega_*$ is a renormalized weak solution with datum $\omega_*$.
  Indeed, $G(\omega_*)$ is radial and bounded, and
  $v_*\cdot\nabla\varphi=r^{-1}v_\theta\,\partial_\theta\varphi$. Fubini's theorem in
  polar coordinates gives $\int G(\omega_*)\,v_*\cdot\nabla\varphi\dd x=0$. The same
  argument gives $\int\omega_*v_*\cdot\nabla\varphi\dd x=0$ whenever
  $\omega_*v_*\in L^1_{\mathrm{loc}}$.
\end{enumerate}
\end{remark}

\begin{lemma}\label{lem:rad-auto}
Suppose $\omega_*\in L^2_{\mathrm{loc}}$ and $h\in L^\infty(0,T;L^1\cap L^2)$. Then
every weak solution $\omega_*+h$ with datum $\omega_*$ is renormalized.
\end{lemma}

\begin{proof}
For radial vorticity, the velocity on $B_\rho$ depends only on the vorticity in
$B_\rho$, so $v_*=K*(\omega_*\mathbf 1_{B_\rho})$ on $B_\rho$. The
Calder\'on--Zygmund estimate (for instance \cite[Theorem~2.5]{Hormander}, applied
to the multipliers $\xi_j\xi_k/|\xi|^2$) therefore gives
$\nabla v_*\in L^2_{\mathrm{loc}}$ and $\nabla v_h\in L^\infty(0,T;L^2)$. Hence
$\omega\in L^\infty(0,T;L^2_{\mathrm{loc}})$ and
$v\in L^\infty(0,T;W^{1,2}_{\mathrm{loc}})$.

To apply the renormalization theorem on the whole plane, we also control the
growth of $v$ at infinity; the condition below controls transport through
spatial cutoffs. Let $\mu(r)=\int_{B_r}\omega_*$, so
that $v_\theta=\mu(r)/(2\pi r)$. By Cauchy--Schwarz,
$\mu(r)\le\sqrt\pi\,r\,\|\omega_*\|_{L^2(B_r)}$, so
$v_*\in L^\infty_{\mathrm{loc}}$. By~\ref{rad:A}, $\omega_*(r)\to0$ as
$r\to\infty$: a positive limiting value would give a superlevel
set of infinite measure and monotonicity guarantees the existence of the limit at infinity. Given $\varepsilon>0$, choose $R_\varepsilon$ with
$\omega_*(r)\le\varepsilon$ for $r\ge R_\varepsilon$. Then
$\mu(r)\le\mu(R_\varepsilon)+\pi\varepsilon r^2$ for $r\ge R_\varepsilon$,
so $\mu(r)=o(r^2)$ and $v_*=o(|x|)$. Together with
$v_h\in L^\infty(0,T;L^1+L^\infty)$, this gives
$(1+|x|)^{-1}v\in L^\infty(0,T;L^1+L^\infty)$.

The kernel split in~\eqref{eq:rad-velocity-split} also gives
$\|K_1*h\|_{L^2}\le\|K_1\|_{L^1}\|h\|_{L^2}$, and hence
$\int|h\,v_h|\le C(\|h\|_{L^2}^2+\|h\|_{L^1}^2)$.
Absolute integrability and the oddness of $K$ therefore identify the quadratic
term in~\eqref{eq:rad-weak} with $\int h\,v_h\cdot\nabla\varphi$. Since $\omega_*v_*\in L^1_{\mathrm{loc}}$,
Remark~\ref{rem:rad-def}\textup{(iv)} gives $\int\omega_*v_*\cdot\nabla\varphi=0$.
Therefore
$\int_0^T\!\int\omega(\partial_t\varphi+v\cdot\nabla\varphi)+\int\omega_*\varphi(0)=0$.
Extend $(\omega,v)$ by $(\omega_*,v_*)$ to $t\in(-1,0)$. Since the background is
stationary, the extension solves $\partial_t\omega+\operatorname{div}(v\omega)=0$ in
$\mathcal D'((-1,T)\times\R^2)$.

On $(-1,T)\times\R^2$ we now have $\operatorname{div}v=0$,
$v\in L^1(-1,T;W^{1,2}_{\mathrm{loc}})$,
$(1+|x|)^{-1}v\in L^1(-1,T;L^1+L^\infty)$ and
$\omega\in L^\infty(-1,T;L^2_{\mathrm{loc}})$. These
are the hypotheses of the DiPerna--Lions theorem
\cite[Lemma~II.1 and Theorem~II.3]{DiPernaLions}, as it is applied to the
two-dimensional Euler equations in \cite{LMN}. It gives
$\partial_tG(\omega)+\operatorname{div}(vG(\omega))=0$ in
$\mathcal D'((-1,T)\times\R^2)$, for every bounded $G\in C^1$ with bounded
derivative that vanishes near $0$. Test this equation with a smooth compactly
supported extension of $\varphi\in C_c^\infty([0,T)\times\R^2)$ to
$(-1,T)\times\R^2$. On $(-1,0)$ we have $\int G(\omega_*)v_*\cdot\nabla\varphi=0$,
by Remark~\ref{rem:rad-def}\textup{(iv)}. So the negative times contribute exactly
$\int G(\omega_*)\varphi(0)$, which gives \eqref{eq:rad-renorm}.
Remark~\ref{rem:rad-def}\textup{(iii)} extends it to Lipschitz $G$.
\end{proof}

\subsection{Truncation and rearrangement lemmas}
The following bounded weights let us compare moments without assuming that
either vorticity has a finite moment of inertia. We should think of $\Theta_R$ below as a bounded approximation of $|x|^2$.

\begin{lemma}\label{lem:rad-cutoffs}
Fix $\Phi\in C^\infty([0,\infty))$, concave and nondecreasing, with $\Phi(u)=u$ on
$[0,1]$ and $\Phi$ constant on $[2,\infty)$. For $R>0$ put
\begin{equation}\label{eq:rad-cutoff}
 \Theta_R(x)=R^2\Phi(|x|^2/R^2).
\end{equation}
Then $\Theta_R$ is smooth, bounded, radial and nondecreasing in $|x|$,
$0\le\Theta_R\le|x|^2$, and $\Theta_R=|x|^2$ on $B_R$. Moreover,
$\Theta_R-R^2\Phi(2)\in C_c^\infty(\R^2)$,
$\Theta_R(x)\uparrow|x|^2$ pointwise as $R\uparrow\infty$, and
\begin{equation}\label{eq:rad-cutoff-derivatives}
 \nabla\Theta_R(x)=2x\Phi'(|x|^2/R^2),\qquad
 \sup_{R>0}\|\nabla^2\Theta_R\|_{L^\infty}\le C_\Phi<\infty.
\end{equation}
\end{lemma}

\begin{proof}
Concavity and $\Phi(0)=0$ imply that $\Phi(u)/u$ is nonincreasing for $u>0$;
also $0\le\Phi'\le1$. These observations give $0\le\Theta_R\le|x|^2$ and
monotonicity in $R$. For every fixed $x$, $\Theta_R(x)=|x|^2$ once $R\ge|x|$,
which proves the asserted pointwise limit. Constancy of $\Phi$ for $u\ge2$
gives the compact support statement. Finally, writing $u=|x|^2/R^2$,
\[
 \nabla^2\Theta_R(x)=2\Phi'(u)I+4R^{-2}(x\otimes x)\Phi''(u).
\]
Since $\Phi''(u)=0$ for $u\ge2$, the operator norm is bounded by
$2\|\Phi'\|_{L^\infty}+8\|\Phi''\|_{L^\infty}$, independently of $R$.
\end{proof}

We use the following elementary form of the layer-cake representation; see for example~\cite[Theorem~1.13]{LiebLoss}.

\par\nopagebreak[4]
\begin{lemma}[Layer-cake representation]\label{lem:rad-layer-cake}
For nonnegative measurable $f,g$, finite almost everywhere,
\begin{equation}\label{eq:rad-layer-cake}
 \begin{split}
 f(x)&=\int_0^\infty\mathbf 1_{\{f>s\}}(x)\dd s,\\
 f(x)-g(x)&=\int_0^\infty
   \big(\mathbf 1_{\{f>s\}}(x)-\mathbf 1_{\{g>s\}}(x)\big)\dd s,\\
 |f(x)-g(x)|&=\int_0^\infty
   |\mathbf 1_{\{f>s\}}(x)-\mathbf 1_{\{g>s\}}(x)|\dd s
 \end{split}
\end{equation}
almost everywhere. Consequently, if $f-g\in L^1$, the second identity may be
integrated against any bounded measurable weight and the order of integration
may be exchanged.
\end{lemma}

\begin{proof}
At a point where $f(x)$ and $g(x)$ are finite, the sets of heights in the first
two indicators are the intervals $(0,f(x))$ and $(0,g(x))$. Their lengths give
the first identity; their signed difference and symmetric difference give the
second and third. Tonelli's theorem applied to the third identity gives an
absolute integral equal to $\|f-g\|_{L^1}$. Fubini's theorem then proves the last
assertion.
\end{proof}

\begin{lemma}\label{lem:rad-bathtub}
Let $\Theta$ first denote an arbitrary bounded radial weight nondecreasing in
$|x|$. Let $f,g\ge0$ be measurable and finite almost everywhere on $\R^2$,
with $g$ radially symmetric and
nonincreasing in $|x|$. Assume $|\{f>s\}|=|\{g>s\}|<\infty$ for every $s>0$, and
$f-g\in L^1$. Then $\int\Theta\cdot(f-g)\ge0$. In particular this applies to the
weights $\Theta_R$ of Lemma~\ref{lem:rad-cutoffs}. If
$\int\Theta_{R_k}\cdot(f-g)\to0$ for a sequence $R_k\to\infty$, then $f=g$ almost
everywhere.
\end{lemma}

\begin{proof}
For $s>0$ let $E_s=\{x: f(x)>s\}$. Let $B^s$ be the open centered ball with
$|B^s|=|E_s|$, and let $\rho_s$ be its radius. Writing $g(x)=\widetilde g(|x|)$
with $\widetilde g$ nonincreasing, the set
$\{r>0:\widetilde g(r)>s\}$ is either an interval starting at the left endpoint $0$ or the empty set. Its right endpoint is finite
because the superlevel set has finite measure. Thus $\{g>s\}$ is a centered
ball, possibly including its boundary circle, and its measure forces its
radius to be $\rho_s$. The boundary circle has measure zero, so
$\{g>s\}=B^s$ up to a null set. This argument also allows plateaus of
$\widetilde g$, since the strict superlevel condition still selects an initial
interval from left-endpoint $0$. Let $c_s$ be the value of $\Theta$ on $|x|=\rho_s$.
Then, since $\Theta$ is nondecreasing in radius, $\Theta\ge c_s$ on $E_s\setminus B^s$ and $\Theta\le c_s$ on
$B^s\setminus E_s$, and these two sets have equal measure. Hence
\[
 b_\Theta(s):=\int_{E_s\setminus B^s}\Theta-\int_{B^s\setminus E_s}\Theta\ \ge\ 0 .
\]
For the quadratic weight $|x|^2$ the same difference is well defined in $[0,\infty]$,
because its integral over $B^s$ is finite. Subtracting
$\rho_s^2|E_s\setminus B^s|=\rho_s^2|B^s\setminus E_s|$ gives
\[
 b_{|x|^2}(s)=\int_{E_s\setminus B^s}(|x|^2-\rho_s^2)
             +\int_{B^s\setminus E_s}(\rho_s^2-|x|^2).
\]
Both integrands are strictly positive away from the boundary circle. Hence
$b_{|x|^2}(s)=0$ if and only if $|E_s\,\triangle\,B^s|=0$.

By Lemma~\ref{lem:rad-layer-cake},
$f-g=\int_0^\infty(\mathbf 1_{E_s}-\mathbf 1_{B^s})\dd s$ almost everywhere, and
$\int_0^\infty|\mathbf 1_{E_s}-\mathbf 1_{B^s}|\dd s=|f-g|$. Since $f-g\in L^1$,
Fubini's theorem gives $\int\Theta\cdot(f-g)=\int_0^\infty b_\Theta(s)\dd s\ge0$.
We now specialize to $\Theta=\Theta_R$.

For each $s$, $\liminf_kb_{\Theta_{R_k}}(s)\ge b_{|x|^2}(s)$: Fatou's lemma applies
on $E_s\setminus B^s$, and $\Theta_R=|x|^2$ on $B^s$ once $R\ge\rho_s$. Fatou's
lemma in $s$ gives
$\int_0^\infty b_{|x|^2}(s)\dd s\le\liminf_k\int\Theta_{R_k}(f-g)=0$. Hence
$|E_s\,\triangle\,B^s|=0$ for almost every $s$, and Tonelli's theorem gives
$\int|f-g|=\int_0^\infty|E_s\,\triangle\,B^s|\dd s=0$.
\end{proof}

The inequality $\int|x|^2g\le\int|x|^2f$ holds, by the layer-cake representation,
whenever both sides are defined; cf.\ \cite{ChoiLim} for bounded $f$.
Lemma~\ref{lem:rad-bathtub} extends this comparison to bounded radial weights and,
when $f-g\in L^1$, gives the equality case even though both moments may be
infinite.

The next Lemma is a Biot-Savart cancellation law that also appears in the proof of
Lemma~3.2 of \cite{GallayWayne2005}.

\begin{lemma}\label{lem:rad-tangential}
Let $g\in L^1(\R^2)$ be radial with compact support, and let $h\in L^1(\R^2)$
satisfy
\[
 \iint|g(x)|\,|x|\,|K(x-y)|\,|h(y)|\dd x\dd y<\infty .
\]
Then $\int g(x)\,x\cdot(K*h)(x)\dd x=0$.
\end{lemma}

\begin{proof}
Since $K(z)\perp z$, we have $x\cdot K(x-y)=y\cdot K(x-y)$. By Fubini's theorem and
$K(x-y)=-K(y-x)$, the integral equals $-\int h(y)\,y\cdot(K*g)(y)\dd y$. This
vanishes, since for radial $g$ and almost every $y$,
$(K*g)(y)=\big(\int_{B_{|y|}}g\big)\,y^\perp/(2\pi|y|^2)$.
\end{proof}

\subsection{The uniqueness theorem}

\begin{theorem}\label{thm:rad-uniqueness}
Let $\omega_*$ satisfy~\ref{rad:A}, and let $\omega=\omega_*+h$ be a renormalized
weak solution with datum $\omega_*$ (Definition~\ref{def:rad-weak}). Then $h(t)=0$
for almost every $t\in(0,T)$. Thus $\omega_*$ is the only renormalized weak
solution with datum $\omega_*$.
\end{theorem}

\begin{proof}
\emph{Step 1: sign and distribution function.} Let $\eta\in C_c^\infty([0,2))$ with
$\eta=1$ on $[0,1]$, and put $\eta_R(x)=\eta(|x|/R)$. Test \eqref{eq:rad-renorm}
with $\zeta(t)\eta_R(x)$, where $\zeta\in C_c^\infty([0,T))$. Since $v_*$ is
tangential and $\eta_R$ is radial, $v\cdot\nabla\eta_R=v_h\cdot\nabla\eta_R$. By
Remark~\ref{rem:rad-def}\textup{(ii)}, $G(\omega)\in L^\infty(0,T;L^1\cap L^\infty)$
and $v_h\in L^\infty(0,T;L^1+L^\infty)$. More precisely, the decomposition
\eqref{eq:rad-velocity-split} and $|\nabla\eta_R|\le C/R$ give
\begin{equation}\label{eq:rad-flux-bound}
 \begin{split}
 \left|\int_0^T\!\!\int \zeta G(\omega)v_h\cdot\nabla\eta_R\right|
 &\le\frac{C\|\zeta\|_{L^\infty}}{R}\int_0^T
  \left(\|G(\omega(t))\|_{L^\infty}\|v_{h,1}(t)\|_{L^1}
  +\|G(\omega(t))\|_{L^1}\|v_{h,\infty}(t)\|_{L^\infty}\right)\dd t\\
 &\le\frac{C_{G,h,\omega_*}T\|\zeta\|_{L^\infty}}{R}.
 \end{split}
\end{equation}
The constant is independent of $R$ and $\zeta$. Dominated convergence in the
other terms, followed by $R\to\infty$, yields the following conservation law:
\[
 \int_0^T\zeta'(t)\int G(\omega(t))\dd x\dd t
   +\zeta(0)\int G(\omega_*)\dd x=0.
\]
Thus $\int G(\omega(t))=\int G(\omega_*)$ for almost every $t$: the integral
has zero distributional time derivative, and the term at $t=0$ fixes its
constant value (cf.\ \cite{LMN} for integrable data). For any countable family
of $G$, we discard the union of the corresponding null sets of times.

First take $G(z)=\min(1,(-z-\delta)_+)$ with rational $\delta>0$. Since
$\omega_*\ge0$, the conserved integral of this nonnegative $G$ is zero.
Consequently $G(\omega(t))=0$ almost everywhere in space, which is equivalent
to $\omega(t)\ge-\delta$. Intersecting over positive rational $\delta$ and then
letting $\delta\downarrow0$ gives $\omega(t)\ge0$. Next take
$G(z)=\min(1,(z-s)_+/\delta)$ with rational $s,\delta>0$. For each rational
$s>0$, a rational sequence $\delta\downarrow0$ gives the increasing pointwise
limit $G(z)\uparrow\mathbf 1_{\{z>s\}}$. Monotone convergence therefore yields
$|\{\omega(t)>s\}|=|\{\omega_*>s\}|$ for rational $s>0$, on one common set of
full measure in time. For any real $s>0$, take rational $s_j\downarrow s$.
The sets $\{\omega(t)>s_j\}$ increase to $\{\omega(t)>s\}$, and similarly for
$\omega_*$, which proves right continuity of both distribution functions and
extends the equality to every $s>0$. Since
$\omega(t),\omega_*\ge0$ and $h(t)\in L^1$, the layer-cake representation then
gives
\[
 \int h(t)=\int_0^\infty\big(|\{\omega(t)>s\}|-|\{\omega_*>s\}|\big)\dd s=0 .
\]

\emph{Step 2: the weighted moment.} The function $\Theta_R-R^2\Phi(2)$ lies in
$C_c^\infty(\R^2)$ and is radial. Test \eqref{eq:rad-weak} with
$\zeta(t)\big(\Theta_R-R^2\Phi(2)\big)$. The term $h\,v_*\cdot\nabla\Theta_R$
vanishes identically, since $v_*$ is tangential. The term
$\int\omega_*v_h\cdot\nabla\Theta_R$ vanishes by Lemma~\ref{lem:rad-tangential}
with $g=2\omega_*\Phi'(|x|^2/R^2)$; its hypothesis holds for almost every $t$
by~\eqref{eq:rad-H}. To justify the time integration, fix a smooth nonincreasing
function $\chi$ equal to $1$ on $(-\infty,-1]$ and to $0$ on $[1,\infty)$, and
take the sequence
$\zeta_\varepsilon(t)=\chi((t-t_0)/\varepsilon)$ as $\varepsilon\downarrow0$,
with $\varepsilon<\min(t_0,T-t_0)$. These are admissible smooth test functions on
$[0,T)$ that converge to $\mathbf 1_{[0,t_0]}$ away from $t_0$ and have
$-\zeta_\varepsilon'$ as an approximate identity at $t_0$. Thus the time
derivative term tends to $-\int\Theta_R h(t_0)$ at every Lebesgue point of
$t\mapsto\int\Theta_R h(t)$, using $\int h(t)=0$ to remove the constant
$R^2\Phi(2)$. The quadratic term converges by dominated convergence. Choose
any fixed sequence $R_k\to\infty$ and intersect the resulting sets of full
measure in time. For every remaining $t_0$ and $R=R_k$ we obtain
\begin{equation}\label{eq:rad-moment-identity}
 \int\Theta_R\,h(t_0)
 =\frac12\int_0^{t_0}\!\!\iint h(t,x)\,h(t,y)\,H_{\Theta_R}(x,y)\dd x\dd y\dd t .
\end{equation}
Here $|H_{\Theta_R}|\le C_\Phi/(2\pi)$ by
\eqref{eq:rad-H-bound} and Lemma~\ref{lem:rad-cutoffs}. As $R\to\infty$,
$H_{\Theta_R}(x,y)\to2K(x-y)\cdot(x-y)=0$ for $x\ne y$. Dominated convergence, with
dominating function $C_\Phi|h(t,x)||h(t,y)|$, gives
$\int\Theta_{R_k}h(t_0)\to0$.

\emph{Step 3: conclusion.} By Step~1, $f=\omega(t_0)$ and $g=\omega_*$ satisfy the
hypotheses of Lemma~\ref{lem:rad-bathtub}. By Step~2,
$\int\Theta_{R_k}\cdot(f-g)\to0$. Hence $\omega(t_0)=\omega_*$. The last assertion
follows from Remark~\ref{rem:rad-def}\textup{(iv)}.
\end{proof}

For integrable radial data, the same cancellation yields uniqueness directly
in the usual symmetrized weak vorticity formulation, even when the cross terms
are not separately integrable.
\par\nopagebreak[4]
\begin{corollary}\label{cor:rad-integrable}
Let $1\le p<\infty$, and let $\omega^{\mathrm{in}}\in L^1\cap L^p(\R^2)$ be
nonnegative, radially symmetric and nonincreasing in $|x|$. Let
$\omega\in L^\infty(0,T;L^1\cap L^p)$, with $v=K*\omega$, satisfy, for all
$\varphi\in C_c^\infty([0,T)\times\R^2)$, the weak vorticity formulation
\begin{equation}\label{eq:rad-integrable-weak}
 \int_0^T\!\!\int\omega\,\partial_t\varphi
 +\frac12\int_0^T\!\!\iint\omega(t,x)\,\omega(t,y)\,H_{\varphi(t)}(x,y)
 +\int\omega^{\mathrm{in}}\,\varphi(0)=0
\end{equation}
and the renormalized formulation \eqref{eq:rad-renorm} with
$\omega_*=\omega^{\mathrm{in}}$. Then $\omega(t)=\omega^{\mathrm{in}}$ for almost
every $t$. If $p\ge2$, the renormalized formulation follows from the weak
vorticity formulation.
\end{corollary}

\begin{proof}
Put $h=\omega-\omega^{\mathrm{in}}$, and approximate $\omega^{\mathrm{in}}$ in $L^1$
by radial $\omega_n\in C_c^\infty$, with $v_n=K*\omega_n$. Then
\begin{equation}\label{eq:rad-smooth-self}
 \iint\omega_n(x)\omega_n(y)H_\varphi(x,y)\dd x\dd y
 =2\int\omega_n v_n\cdot\nabla\varphi\dd x=0.
\end{equation}
Moreover,
\begin{equation}\label{eq:rad-smooth-cross}
 \iint\omega_n(x)\,h(y)\,H_{\Theta_R}(x,y)
 =\int\omega_nv_h\cdot\nabla\Theta_R+\int h\,v_n\cdot\nabla\Theta_R=0,
\end{equation}
by Lemma~\ref{lem:rad-tangential} and because $v_n$ is tangential. Both identities
pass to the limit $n\to\infty$: the boundedness of the kernels controls the
first difference by
$\|H_\varphi\|_{L^\infty}\|\omega_n-\omega^{\mathrm{in}}\|_{L^1}
(\|\omega_n\|_{L^1}+\|\omega^{\mathrm{in}}\|_{L^1})$, and the second by
$\|H_{\Theta_R}\|_{L^\infty}\|\omega_n-\omega^{\mathrm{in}}\|_{L^1}\|h\|_{L^1}$.
Consequently,
\begin{equation}\label{eq:rad-background-cancellations}
 \begin{split}
 \iint\omega^{\mathrm{in}}(x)\omega^{\mathrm{in}}(y)H_\varphi(x,y)\dd x\dd y&=0,\\
 \iint\omega^{\mathrm{in}}(x)h(y)H_{\Theta_R}(x,y)\dd x\dd y&=0.
 \end{split}
\end{equation}

Expand the quadratic term with $\omega=\omega^{\mathrm{in}}+h$, using the symmetry
of $H_\varphi$. By the first identity in~\eqref{eq:rad-background-cancellations},
$h$ satisfies
\begin{equation}\label{eq:rad-integrable-perturbation}
 \int_0^T\!\!\int h\,\partial_t\varphi
 +\int_0^T\!\!\iint\omega^{\mathrm{in}}(x)\,h(t,y)\,H_{\varphi(t)}(x,y)
 +\frac12\int_0^T\!\!\iint h(t,x)\,h(t,y)\,H_{\varphi(t)}(x,y)=0 .
\end{equation}
If $p\ge4/3$, interpolation between $L^1$ and $L^p$ gives
$\omega^{\mathrm{in}},h(t)\in L^{4/3}$, uniformly in time for $h$. The
Hardy--Littlewood--Sobolev inequality~\cite[Theorem~4.3]{LiebLoss}, in dimension
$2$ for the kernel $|x-y|^{-1}$ and exponents $4/3,4/3$, gives
\begin{equation}\label{eq:rad-hls-cross}
 \iint\frac{\omega^{\mathrm{in}}(x)|h(t,y)|}{|x-y|}\dd x\dd y
 \le C\|\omega^{\mathrm{in}}\|_{L^{4/3}}\|h(t)\|_{L^{4/3}}.
\end{equation}
The exponents satisfy $3/4+3/4+1/2=2$, as required for this bilinear estimate.
Since $|v^{\mathrm{in}}|\le |K|*\omega^{\mathrm{in}}$, where
$v^{\mathrm{in}}=K*\omega^{\mathrm{in}}$, each of
$\int|h||v^{\mathrm{in}}|$ and
$\int\omega^{\mathrm{in}}(|K|*|h|)$ is bounded by $1/(2\pi)$ times the left
side of~\eqref{eq:rad-hls-cross}. The bound is uniform in time, proving
\eqref{eq:rad-H}, in fact with global spatial integrability. Fubini's theorem
and the oddness of $K$ now identify the cross term with
$\int(h\,v^{\mathrm{in}}+\omega^{\mathrm{in}}v_h)\cdot\nabla\varphi$, where
the two summands are separately integrable. So \eqref{eq:rad-weak} holds, and
Theorem~\ref{thm:rad-uniqueness} applies.

If $1\le p<4/3$, run the proof of Theorem~\ref{thm:rad-uniqueness} directly.
Step~1 uses only \eqref{eq:rad-renorm}. In Step~2 the cross term is
$\iint\omega^{\mathrm{in}}(x)h(y)H_{\Theta_R}(x,y)$, which vanishes by the second
identity in~\eqref{eq:rad-background-cancellations}.

For $p\ge2$, interpolation gives $L^1\cap L^p\subset L^2$, so
Lemma~\ref{lem:rad-auto} gives renormalization.
\end{proof}

As an application, take $\beta>0$ and
$\omega^{\mathrm{in}}=\beta(2-\alpha)|x|^{-\alpha}\chi(|x|)$, where
$\chi:[0,\infty)\to[0,\infty)$ is nonincreasing and
$\int_0^\infty r^{1-\alpha}\chi(r)\dd r<\infty$. Then
$\omega^{\mathrm{in}}\in L^1\cap L^p$ for $1\le p<2/\alpha$. Every renormalized weak
solution in $L^\infty(0,T;L^1)$ with datum $\omega^{\mathrm{in}}$ satisfies
$\omega(t)=\omega^{\mathrm{in}}$ for almost every $t$. If $\alpha<1$, so does every
weak solution in $L^\infty(0,T;L^1\cap L^2)$.

For the power-law vortex, the next corollary makes the required perturbation
integrability explicit in terms of the singularity exponent $\alpha$.
\par\nopagebreak[4]
\begin{corollary}[The power-law vortex]\label{cor:rad-powerlaw}
Let $0<\alpha<2$ and $\beta>0$, and let $\bar\omega,\bar v$ be as
in~\eqref{eq:base}. Let $1\le p<\infty$ with $p>2/(3-\alpha)$, and let
$h\in L^\infty(0,T;L^1\cap L^p)$. If $\bar\omega+h$ is a renormalized weak
solution with datum $\bar\omega$, then $h(t)=0$ for almost every $t$. If
$\alpha<1$ and $p\ge2$, every weak solution $\bar\omega+h$ with datum
$\bar\omega$ is renormalized.
\end{corollary}

\begin{proof}
Condition~\ref{rad:A} holds with $v_*=\bar v$. We check~\eqref{eq:rad-H}; then
Theorem~\ref{thm:rad-uniqueness} applies.

For the first term in~\eqref{eq:rad-H}: if $\alpha\le1$, then
$\bar v\in L^\infty_{\mathrm{loc}}$. If $\alpha>1$, then
$\bar v\in L^q_{\mathrm{loc}}$ for every $q<2/(\alpha-1)$, and $p'<2/(\alpha-1)$
because $p>2/(3-\alpha)$. In both cases H\"older's inequality gives
$|h||\bar v|\in L^1_{\mathrm{loc}}$.

For the second term: $|K|\mathbf 1_{\{|z|<1\}}\in L^s$ for every $s<2$, and
$|K|\mathbf 1_{\{|z|\ge1\}}\le1/(2\pi)$. Young's inequality therefore gives
$|K|*|h|\in L^\infty(0,T;L^r_{\mathrm{loc}})$ for every $r\in[1,\infty]$ with
$1/r>\max(1/p-1/2,0)$. Also $\bar\omega\in L^q_{\mathrm{loc}}$ for every
$q<2/\alpha$. Since $\max(1/p-1/2,0)+\alpha/2<1$, there are admissible $q$ and $r$
with $1/q+1/r\le1$. H\"older's inequality gives
$\bar\omega(|K|*|h|)\in L^1_{\mathrm{loc}}$.

The last assertion follows from Lemma~\ref{lem:rad-auto}: interpolation
gives $h\in L^\infty(0,T;L^1\cap L^2)$ when $p\ge2$, and
$\bar\omega\in L^2_{\mathrm{loc}}$ exactly when $\alpha<1$.
\end{proof}

\begin{remark}\label{rem:rad-context}\leavevmode
\begin{enumerate}[label=\textup{(\roman*)}]
\item \emph{Symmetries.} By translation invariance, the results hold for profiles
  that are radially nonincreasing about any center. By the reflection
  $\omega(t,x_1,x_2)\mapsto-\omega(t,x_1,-x_2)$, they hold for nonpositive
  profiles, in particular for~\eqref{eq:base} with $\beta<0$.
\item \emph{Relation to the linear theory.} Corollary~\ref{cor:rad-powerlaw} is a
  nonlinear counterpart of Corollaries~\ref{cor:physical-trace}
  and~\ref{cor:trace-remainder}, and of their cutoff versions,
  Corollaries~\ref{cor:physical-trace-cut} and~\ref{cor:trace-remainder-cut}, for
  the unforced equations and for perturbations in $L^\infty_t(L^1\cap L^p)$ with
  $p>2/(3-\alpha)$. This class differs from $X_m$ and $X_m^{\mathrm{cut}}$, and the
  proof uses no spectral information; the linear initial-data results alone do not give
  this conclusion (see the end of Section~\ref{sec:physical}). Any unforced
  nonuniqueness from the datum $\bar\omega$, with perturbations in this class,
  therefore requires a weak solution in the sense of
  Definition~\ref{def:rad-weak} that is not renormalized. For $\alpha<1$ such a
  perturbation cannot lie in $L^\infty(0,T;L^1\cap L^2)$. In the forced problem \cite{VishikI,VishikII,Vishik}, the vorticity
  source contributes terms to both the renormalized distribution
  identity and the truncated moment identity used in our proof.
\item \emph{Scope.} Radial symmetry enters through the tangential structure in
  Steps~1 and~2 of the proof of Theorem~\ref{thm:rad-uniqueness}. The sign and
  the monotonicity enter through Lemma~\ref{lem:rad-bathtub}, and the sign also
  through Step~1. For other data, the distribution function and the moment of
  inertia do not necessarily determine the solution.
\item \emph{Comparison with generic-data uniqueness.}
  Galeati~\cite{Galeati} proves uniqueness for Baire-generic finite-energy
  initial velocities among admissible measure-valued solutions. Our result
  instead identifies explicit singular radial initial vorticities for which
  uniqueness holds among renormalized weak solutions, without assuming finite
  total kinetic energy.
\end{enumerate}
\end{remark}
 
\appendix

\section{Tensor products of closed operators}

We recall some general facts about tensor products of operators which we used in the proof of Proposition~\ref{prop:translation-properties}.

\begin{lemma}[Tensoring a closed operator with the identity]
\label{lem:tensor-operators}
Let $X$ and $Y$ be Banach spaces.
Assume that $Y\neq 0$ has the bounded approximation property: there
exists a net $(P_i)_{i\in I}$ of bounded finite-rank operators
on $Y$ such that
\[
    \sup_{i\in I}\|P_i\|<\infty,
    \qquad
    P_i y\longrightarrow y
    \quad\text{for every }y\in Y.
\]
Let $\alpha$ be a reasonable crossnorm on $X\otimes Y$,
meaning that $\varepsilon\leq\alpha\leq\pi$, where
$\varepsilon$ and $\pi$ denote the injective and projective
tensor norms, respectively. Assume, moreover, that
\[
    \alpha\bigl((S\otimes T)u\bigr)
    \leq \|S\|\,\|T\|\,\alpha(u)
\]
for all $S\in\mathcal{L}(X)$, $T\in\mathcal{L}(Y)$, and
$u\in X\otimes Y$. Set
\[
    Z=X\widehat{\otimes}_{\alpha}Y.
\]

Let $A\colon D(A)\subseteq X\to X$ be a closed linear
operator. Then the operator
\[
    G_0=A\otimes I_Y,
    \qquad
    D(G_0)=D(A)\otimes Y,
\]
is closable in $Z$. Its closure $G=\overline{G_0}$ satisfies
\[
    \sigma(G)=\sigma(A),
    \qquad
    \sigma_{\mathrm p}(G)=\sigma_{\mathrm p}(A).
\]
Furthermore, for every $\lambda\in\mathbb{C}$,
\[
    \ker(\lambda-G)
    =
    \overline{\ker(\lambda-A)\otimes Y}^{\,Z}.
\]
For every $\lambda\in\rho(A)$, the resolvent is given by
\[
    (\lambda-G)^{-1}
    =
    (\lambda-A)^{-1}\otimes I_Y,
    \qquad
    \|(\lambda-G)^{-1}\|
    =
    \|(\lambda-A)^{-1}\|,
\]
where the tensor product on the right denotes its bounded
extension to $Z$.
\end{lemma}

\begin{proof}
For $\varphi\in Y^*$, consider the slice map
\[
    Q_\varphi\colon X\otimes Y\to X,
    \qquad
    Q_\varphi\left(\sum_{j=1}^n x_j\otimes y_j\right)
    =
    \sum_{j=1}^n\varphi(y_j)x_j.
\]
Since $\alpha$ is a reasonable crossnorm,
\[
    \|Q_\varphi u\|_X
    =
    \sup_{\|x^*\|\leq 1}
    |(x^*\otimes\varphi)(u)|
    \leq
    \|\varphi\|\,\alpha(u).
\]
Thus $Q_\varphi$ extends to a bounded operator from $Z$
to $X$, with $\|Q_\varphi\|\leq\|\varphi\|$.

\medskip
\noindent
\emph{Finite-rank approximation and separation by slices.}
By the mapping property, each $I_X\otimes P_i$ extends
to a bounded operator $\mathcal{P}_i$ on $Z$, and
\[
    \sup_{i\in I}\|\mathcal{P}_i\|
    \leq
    \sup_{i\in I}\|P_i\|
    <\infty.
\]
Since $P_i y\to y$ for every $y\in Y$, we have
$\mathcal{P}_i u\to u$ for every $u\in X\otimes Y$.
Density and the uniform bound therefore imply
\[
    \mathcal{P}_i u\longrightarrow u
    \qquad\text{for every }u\in Z.
\]

Write each finite-rank operator $P_i$ as
\[
    P_i y
    =
    \sum_{j=1}^{m_i}\varphi_{i,j}(y)y_{i,j},
    \qquad
    \varphi_{i,j}\in Y^*,
    \quad y_{i,j}\in Y.
\]
By continuity,
\[
    \mathcal{P}_i u
    =
    \sum_{j=1}^{m_i}
    Q_{\varphi_{i,j}}u\otimes y_{i,j}
    \qquad(u\in Z).
\]
Consequently, if $Q_\varphi u=0$ for every $\varphi\in Y^*$,
then $\mathcal{P}_i u=0$ for every $i$, and hence $u=0$.
Thus the slice maps separate the points of $Z$.

\medskip
\noindent
\emph{Closability and the slice identity.}
Let $u_n\in D(G_0)$ satisfy
\[
    u_n\longrightarrow 0,
    \qquad
    G_0u_n\longrightarrow v
    \quad\text{in }Z.
\]
For every $\varphi\in Y^*$,
\[
    Q_\varphi u_n\longrightarrow 0,
    \qquad
    A Q_\varphi u_n
    =
    Q_\varphi G_0u_n
    \longrightarrow Q_\varphi v.
\]
Closedness of $A$ implies $Q_\varphi v=0$ for every
$\varphi\in Y^*$. Since the slice maps separate points,
$v=0$. Hence $G_0$ is closable.

The same argument, applied to a sequence converging in
the graph of $G$, gives
\begin{equation}
\label{eq:tensor-slice-identity}
    Q_\varphi(D(G))\subseteq D(A),
    \qquad
    A Q_\varphi u=Q_\varphi Gu
    \quad
    (u\in D(G),\ \varphi\in Y^*).
\end{equation}

\medskip
\noindent
\emph{Eigenspaces.}
Fix $\lambda\in\mathbb{C}$ and set
$K_\lambda=\ker(\lambda-A)$.
For $x\in K_\lambda$ and $y\in Y$,
\[
    G(x\otimes y)=Ax\otimes y
    =\lambda(x\otimes y).
\]
Since $G$ is closed, its kernel at $\lambda$ is closed
in $Z$. Therefore
\[
    \overline{K_\lambda\otimes Y}^{\,Z}
    \subseteq
    \ker(\lambda-G).
\]

Conversely, let $u\in\ker(\lambda-G)$.
By \eqref{eq:tensor-slice-identity},
\[
    A Q_\varphi u
    =
    Q_\varphi Gu
    =
    \lambda Q_\varphi u,
\]
so $Q_\varphi u\in K_\lambda$ for every $\varphi\in Y^*$.
It follows that
\[
    \mathcal{P}_i u
    =
    \sum_{j=1}^{m_i}
    Q_{\varphi_{i,j}}u\otimes y_{i,j}
    \in K_\lambda\otimes Y.
\]
Since $\mathcal{P}_i u\to u$ in $Z$, we obtain
\[
    \ker(\lambda-G)
    =
    \overline{K_\lambda\otimes Y}^{\,Z}.
\]
Because $Y\neq\{0\}$ and $\alpha$ is a crossnorm, this
space is nonzero if and only if $K_\lambda$ is nonzero.
Hence
\[
    \sigma_{\mathrm p}(G)=\sigma_{\mathrm p}(A).
\]

\medskip
\noindent
\emph{Resolvents and spectra.}
Let $\lambda\in\rho(A)$ and put
$R=(\lambda-A)^{-1}$.
The mapping property gives a bounded extension
$\mathcal{R}=R\otimes I_Y$ to $Z$, with
$\|\mathcal{R}\|\leq\|R\|$.
On $D(A)\otimes Y$,
\[
    \mathcal{R}(\lambda-G)u=u.
\]
Passing to graph limits yields this identity for every
$u\in D(G)$.

On the other hand, for $v\in X\otimes Y$,
\[
    \mathcal{R}v\in D(A)\otimes Y,
    \qquad
    (\lambda-G)\mathcal{R}v=v.
\]
By density of $X\otimes Y$ in $Z$, boundedness of
$\mathcal{R}$, and closedness of $G$, this identity extends
to every $v\in Z$. Thus
\[
    \lambda\in\rho(G),
    \qquad
    (\lambda-G)^{-1}=\mathcal{R}.
\]
In particular, $\rho(A)\subseteq\rho(G)$.
Testing $\mathcal{R}$ on elementary tensors $x\otimes y$,
with $\|y\|=1$, gives
\[
    \|\mathcal{R}\|\geq\|R\|,
\]
and therefore $\|\mathcal{R}\|=\|R\|$.

For the reverse inclusion, choose $y_0\in Y$ and
$\varphi_0\in Y^*$ such that
\[
    \|y_0\|=\|\varphi_0\|=1,
    \qquad
    \varphi_0(y_0)=1.
\]
Define
\[
    J\colon X\to Z,\qquad Jx=x\otimes y_0,
    \qquad
    Q=Q_{\varphi_0}.
\]
Then $QJ=I_X$, and
\[
    J(D(A))\subseteq D(G),
    \qquad
    GJx=JAx
    \quad(x\in D(A)).
\]
Moreover, \eqref{eq:tensor-slice-identity} gives
$Q(D(G))\subseteq D(A)$ and $AQ=QG$ on $D(G)$.

Suppose now that $\lambda\in\rho(G)$, and set
\[
    B=Q(\lambda-G)^{-1}J\in\mathcal{L}(X).
\]
Then $B(X)\subseteq D(A)$ and
\[
    (\lambda-A)Bx
    =
    Q(\lambda-G)(\lambda-G)^{-1}Jx
    =
    x
    \qquad(x\in X).
\]
For $x\in D(A)$, we also have
\[
    B(\lambda-A)x
    =
    Q(\lambda-G)^{-1}J(\lambda-A)x
    =
    Q(\lambda-G)^{-1}(\lambda-G)Jx
    =
    x.
\]
Thus $B$ is a bounded inverse of $\lambda-A$.
Consequently, $\rho(G)\subseteq\rho(A)$, and hence
$\sigma(G)=\sigma(A)$.
\end{proof}

The spatial tensor product specializes the abstract lemma to the
radial and angular variables used in the main part.
\par\nopagebreak[4]
\begin{corollary}[The spatial $L^q$ tensor product]
\label{cor:tensor-operators-Lq}
Let $1<q<\infty$, and set
\[
    X=L^q(\mathbb{R}),
    \qquad
    Y=L^q(\mathbb{T}).
\]
Equip $X\otimes Y$ with the spatial tensor norm
\[
    \Delta_q\left(\sum_{j=1}^n f_j\otimes g_j\right)
    =
    \left(
        \int_{\mathbb{T}}\int_{\mathbb{R}}
        \left|
            \sum_{j=1}^n f_j(x)g_j(t)
        \right|^q
        \,dx\,dt
    \right)^{1/q}.
\]
Then the canonical map
\[
    f\otimes g\longmapsto
    \bigl[(x,t)\mapsto f(x)g(t)\bigr]
\]
extends to an isometric isomorphism
\[
    L^q(\mathbb{R})
    \widehat{\otimes}_{\Delta_q}
    L^q(\mathbb{T})
    \cong
    L^q(\mathbb{R}\times\mathbb{T}).
\]

Let
$A\colon D(A)\subseteq L^q(\mathbb{R})\to L^q(\mathbb{R})$
be a closed linear operator. Then $A\otimes I_Y$,
with domain $D(A)\otimes L^q(\mathbb{T})$, is closable
in $L^q(\mathbb{R}\times\mathbb{T})$. Its closure $G$
satisfies
\[
    \sigma(G)=\sigma(A),
    \qquad
    \sigma_{\mathrm p}(G)=\sigma_{\mathrm p}(A),
\]
and, for every $\lambda\in\mathbb{C}$,
\[
    \ker(\lambda-G)
    =
    \overline{
        \ker(\lambda-A)\otimes L^q(\mathbb{T})
    }^{\,L^q(\mathbb{R}\times\mathbb{T})}.
\]
Under the identification
\[
    L^q(\mathbb{R}\times\mathbb{T})
    \cong L^q\bigl(\mathbb{T};L^q(\mathbb{R})\bigr),
\]
this eigenspace is precisely
\[
    L^q\bigl(\mathbb{T};\ker(\lambda-A)\bigr).
\]
\end{corollary}

\begin{proof}
Finite sums of product functions are dense in
$L^q(\mathbb{R}\times\mathbb{T})$, which gives the claimed
isometric identification. Fubini's and H\"older's
inequalities show that $\Delta_q$ is a reasonable
crossnorm.

For $S\in\mathcal{L}(L^q(\mathbb{R}))$ and
$u\in X\otimes Y$, Fubini's theorem gives
\[
    \Delta_q\bigl((S\otimes I_Y)u\bigr)^q
    =
    \int_{\mathbb{T}}
        \|S(u(\cdot,t))\|_{L^q(\mathbb{R})}^q
    \,dt
    \leq
    \|S\|^q\Delta_q(u)^q.
\]
Similarly, for $T\in\mathcal{L}(L^q(\mathbb{T}))$,
\[
    \Delta_q\bigl((I_X\otimes T)u\bigr)
    \leq
    \|T\|\Delta_q(u).
\]
Composing these two estimates yields
\[
    \Delta_q\bigl((S\otimes T)u\bigr)
    \leq
    \|S\|\,\|T\|\,\Delta_q(u).
\]

To verify the bounded approximation property of
$L^q(\mathbb{T})$, let $\mathcal{D}_n$ be the partition
of $\mathbb{T}$ into $2^n$ equal arcs, and define
\[
    P_n g
    =
    \sum_{E\in\mathcal{D}_n}
    \left(
        \frac{1}{|E|}\int_E g(t)\,dt
    \right)\mathbf{1}_E.
\]
Each $P_n$ has finite rank, and Jensen's inequality gives
$\|P_n\|\leq 1$. For continuous functions on $\mathbb{T}$,
$P_n g\to g$ uniformly. Since continuous functions are
dense in $L^q(\mathbb{T})$ and the operators $P_n$ are
uniformly bounded, it follows that
\[
    P_n g\longrightarrow g
    \quad\text{in }L^q(\mathbb{T})
    \quad\text{for every }g\in L^q(\mathbb{T}).
\]
Thus all hypotheses of Lemma~\ref{lem:tensor-operators}
are satisfied with $\alpha=\Delta_q$.

Finally, $K_\lambda=\ker(\lambda-A)$ is a closed subspace
of $L^q(\mathbb{R})$. Under the Bochner-space
identification, the closure of
$K_\lambda\otimes L^q(\mathbb{T})$ is
$L^q(\mathbb{T};K_\lambda)$, by density of
$K_\lambda$-valued simple functions.
\end{proof}

\end{document}